\documentclass[11pt]{amsart}   	
\usepackage{geometry}             
\usepackage[dvipsnames]{xcolor}   		             		
\usepackage{graphicx}				
\usepackage{mathrsfs}
\usepackage{amssymb,amsthm,amsmath,mathtools}
\usepackage{tikz}
\usepackage{tikz-cd}
\usepackage{accents,upgreek,enumerate}
\usepackage[headings]{fullpage}
\usepackage{bm}
\usepackage[all]{xy}
\usepackage{caption}
\usepackage{floatrow}       %forces float captions below the content
\usepackage{csquotes}
\usepackage{enumitem}
\usepackage{comment}
\usepackage{rotating}       %needed for rotated table cells
\usepackage{refcount}       %page of Table 1, to show that page in landscape (hook below)
\AddToHook{shipout/before}{%
    \ifdefined\pdfpageattr
        \ifnum\value{page}=\getpagerefnumber{tab:cases}\relax
            \global\pdfpageattr{/Rotate 90}%
        \else
            \global\pdfpageattr{}%
        \fi
    \fi}
\usepackage{makecell}       %allows for line break in tables
\usepackage{multirow}       %allows to have on cell in a table span multiple rows
\usepackage{crossreftools}  %allows to make custom referencable labels
\usepackage{mathdots}
\usepackage{hyphenat}
\usepackage{tabularx}
\usepackage{booktabs}

\usetikzlibrary{calc}
\usetikzlibrary{fadings}
\usetikzlibrary{decorations.pathmorphing}
\usetikzlibrary{decorations.pathreplacing}

\DeclareMathAlphabet{\mathpzc}{OT1}{pzc}{m}{it}

\usepackage[backref]{hyperref}
\hypersetup{
colorlinks   = true,          %Colors links instead of ugly boxes
urlcolor     = violet,          %Color for external hyperlinks
linkcolor    = Purple,          %Color of internal links
citecolor   = RubineRed             %Color of citations
}
\usepackage[capitalize,noabbrev]{cleveref}

\newtheorem{theorem}{Theorem}[section]

\newtheorem{lemma}[theorem]{Lemma}

\newtheorem{quasi-theorem}[theorem]{Quasi-Theorem}

\theoremstyle{definition}
\newtheorem{definition}[theorem]{Definition}

\newtheorem{example}[theorem]{Example}
\newtheorem{remark}[theorem]{Remark}

\newtheorem{notation}[theorem]{Notation}

\newcommand{\case}[1]{\textsf{#1}}
\newcommand{\mA}[1]{#1^{\AA^1}}                     % m^{A^1}
\newcommand{\mdA}[2]{(#1,#2)^{\AA^1}}               % (m,d)^{A^1}
\newcommand{\half}[1]{\tfrac12 #1}
  \newcommand{\C}{{\mathbb{C}}}                     
            
\newcommand{\NN} {{\mathbb N}}	
\newcommand{\Nt} {N\mkern-15mu N}	

\newcommand{\PP}{\mathbb{P}}

\newcommand{\RR} {{\mathbb R}}	
\newcommand{\CC} {{\mathbb C}}
	
\renewcommand{\AA}{\mathbb{A}}	
\newcommand{\Aone}{{\AA^1}}
\newcommand{\elev}{\mathrm{elev}}

\DeclareMathOperator{\Tr}{Tr}               % trace of \GW
\DeclareMathOperator{\irr}{irr}

\DeclareMathOperator{\floor}{floor}

\newcommand{\gw}[1]{\left\langle #1 \right\rangle}
\newcommand{\qinv}[1]{\left\langle#1\right\rangle}

\newcommand{\h}{h}                              % hyperbolic form <1> + <-1>

\DeclareMathOperator{\GW}{GW}                   %Grothendieck-Witt ring

\newcommand{\ubeta}{\underline{\beta}}

\newcommand{\cal}{\mathcal}

\def\cC{{\cal C}}

\def\cF{{\cal F}}

\def\cP{{\cal P}}

\def\cT{{\cal T}}

\def\trop{\mathrm{trop}}
\def\floor{\mathrm{floor}}
\def\mult{\mathrm{mult}}

\makeatletter
\def\blfootnote{\xdef\@thefnmark{}\@footnotetext}
\makeatother

\definecolor{darkspringgreen}{rgb}{0.09, 0.6, 0.1}
\definecolor{dsg}{rgb}{0.09, 0.6, 0.1}

\def\vertexsize {1.5pt}       % default radius of a vertex
\def\doubleedgesep {0.03}      %half of the distance between the two parts of a double edge

\newcommand{\thinpoint}[1]{\fill (#1) circle [radius = \vertexsize];}

\newcommand{\fatpoint}[1]{\fill (#1) circle [radius = 2*\vertexsize];}

\definecolor{fixb}{RGB}{31,119,180}
\definecolor{fixu}{RGB}{44,160,44}
\definecolor{cut}{RGB}{214,39,40}
\definecolor{dbl}{RGB}{255,127,14}
\definecolor{vertexmark}{RGB}{118,42,131}
\providecommand{\ub}{\underline{\beta}}

\usetikzlibrary{arrows.meta,decorations.pathmorphing,shapes.geometric}
\tikzset{
  sk/.style={font=\tiny, baseline=(current bounding box.center)},
  floorline/.style={draw=cut, thick, decorate,
    decoration={snake, amplitude=0.8pt, segment length=3.5pt, pre length=1pt, post length=1pt}},
  mpoint/.style={circle, fill=red!85!black, draw=white, line width=0.4pt, inner sep=1.3pt},
  movearrow/.style={-{Stealth[length=2.2pt,width=2.2pt]}, red!80!black, densely dashed, thin},
  body/.style={draw=gray!70, fill=gray!12, rounded corners=2pt, inner sep=0pt},
  bubble/.style={draw=gray!70, fill=gray!12, ellipse, inner sep=0pt},
}
\usetikzlibrary{decorations.pathreplacing}
\tikzset{vertexmark/.style={draw=vertexmark, line width=0.7pt},
  paperfig/.style={sk, scale=1.5, transform shape},
  paperfigsmall/.style={sk, scale=1.2, transform shape},
  twingrid/.style={scale=0.7, baseline=(current bounding box.center), line cap=round, line join=round},
  tw0/.style={draw=black!70, line width=0.6pt},
  tw1/.style={draw=fixb, line width=0.7pt},
  tw2/.style={draw=cut, line width=0.7pt},
  twlbl/.style={inner sep=1pt, font=\scriptsize},
  overviewfig/.style={sk, scale=1.3, transform shape, baseline=(current bounding box.north)},
  walkfig/.style={sk}}

\newcommand{\fatPointOnVertex}{{\ref{fatPointOnVertex}}}
\newcommand{\fatPointOnParallelogram}{{\ref{fatPointOnParallelogram}}}
\newcommand{\fourValentVertex}{{\ref{fourValentVertex}}}

\newcommand{\fourValentVertexWithMergedEdge}{{\ref{fourValentVertexWithMergedEdge}}}

\newcommand{\allDoubleVertex}{{\ref{allDoubleVertex}}}

\title{\bf Caporaso--Harris algorithm for quadratically enriched plane curve counts} 

\date{}

\author {Andr\'es Jaramillo Puentes}
\address {Dipartimento di Matematica e Informatica,
Universit\'a degli Studi di Catania,
Viale Andrea Doria 6,
95125 Catania, Italy}
\email {ga.jaramillopuentes@unict.it}
\author {Hannah Markwig}
\address {Universit\"at T\"ubingen, Fachbereich Mathematik, Auf der Morgenstelle 10, 72076 T\"ubingen, Germany }
\email {hannah@math.uni-tuebingen.de}
\author {Sabrina Pauli}
\address {TU Darmstadt, Fachbereich Mathematik, Schlossgartenstra\ss{}e 7, 64289 Darmstadt, Germany}
\email {pauli@mathematik.tu-darmstadt.de}
\author{Felix R\"ohrle}
\address {Universit\"at T\"ubingen, Fachbereich Mathematik, Auf der Morgenstelle 10, 72076 T\"ubingen, Germany }
\email{roehrle@math.uni-tuebingen.de}


\begin{document}

\begin{abstract}
    We describe a Caporaso--Harris-style recursive algorithm for computing quadratically enriched counts of plane tropical curves with multiquadratic point condition. By the correspondence theorem from our previous work, this gives an effective algorithm for computing quadratically enriched counts of algebraic curves. The algorithm is purely combinatorial and we provide an implementation available at 
    \begin{center}
        \url{https://gitlab.com/froehrle/enriched-tropical-caporaso-harris-recursion}.
    \end{center}    
\end{abstract}

\maketitle

\tableofcontents

\section{Introduction}

Problems in enumerative geometry have mostly been studied over the complex numbers and to some extent over the real numbers. Focusing on rational curve counting, \cite{LevineWelschinger, KassLevineSolomonWickelgren} have introduced so-called quadratically enriched counts. These are enumerative invariants which make sense over (almost) arbitrary base field $k$, and which simultaneously generalize plane rational curve counting over $\CC$ (Gromov--Witten invariants) and over $\RR$ (Welschinger invariants). 
The following is a particular instance of the arithmetic enumerative problem, which can be adressed with quadratically enriched invariants. It is the problem which we study in the present article.
\begin{center}
    \begin{minipage}{0.05\textwidth}
        $(*)$
    \end{minipage}
    \begin{minipage}{0.85\textwidth}
            Count rational curves of fixed degree $\Delta$ in a smooth toric del Pezzo surface, which pass through points $P_1, \ldots, P_{r+s}$, where points $P_i$ have residue field $k(\sqrt{d_i})$ for $i = 1, \ldots, s$ and residue field $k$ for $i = s+1, \ldots, r+s$.
    \end{minipage}
\end{center}

\cref{fig-degrees} shows the dual polygons $\Delta$ of the admissible del Pezzo surfaces. The quadratically enriched counts are denoted $N^\Aone_\Delta(\cP)$ and they depend only on the algebra $\cP = k^r \times k(\sqrt{d_1}) \times \cdots \times k(\sqrt{d_s})$ of point conditions.

We have established a tropical correspondence theorem \cite{JPMPR25}, which allows to compute the quadratically enriched invariants of problem $(*)$ through tropical methods. More specifically, our work addresses two challenges: 
\begin{enumerate}
    \item The curves appearing in the count $(*)$ might be defined over a multi-quadratic field extension of $k$. In \cite{JPMPR25} we describe the (parametrized) tropical curves $f : \Gamma \to \RR^2$ which arise as tropicalizations of such algebraic curves. In particular, we classified the local building blocks of these tropical curves.

    \item For each local building block we define a quadratically enriched tropical multiplicity corresponding to the total quadratically enriched weight of all of its algebraic lifts. These are independent of the specific algebraic point conditions, they merely depend on the residue field. Taking the product over local building blocks, we obtain a tropical quadratically enriched multiplicity $\mult^\Aone (\Gamma, f)$.
\end{enumerate}
The correspondence theorem \cite[Theorem~1.2]{JPMPR25} combines these two ingredients and states
\begin{equation} \label{eq:correspondence_thm}
    N^{\Aone}_\Delta(\cP) = \sum_{f : \Gamma \to \RR^2} \mult^\Aone(\Gamma, f)
\end{equation}
with the sum running over all tropical curves adapted to the counting problem. This allows to compute $N^\Aone_\Delta(\cP)$ using combinatorial methods

\subsection{Goal of this article}
The goal of the present article is to make the correspondence theorem an effective way for computing quadratically enriched invariants. To do so, we develop a formalism for systematically enumerating the tropical curves appearing in the sum of \cref{eq:correspondence_thm}. This leads to a recursive algorithm in the style of Caporaso--Harris \cite{CH98} and we have implemented this algorithm\footnote{Code available at \url{https://gitlab.com/froehrle/enriched-tropical-caporaso-harris-recursion}.}. The implementation also provides a browser applet which lets the user explore the recursion structure interactively and many visualizations in this article have been created using the applet.

\subsection{Motivation}
We emphasize that our recursion formula is neither the only nor the easiest tool for computing quadratically enriched invariants. Indeed, \cite{BrugalleRauWickelgren} shows that quadratically enriched invariants are Witt-invariants in the sense of Serre. As a consequence, the enriched invariants are fully determined by the combined knowledge of Gromov--Witten and Welschinger invariants. The latter are both computable (e.g. with tropical methods \cite{ABM08}) and \cite{BrugalleRauWickelgren} provides the algorithm for combining them to get the quadratically enriched invariants. 
Therefore, the contribution of the present article is not so much the computation of invariants, but rather the strengthening of the tropical approach to curve counting in the presence of arithmetic information. 
In fact, the results of \cite{BrugalleRauWickelgren} also show that the information content of quadratically enriched invariants is not greater than that of Gromov--Witten and Welschinger invariants. It is conceivable that future work will produce a next generation of arithmetic enumerative theory, where invariants contain interesting new information about curve counting over exotic fields. The recursion formula of the present article is robust towards any such future developments: the formalism for enumerating tropical curves can easily be combined with a different set of multiplicities to produce different types of counts.

\subsection{Challenges of a quadratically enriched Caporaso--Harris formula}
\begin{figure}[ht]
    \centering
    % Generated by `python3 -m caporaso_harris paperfigs` (breaking_floor). Do not edit by hand.
\begin{tikzpicture}[paperfig]
\draw[floorline] (1.150,-2.100) -- (1.150,0.220);
\draw[draw=cut, line width=0.80pt] (1.150,-2.100) -- (1.150,-2.260);
\draw[draw=cut, line width=0.80pt] (1.150,0.220) -- (1.310,0.380);
\draw[draw=black!75, line width=0.60pt] (0.000,0.000) -- (1.150,0.000);
\draw[black!75, line width=0.50pt] (0.030,0.065) -- (0.110,0.000) -- (0.030,-0.065);
\draw[draw=black!75, line width=0.60pt] (0.000,-0.360) -- (1.150,-0.360);
\draw[black!75, line width=0.50pt] (0.030,-0.295) -- (0.110,-0.360) -- (0.030,-0.425);
\draw[draw=black!75, line width=0.60pt] (0.000,-0.720) -- (1.150,-0.720);
\draw[black!75, line width=0.50pt] (0.030,-0.655) -- (0.110,-0.720) -- (0.030,-0.785);
\draw[draw=fixu, line width=0.60pt, densely dashed] (1.150,-1.300) -- (2.450,-1.300);
\node[bubble, minimum width=0.78cm, minimum height=0.36cm] at (2.570,-1.300) {$\mathcal C_{1}$};
\draw[draw=fixu, line width=0.60pt, densely dashed] (1.150,-1.880) -- (2.450,-1.880);
\node[bubble, minimum width=0.78cm, minimum height=0.36cm] at (2.570,-1.880) {$\mathcal C_{2}$};
\node[mpoint] at (1.150,-1.010) {};
\end{tikzpicture}
    \caption{Breaking off a floor splits the remainder of the tropical curve into several irreducible components.}
    \label{fig:breaking_floor}
\end{figure}
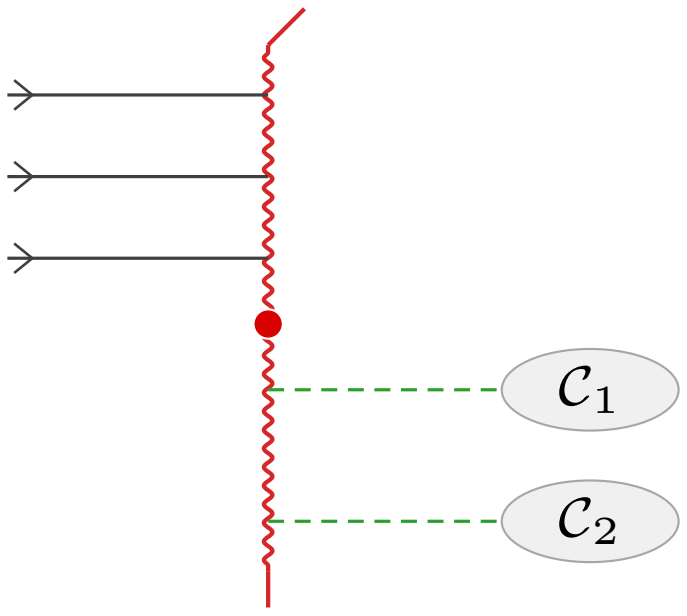

Following \cite{JPMPR25}, we work with horizontally stretched point conditions throughout this article\footnote{In \cite{JPMPR25} we actually used \emph{vertically} stretched configurations, but the idea remains the same.}. In particular, the list of point conditions is totally ordered. Now the basic idea of a tropical Caporaso--Harris recursion is to process one point condition at a time and to move each one to the far left.
Iterating the Caporaso--Harris recursion leads to the \emph{floor diagram} count of tropical curves \cite{BM08}. One can thus view the recursion also as a way of organizing a floor diagram count. In the Caporaso--Harris recursion, we then track the left-facing ends of the tropical curves in two lists $\alpha$ and $\beta$. Here, $\alpha$ stores the information on the ends which are fixed by the point condition at the far left and $\beta$ stores the ends which are not yet fixed. The moving of a point and hence a recursion step can take one of two forms: 
\begin{itemize}    
    \item The point fixes an end: in this case the end is transferred from the list $\beta$ to $\alpha$.
    
    \item The point drags a floor with it to the far left. In this case, we remove the floor from the tropical curve, thus disconnecting the remainder of the curve into several connected components, see \cref{fig:breaking_floor}. The recursion proceeds by solving the smaller counting problems for the individual components. The contribution to the current computational step is the product over the sub-counts and the multiplicity of the floor. 
\end{itemize}

This basic structure is explained in the first version of the tropical Caporaso--Harris formula \cite{GM052}. In the presence of arithmetic information, multiple complications arise and we will now describe how we solve them and how this shapes our version of the Caporaso--Harris algorithm.

\textbf{Double point conditions:} 
Tropically, point conditions defined over quadratic field extensions $k(\sqrt{d})$ of $k$ take the shape of \enquote{double} point conditions. These fix two degrees of freedom of a tropical curve at once and as a consequence, the local structure of tropical curves showing up on the right hand side of \cref{eq:correspondence_thm} is much richer than the simple curves in \cite{GM052}. 

\begin{figure}[t]
    \centering
    % Generated by `python3 -m caporaso_harris paperfigs` (cases_overview). Do not edit by hand.
\begin{tabular}{@{}l@{\hspace{0.035\textwidth}}l@{\hspace{0.035\textwidth}}l@{}}
\multicolumn{3}{@{}l}{$\mathcal P_1 = k$}\\[3pt]
\parbox[t]{0.31\textwidth}{\raggedright\textsf{S1}\\{\footnotesize on a $\beta$-end}\par\smallskip
\begin{tikzpicture}[overviewfig]
\draw[draw=black!75, line width=0.60pt] (0.000,0.000) -- (1.500,0.000);
\draw[black!75, line width=0.50pt] (0.030,0.065) -- (0.110,0.000) -- (0.030,-0.065);
\draw[draw=red!80!black, line width=0.60pt] (0.000,-0.360) -- (1.500,-0.360);
\node[inner sep=1pt, anchor=east, text=fixb, font=\tiny] at (0.000,-0.360) {$\beta$};
\draw[draw=fixu, line width=0.60pt] (0.000,-0.720) -- (1.500,-0.720);
\node[inner sep=1pt, anchor=east, text=fixu!70!black, font=\tiny] at (0.000,-0.720) {$\ub_{1}$};
\node[body, minimum width=0.62cm, minimum height=1.08cm] at (1.760,-0.360) {};
\node[mpoint] at (1.000,-0.360) {};
\end{tikzpicture}} &
\parbox[t]{0.31\textwidth}{\raggedright\textsf{S2}\\{\footnotesize on an end of $\ub$}\par\smallskip
\begin{tikzpicture}[overviewfig]
\draw[draw=black!75, line width=0.60pt] (0.000,0.000) -- (1.500,0.000);
\draw[black!75, line width=0.50pt] (0.030,0.065) -- (0.110,0.000) -- (0.030,-0.065);
\draw[draw=fixb, line width=0.60pt] (0.000,-0.360) -- (1.500,-0.360);
\node[inner sep=1pt, anchor=east, text=fixb, font=\tiny] at (0.000,-0.360) {$\beta$};
\draw[draw=red!80!black, line width=0.60pt] (0.000,-0.720) -- (1.500,-0.720);
\node[inner sep=1pt, anchor=east, text=fixu!70!black, font=\tiny] at (0.000,-0.720) {$\ub_{1}$};
\node[body, minimum width=0.62cm, minimum height=1.08cm] at (1.760,-0.360) {};
\node[mpoint] at (1.000,-0.720) {};
\end{tikzpicture}} &
\parbox[t]{0.31\textwidth}{\raggedright\textsf{S3}\\{\footnotesize on a floor}\par\smallskip
\begin{tikzpicture}[overviewfig]
\draw[floorline] (1.150,-1.160) -- (1.150,0.220);
\draw[draw=cut, line width=0.80pt] (1.150,-1.160) -- (1.150,-1.320);
\draw[draw=cut, line width=0.80pt] (1.150,0.220) -- (1.310,0.380);
\draw[draw=black!75, line width=0.60pt] (0.000,0.000) -- (1.150,0.000);
\draw[black!75, line width=0.50pt] (0.030,0.065) -- (0.110,0.000) -- (0.030,-0.065);
\draw[draw=black!75, line width=0.60pt] (0.000,-0.360) -- (1.150,-0.360);
\draw[black!75, line width=0.50pt] (0.030,-0.295) -- (0.110,-0.360) -- (0.030,-0.425);
\draw[draw=fixu, line width=0.60pt, densely dashed] (1.150,-0.940) -- (2.450,-0.940);
\node[bubble, minimum width=0.78cm, minimum height=0.36cm] at (2.570,-0.940) {$\mathcal C_{1}$};
\node[mpoint] at (1.150,-0.650) {};
\end{tikzpicture}} \\[14pt]
\multicolumn{3}{@{}l}{$\mathcal P_1 = d_1$}\\[3pt]
\parbox[t]{0.31\textwidth}{\raggedright\textsf{D1}\\{\footnotesize on two non-fixed ends}\par\smallskip
\begin{tikzpicture}[overviewfig]
\draw[draw=red!80!black, line width=0.60pt] (0.000,0.045) -- (1.000,0.045);
\draw[draw=red!80!black, line width=0.60pt] (0.000,-0.045) -- (1.000,-0.045);
\draw[draw=red!80!black, line width=0.60pt] (1.000,0.045) -- (1.500,0.045);
\draw[draw=red!80!black, line width=0.60pt] (1.000,-0.045) -- (1.500,-0.045);
\node[inner sep=1pt, anchor=east, text=red!80!black, font=\tiny] at (0.000,0.000) {$\ub_{1}{=}d_{2}$};
\node[body, minimum width=0.62cm, minimum height=0.36cm] at (1.760,0.000) {};
\node[mpoint, inner sep=2.3pt] at (1.000,0.000) {};
\node[inner sep=1pt, anchor=east, text=red!80!black, font=\fontsize{4.5}{4.5}\selectfont] at (0.920,0.130) {$d_{1}$};
\end{tikzpicture}} &
\parbox[t]{0.31\textwidth}{\raggedright\textsf{D2}\\{\footnotesize where the floor crosses an end}\par\smallskip
\begin{tikzpicture}[overviewfig]
\draw[floorline] (1.150,-1.520) -- (1.150,0.220);
\draw[draw=cut, line width=0.80pt] (1.150,-1.520) -- (1.150,-1.680);
\draw[draw=cut, line width=0.80pt] (1.150,0.220) -- (1.310,0.380);
\draw[draw=black!75, line width=0.60pt] (0.000,0.000) -- (1.150,0.000);
\draw[black!75, line width=0.50pt] (0.030,0.065) -- (0.110,0.000) -- (0.030,-0.065);
\draw[draw=black!75, line width=0.60pt] (0.000,-0.360) -- (1.150,-0.360);
\draw[black!75, line width=0.50pt] (0.030,-0.295) -- (0.110,-0.360) -- (0.030,-0.425);
\draw[draw=white, line width=2.60pt] (1.050,-0.940) -- (1.250,-0.940);
\draw[draw=red!80!black, line width=0.60pt] (0.000,-0.940) -- (2.450,-0.940);
\node[inner sep=1pt, anchor=east, text=red!80!black, font=\tiny] at (0.000,-0.940) {$\beta$};
\draw[draw=fixu, line width=0.60pt, densely dashed] (1.150,-1.300) -- (2.450,-1.300);
\node[bubble, minimum width=0.78cm, minimum height=0.72cm] at (2.570,-1.120) {$\mathcal C_{1}$};
\node[mpoint, inner sep=2.3pt] at (1.150,-0.940) {};
\node[inner sep=1pt, anchor=east, text=red!80!black, font=\fontsize{4.5}{4.5}\selectfont] at (1.070,-0.810) {$d_{1}$};
\end{tikzpicture}} &
\parbox[t]{0.31\textwidth}{\raggedright\textsf{D3L}\\{\footnotesize on a floor vertex where an end ends}\par\smallskip
\begin{tikzpicture}[overviewfig]
\draw[floorline] (1.150,-1.160) -- (1.150,0.220);
\draw[draw=cut, line width=0.80pt] (1.150,-1.160) -- (1.150,-1.320);
\draw[draw=cut, line width=0.80pt] (1.150,0.220) -- (1.310,0.380);
\draw[draw=black!75, line width=0.60pt] (0.000,0.000) -- (1.150,0.000);
\draw[black!75, line width=0.50pt] (0.030,0.065) -- (0.110,0.000) -- (0.030,-0.065);
\draw[draw=red!80!black, line width=0.60pt] (0.000,-0.360) -- (1.150,-0.360);
\node[inner sep=1pt, anchor=east, text=red!80!black, font=\tiny] at (0.000,-0.360) {$\beta$};
\draw[draw=fixu, line width=0.60pt, densely dashed] (1.150,-0.940) -- (2.450,-0.940);
\node[bubble, minimum width=0.78cm, minimum height=0.36cm] at (2.570,-0.940) {$\mathcal C_{1}$};
\node[mpoint, inner sep=2.3pt] at (1.150,-0.360) {};
\node[inner sep=1pt, anchor=east, text=red!80!black, font=\fontsize{4.5}{4.5}\selectfont] at (1.070,-0.230) {$d_{1}$};
\end{tikzpicture}} \\[12pt]
\parbox[t]{0.31\textwidth}{\raggedright\textsf{D3R}\\{\footnotesize on a floor vertex where a connector starts}\par\smallskip
\begin{tikzpicture}[overviewfig]
\draw[floorline] (1.150,-1.160) -- (1.150,0.220);
\draw[draw=cut, line width=0.80pt] (1.150,-1.160) -- (1.150,-1.320);
\draw[draw=cut, line width=0.80pt] (1.150,0.220) -- (1.310,0.380);
\draw[draw=black!75, line width=0.60pt] (0.000,0.000) -- (1.150,0.000);
\draw[black!75, line width=0.50pt] (0.030,0.065) -- (0.110,0.000) -- (0.030,-0.065);
\draw[draw=black!75, line width=0.60pt] (0.000,-0.360) -- (1.150,-0.360);
\draw[black!75, line width=0.50pt] (0.030,-0.295) -- (0.110,-0.360) -- (0.030,-0.425);
\draw[draw=red!80!black, line width=0.60pt] (1.150,-0.940) -- (2.450,-0.940);
\node[bubble, minimum width=0.78cm, minimum height=0.36cm] at (2.570,-0.940) {$\mathcal C_{1}$};
\node[mpoint, inner sep=2.3pt] at (1.150,-0.940) {};
\node[inner sep=1pt, anchor=east, text=red!80!black, font=\fontsize{4.5}{4.5}\selectfont] at (1.070,-0.810) {$d_{1}$};
\end{tikzpicture}} &
\parbox[t]{0.31\textwidth}{\raggedright\textsf{D4}\\{\footnotesize on two floors}\par\smallskip
\begin{tikzpicture}[overviewfig]
\draw[floorline] (1.000,0.220) -- (1.000,-1.170);
\draw[floorline] (1.000,-1.170) -- (1.210,-1.370);
\draw[floorline] (1.210,-1.370) -- (1.000,-1.570);
\draw[floorline] (1.000,-1.570) -- (1.000,-2.240);
\draw[floorline] (1.420,0.220) -- (1.420,-1.170);
\draw[floorline] (1.420,-1.170) -- (1.210,-1.370);
\draw[floorline] (1.210,-1.370) -- (1.420,-1.570);
\draw[floorline] (1.420,-1.570) -- (1.420,-2.240);
\draw[draw=cut, line width=0.80pt] (1.000,-2.240) -- (1.000,-2.400);
\draw[draw=cut, line width=0.80pt] (1.000,0.220) -- (1.160,0.380);
\draw[draw=cut, line width=0.80pt] (1.420,-2.240) -- (1.420,-2.400);
\draw[draw=cut, line width=0.80pt] (1.420,0.220) -- (1.580,0.380);
\draw[draw=black!75, line width=0.60pt] (0.000,0.000) -- (1.000,0.000);
\draw[black!75, line width=0.50pt] (0.030,0.065) -- (0.110,0.000) -- (0.030,-0.065);
\draw[draw=black!75, line width=0.60pt] (0.000,-0.360) -- (1.000,-0.360);
\draw[black!75, line width=0.50pt] (0.030,-0.295) -- (0.110,-0.360) -- (0.030,-0.425);
\draw[draw=white, line width=2.60pt] (0.900,-0.720) -- (1.100,-0.720);
\draw[draw=black!75, line width=0.60pt] (0.000,-0.720) -- (1.420,-0.720);
\draw[black!75, line width=0.50pt] (0.030,-0.655) -- (0.110,-0.720) -- (0.030,-0.785);
\draw[draw=white, line width=2.60pt] (0.900,-1.080) -- (1.100,-1.080);
\draw[draw=black!75, line width=0.60pt] (0.000,-1.080) -- (1.420,-1.080);
\draw[black!75, line width=0.50pt] (0.030,-1.015) -- (0.110,-1.080) -- (0.030,-1.145);
\draw[draw=white, line width=2.60pt] (1.320,-1.660) -- (1.520,-1.660);
\draw[draw=fixu, line width=0.60pt, densely dashed] (1.000,-1.660) -- (2.700,-1.660);
\draw[draw=fixu, line width=0.60pt, densely dashed] (1.420,-2.020) -- (2.700,-2.020);
\node[bubble, minimum width=0.78cm, minimum height=0.72cm] at (2.820,-1.840) {$\mathcal C_{1}$};
\node[mpoint, inner sep=2.3pt] at (1.210,-1.370) {};
\node[inner sep=1pt, anchor=west, text=red!80!black, font=\fontsize{4.5}{4.5}\selectfont] at (1.480,-1.370) {$d_{1}$};
\end{tikzpicture}}
\end{tabular}
    \caption{Processing the next point $\cP_1$ from the list of point conditions, we distinguish different cases for the local structure around the point. The case of $\cP_1$ being a $k$-rational, i.e. simple point condition, leads to cases \case{S1} -- \case{S3} and $\cP_1$ being defined over $k(\sqrt{d_1})$, i.e. a double point condition, leads to cases \case{D1} -- \case{D4}. }
    \label{fig:cases_double_point}
\end{figure}
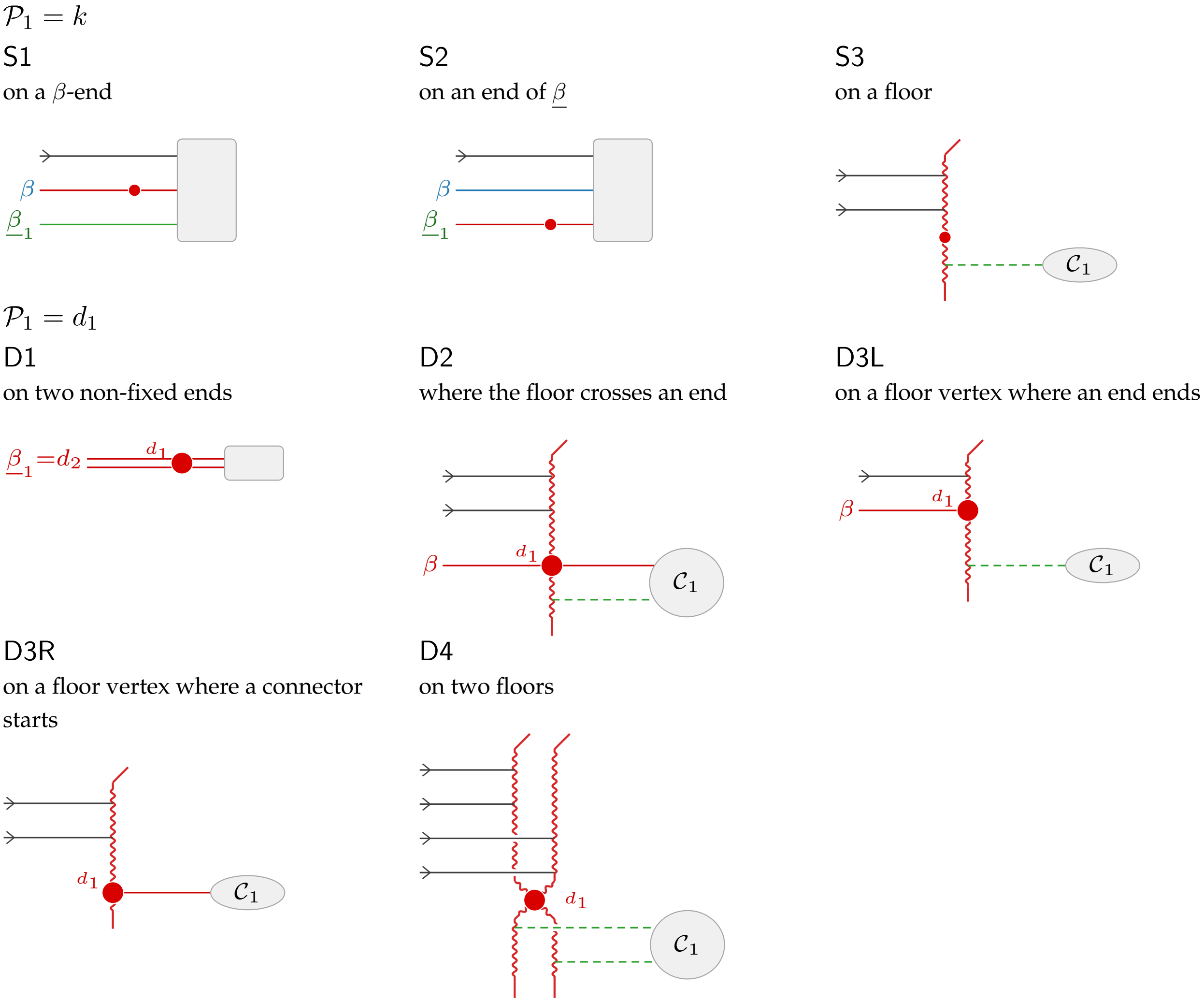

\textit{Consequence:} Our formula is structured as follows: depending on whether we move a simple or a double point we distinguish a much larger number of cases for the local structure of $\Gamma$ around the point, see \cref{fig:cases_double_point}. 

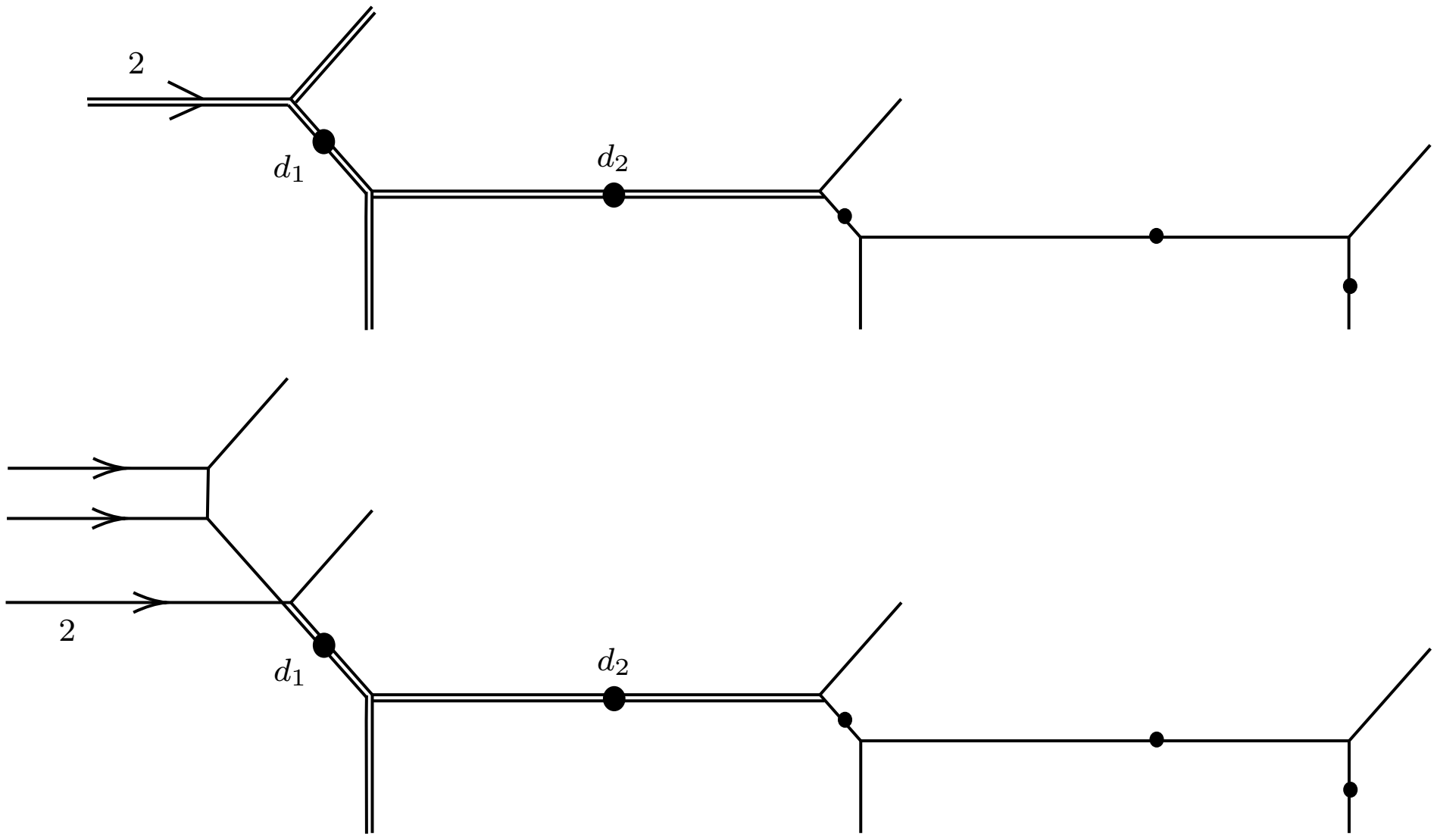
\begin{figure}[ht]
    \centering

    \tikzset{every picture/.style={line width=0.75pt}} %set default line width to 0.75pt        
    
    \begin{tikzpicture}[x=0.75pt,y=0.75pt,yscale=-1,xscale=1]
    %uncomment if require: \path (0,784); %set diagram left start at 0, and has height of 784
    
    %Straight Lines [id:da7616279608817218] 
    \draw    (221.35,160) -- (194.38,190.54) ;
    %Straight Lines [id:da9714352559229926] 
    \draw    (127.15,192.57) -- (193.59,192.57) ;
    %Straight Lines [id:da20564665492391188] 
    \draw    (221.35,221.08) -- (369.66,221.08) ;
    %Straight Lines [id:da778180974944255] 
    \draw    (126.97,190.54) -- (168.09,190.54) -- (194.38,190.54) ;
    %Straight Lines [id:da6708466158952476] 
    \draw    (194.38,190.54) -- (221.35,221.08) ;
    %Shape: Ellipse [id:dp1573784411432555] 
    \draw  [fill={rgb, 255:red, 0; green, 0; blue, 0 }  ,fill opacity=1 ] (543.48,252.54) .. controls (543.48,251.36) and (544.33,250.4) .. (545.37,250.4) .. controls (546.41,250.4) and (547.26,251.36) .. (547.26,252.54) .. controls (547.26,253.72) and (546.41,254.67) .. (545.37,254.67) .. controls (544.33,254.67) and (543.48,253.72) .. (543.48,252.54) -- cycle ;
    %Shape: Ellipse [id:dp8774354969230754] 
    \draw  [fill={rgb, 255:red, 0; green, 0; blue, 0 }  ,fill opacity=1 ] (479.3,235.91) .. controls (479.3,234.73) and (480.15,233.78) .. (481.19,233.78) .. controls (482.23,233.78) and (483.08,234.73) .. (483.08,235.91) .. controls (483.08,237.09) and (482.23,238.05) .. (481.19,238.05) .. controls (480.15,238.05) and (479.3,237.09) .. (479.3,235.91) -- cycle ;
    %Straight Lines [id:da9071337279978391] 
    \draw    (221.35,221.08) -- (221.35,266.89) ;
    %Straight Lines [id:da4648828451708876] 
    \draw    (544.94,236.35) -- (544.94,266.89) ;
    %Straight Lines [id:da9051126923106492] 
    \draw    (396.63,190.54) -- (369.66,221.08) ;
    %Straight Lines [id:da2698765158930926] 
    \draw    (369.66,221.08) -- (383.15,236.35) ;
    %Straight Lines [id:da3436785038646839] 
    \draw    (544.94,236.35) -- (383.15,236.35) ;
    %Shape: Ellipse [id:dp9623966011734534] 
    \draw  [fill={rgb, 255:red, 0; green, 0; blue, 0 }  ,fill opacity=1 ] (298.24,222.39) .. controls (298.24,220.36) and (299.69,218.72) .. (301.48,218.72) .. controls (303.26,218.72) and (304.71,220.36) .. (304.71,222.39) .. controls (304.71,224.41) and (303.26,226.05) .. (301.48,226.05) .. controls (299.69,226.05) and (298.24,224.41) .. (298.24,222.39) -- cycle ;
    %Straight Lines [id:da47686077990276277] 
    \draw    (383.15,236.35) -- (383.15,266.89) ;
    %Straight Lines [id:da9805341863629607] 
    \draw    (571.91,205.81) -- (544.94,236.35) ;
    %Straight Lines [id:da4417500414502523] 
    \draw    (193.59,192.57) -- (219.51,222.04) ;
    %Straight Lines [id:da5350842017842048] 
    \draw    (222.36,161.93) -- (196.09,191.74) ;
    %Straight Lines [id:da27004640592425044] 
    \draw    (219.45,221.31) -- (219.36,229.61) -- (219.45,267.12) ;
    %Straight Lines [id:da4923819683117432] 
    \draw    (221.65,223.11) -- (371.13,223.11) ;
    %Shape: Ellipse [id:dp4914127548361211] 
    \draw  [fill={rgb, 255:red, 0; green, 0; blue, 0 }  ,fill opacity=1 ] (376.06,229.37) .. controls (376.06,228.19) and (376.9,227.23) .. (377.95,227.23) .. controls (378.99,227.23) and (379.83,228.19) .. (379.83,229.37) .. controls (379.83,230.55) and (378.99,231.51) .. (377.95,231.51) .. controls (376.9,231.51) and (376.06,230.55) .. (376.06,229.37) -- cycle ;
    %Shape: Ellipse [id:dp13243534214119945] 
    \draw  [fill={rgb, 255:red, 0; green, 0; blue, 0 }  ,fill opacity=1 ] (202.13,204.7) .. controls (202.13,202.68) and (203.58,201.03) .. (205.36,201.03) .. controls (207.15,201.03) and (208.6,202.68) .. (208.6,204.7) .. controls (208.6,206.72) and (207.15,208.36) .. (205.36,208.36) .. controls (203.58,208.36) and (202.13,206.72) .. (202.13,204.7) -- cycle ;
    %Straight Lines [id:da30078324898958453] 
    \draw    (153.75,184.84) -- (165.26,190.54) ;
    %Straight Lines [id:da36381232183758827] 
    \draw    (164.72,192.58) -- (154.29,197.26) ;
    %Straight Lines [id:da4456389012502331] 
    \draw    (221.44,326.85) -- (194.47,357.39) ;
    %Straight Lines [id:da40034911780981175] 
    \draw    (100.38,329.53) -- (166.82,329.53) ;
    \draw [shift={(139.6,329.53)}, rotate = 180] [color={rgb, 255:red, 0; green, 0; blue, 0 }  ][line width=0.75]    (10.93,-3.29) .. controls (6.95,-1.4) and (3.31,-0.3) .. (0,0) .. controls (3.31,0.3) and (6.95,1.4) .. (10.93,3.29)   ;
    %Straight Lines [id:da7729084827456941] 
    \draw    (221.44,387.93) -- (369.75,387.93) ;
    %Straight Lines [id:da17893226363649484] 
    \draw    (100,357.36) -- (194.47,357.39) ;
    \draw [shift={(153.24,357.38)}, rotate = 180.02] [color={rgb, 255:red, 0; green, 0; blue, 0 }  ][line width=0.75]    (10.93,-3.29) .. controls (6.95,-1.4) and (3.31,-0.3) .. (0,0) .. controls (3.31,0.3) and (6.95,1.4) .. (10.93,3.29)   ;
    %Straight Lines [id:da6200213338959576] 
    \draw    (194.47,357.39) -- (221.44,387.93) ;
    %Shape: Ellipse [id:dp08232263703558196] 
    \draw  [fill={rgb, 255:red, 0; green, 0; blue, 0 }  ,fill opacity=1 ] (543.57,419.39) .. controls (543.57,418.21) and (544.41,417.25) .. (545.46,417.25) .. controls (546.5,417.25) and (547.35,418.21) .. (547.35,419.39) .. controls (547.35,420.57) and (546.5,421.52) .. (545.46,421.52) .. controls (544.41,421.52) and (543.57,420.57) .. (543.57,419.39) -- cycle ;
    %Shape: Ellipse [id:dp38270239460730815] 
    \draw  [fill={rgb, 255:red, 0; green, 0; blue, 0 }  ,fill opacity=1 ] (479.39,402.76) .. controls (479.39,401.58) and (480.24,400.63) .. (481.28,400.63) .. controls (482.32,400.63) and (483.17,401.58) .. (483.17,402.76) .. controls (483.17,403.94) and (482.32,404.9) .. (481.28,404.9) .. controls (480.24,404.9) and (479.39,403.94) .. (479.39,402.76) -- cycle ;
    %Straight Lines [id:da7159468102618824] 
    \draw    (221.44,387.93) -- (221.44,433.74) ;
    %Straight Lines [id:da9759518506829287] 
    \draw    (545.03,403.2) -- (545.03,433.74) ;
    %Straight Lines [id:da03638258709374809] 
    \draw    (396.72,357.39) -- (369.75,387.93) ;
    %Straight Lines [id:da5578710252298555] 
    \draw    (369.75,387.93) -- (383.24,403.2) ;
    %Straight Lines [id:da2631339359621092] 
    \draw    (545.03,403.2) -- (383.24,403.2) ;
    %Shape: Ellipse [id:dp3008353807965166] 
    \draw  [fill={rgb, 255:red, 0; green, 0; blue, 0 }  ,fill opacity=1 ] (298.33,389.24) .. controls (298.33,387.21) and (299.78,385.57) .. (301.57,385.57) .. controls (303.35,385.57) and (304.8,387.21) .. (304.8,389.24) .. controls (304.8,391.26) and (303.35,392.9) .. (301.57,392.9) .. controls (299.78,392.9) and (298.33,391.26) .. (298.33,389.24) -- cycle ;
    %Straight Lines [id:da47259368968531723] 
    \draw    (383.24,403.2) -- (383.24,433.74) ;
    %Straight Lines [id:da10980361316357345] 
    \draw    (572,372.66) -- (545.03,403.2) ;
    %Straight Lines [id:da9337833399759158] 
    \draw    (166.82,329.53) -- (219.6,388.89) ;
    %Straight Lines [id:da21558994717366242] 
    \draw    (193.38,283.09) -- (167.12,312.9) ;
    %Straight Lines [id:da4329828278188992] 
    \draw    (219.54,388.16) -- (219.45,396.46) -- (219.54,433.97) ;
    %Straight Lines [id:da784890412200405] 
    \draw    (221.74,389.96) -- (371.22,389.96) ;
    %Shape: Ellipse [id:dp5589483998097105] 
    \draw  [fill={rgb, 255:red, 0; green, 0; blue, 0 }  ,fill opacity=1 ] (376.15,396.22) .. controls (376.15,395.04) and (376.99,394.08) .. (378.04,394.08) .. controls (379.08,394.08) and (379.92,395.04) .. (379.92,396.22) .. controls (379.92,397.4) and (379.08,398.36) .. (378.04,398.36) .. controls (376.99,398.36) and (376.15,397.4) .. (376.15,396.22) -- cycle ;
    %Shape: Ellipse [id:dp7744880735704782] 
    \draw  [fill={rgb, 255:red, 0; green, 0; blue, 0 }  ,fill opacity=1 ] (202.22,371.55) .. controls (202.22,369.53) and (203.67,367.88) .. (205.45,367.88) .. controls (207.24,367.88) and (208.69,369.53) .. (208.69,371.55) .. controls (208.69,373.57) and (207.24,375.21) .. (205.45,375.21) .. controls (203.67,375.21) and (202.22,373.57) .. (202.22,371.55) -- cycle ;
    %Straight Lines [id:da7555141770306687] 
    \draw    (100.68,312.9) -- (167.12,312.9) ;
    \draw [shift={(139.9,312.9)}, rotate = 180] [color={rgb, 255:red, 0; green, 0; blue, 0 }  ][line width=0.75]    (10.93,-3.29) .. controls (6.95,-1.4) and (3.31,-0.3) .. (0,0) .. controls (3.31,0.3) and (6.95,1.4) .. (10.93,3.29)   ;
    %Straight Lines [id:da07543402656099218] 
    \draw    (167.12,312.9) -- (166.82,329.53) ;
    
    % Text Node
    \draw (116.07,361.62) node [anchor=north west][inner sep=0.75pt]  [font=\scriptsize] [align=left] {$\displaystyle 2$};
    % Text Node
    \draw (138.99,173.8) node [anchor=north west][inner sep=0.75pt]  [font=\scriptsize] [align=left] {$\displaystyle 2$};
    % Labels of the two double points (top and bottom picture)
    \draw (201.5,207.5) node [anchor=north east][inner sep=0.75pt]  [font=\scriptsize] {$d_1$};
    \draw (301.48,216) node [anchor=south][inner sep=0.75pt]  [font=\scriptsize] {$d_2$};
    \draw (201.6,374.4) node [anchor=north east][inner sep=0.75pt]  [font=\scriptsize] {$d_1$};
    \draw (301.57,382.9) node [anchor=south][inner sep=0.75pt]  [font=\scriptsize] {$d_2$};

    \end{tikzpicture}

    \caption{On top: the double point $d_2$ lies on a twin edge. Below: the edge carrying $d_2$ is double but not twin.}
    \label{fig:double_vs_twin}
\end{figure}

\textbf{Twin trees:}  
If a double point condition forces two edges of a tropical curve $\Gamma$ to coincide in $\RR^2$ then we still need to distinguish if these two branches of $\Gamma$ are actually interchangeable by an involution of $\Gamma$ commuting with its embedding into $\RR^2$ (then they are \emph{twin}) or if they are merely branches defined over an extension of the base field without actually being conjugate (then they are \emph{double}). The distinction between double and twin edges impacts the multiplicity of the edge and the challenge is that the question for twin vs. double cannot be resolved locally, see \cref{fig:double_vs_twin}. 

\textit{Solution:} We observe that tropical multiplicities have the curious structure that the multiplicity of twin trees collapses as the multiplicity of two double branches when multiplied with $\gw{2, 2d}$ for $d$ taken from any double point contained in that part of the tropical curve. This motivates the philosophy of using twin tree multiplicities by default and adding in the remaining factor $\gw{2, 2d}$ precisely when it becomes clear that structure cannot actually be twin. 

\textbf{Reducible curve counting:}
If moving a point condition to the far left moves a floor of the tropical curve with it, then the recursion works by cutting off that floor and recursing into the counts of whatever components are cut loose by this operation. If there are $\omega$ many components and each component is characterized by some data $\cC_i$ consisting of degree, number of fixed and non-fixed ends, and point conditions satisfied by this components, then we are asking to compute a count of reducible curves 
\[ N^{\Aone, \trop}( \cC_1 \mid \cdots \mid \cC_\omega). \]
In the classical formula \cite{GM052} the count of reducible curves is simply the product over the results of smaller counting problems, 
\[ N^{\Aone, \trop}( \cC_1 \mid \cdots \mid \cC_\omega) = \frac{1}{\sigma} \prod_{i = 1}^\omega N^{\Aone} (\cC_i) \]
%{\color{green}do we want a $\frac{1}{\sigma}$ here?} \Felix{Yes.}
where the product hints at a certain independence of these sub-counts. This is no longer true in the presence of double point conditions since these might be shared by components further down the recursion or two components may even form a twin tree. 
In fact, developing a tropical count for reducible curves is a significant problem in the current article.

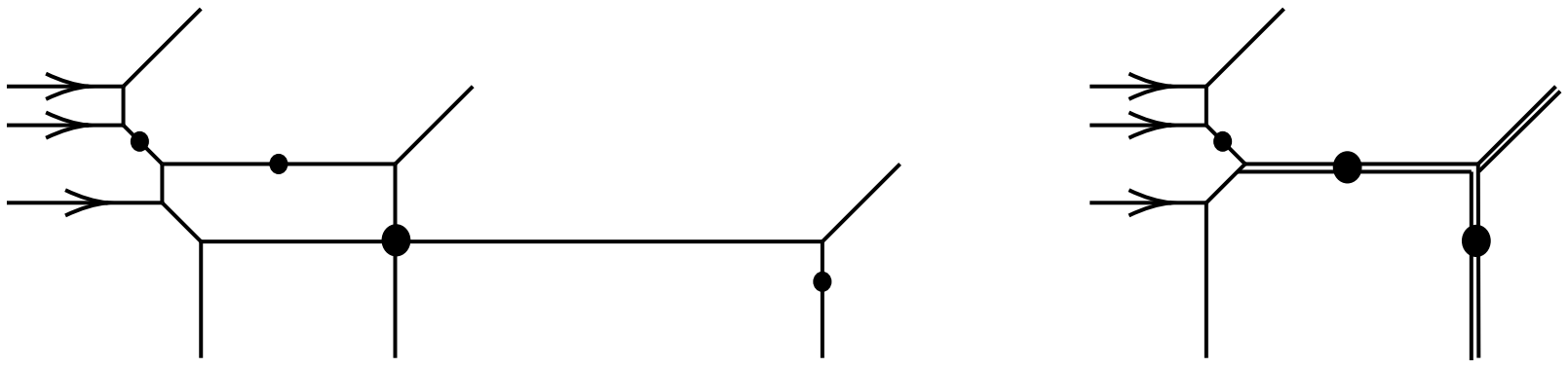
\begin{figure}[ht]
    \centering

    \tikzset{every picture/.style={line width=0.75pt}} %set default line width to 0.75pt        
    
    \begin{tikzpicture}[x=0.75pt,y=0.75pt,yscale=-1,xscale=1]
    %uncomment if require: \path (0,784); %set diagram left start at 0, and has height of 784
    
    %Straight Lines [id:da2631339359621092] 
    \draw    (160,470) -- (100,470) ;
    %Shape: Ellipse [id:dp3008353807965166] 
    \draw  [fill={rgb, 255:red, 0; green, 0; blue, 0 }  ,fill opacity=1 ] (157,489.67) .. controls (157,487.64) and (158.45,486) .. (160.24,486) .. controls (162.02,486) and (163.47,487.64) .. (163.47,489.67) .. controls (163.47,491.69) and (162.02,493.33) .. (160.24,493.33) .. controls (158.45,493.33) and (157,491.69) .. (157,489.67) -- cycle ;
    %Straight Lines [id:da9337833399759158] 
    \draw    (100,480) -- (110,490) ;
    %Straight Lines [id:da4329828278188992] 
    \draw    (110,490) -- (110,520) ;
    %Shape: Ellipse [id:dp5589483998097105] 
    \draw  [fill={rgb, 255:red, 0; green, 0; blue, 0 }  ,fill opacity=1 ] (92.33,464.2) .. controls (92.33,463.01) and (93.18,462.06) .. (94.22,462.06) .. controls (95.26,462.06) and (96.11,463.01) .. (96.11,464.2) .. controls (96.11,465.38) and (95.26,466.33) .. (94.22,466.33) .. controls (93.18,466.33) and (92.33,465.38) .. (92.33,464.2) -- cycle ;
    %Straight Lines [id:da620379206293319] 
    \draw    (100,470) -- (100,480) ;
    %Straight Lines [id:da32664717090176143] 
    \draw    (90,460) -- (100,470) ;
    %Straight Lines [id:da09553208475222841] 
    \draw    (90,450) -- (90,460) ;
    %Straight Lines [id:da14815768085462566] 
    \draw    (270,490) -- (110,490) ;
    %Straight Lines [id:da5394897541885515] 
    \draw    (60,460) -- (90,460) ;
    \draw [shift={(81,460)}, rotate = 180] [color={rgb, 255:red, 0; green, 0; blue, 0 }  ][line width=0.75]    (10.93,-3.29) .. controls (6.95,-1.4) and (3.31,-0.3) .. (0,0) .. controls (3.31,0.3) and (6.95,1.4) .. (10.93,3.29)   ;
    %Straight Lines [id:da19039547419808567] 
    \draw    (60,480) -- (100,480) ;
    \draw [shift={(86,480)}, rotate = 180] [color={rgb, 255:red, 0; green, 0; blue, 0 }  ][line width=0.75]    (10.93,-3.29) .. controls (6.95,-1.4) and (3.31,-0.3) .. (0,0) .. controls (3.31,0.3) and (6.95,1.4) .. (10.93,3.29)   ;
    %Straight Lines [id:da3940916950471922] 
    \draw    (60,450) -- (90,450) ;
    \draw [shift={(81,450)}, rotate = 180] [color={rgb, 255:red, 0; green, 0; blue, 0 }  ][line width=0.75]    (10.93,-3.29) .. controls (6.95,-1.4) and (3.31,-0.3) .. (0,0) .. controls (3.31,0.3) and (6.95,1.4) .. (10.93,3.29)   ;
    %Straight Lines [id:da9934146620356183] 
    \draw    (90,450) -- (110,430) ;
    %Straight Lines [id:da5464234064445617] 
    \draw    (160,470) -- (160,520) ;
    %Straight Lines [id:da8735117939679139] 
    \draw    (160,470) -- (180,450) ;
    %Straight Lines [id:da683361735627678] 
    \draw    (270,490) -- (270,520) ;
    %Straight Lines [id:da9780869262135902] 
    \draw    (270,490) -- (290,470) ;
    %Shape: Ellipse [id:dp7210639471688745] 
    \draw  [fill={rgb, 255:red, 0; green, 0; blue, 0 }  ,fill opacity=1 ] (128.11,470) .. controls (128.11,468.82) and (128.96,467.86) .. (130,467.86) .. controls (131.04,467.86) and (131.89,468.82) .. (131.89,470) .. controls (131.89,471.18) and (131.04,472.14) .. (130,472.14) .. controls (128.96,472.14) and (128.11,471.18) .. (128.11,470) -- cycle ;
    %Shape: Ellipse [id:dp5306671684968356] 
    \draw  [fill={rgb, 255:red, 0; green, 0; blue, 0 }  ,fill opacity=1 ] (268.11,500.33) .. controls (268.11,499.15) and (268.96,498.2) .. (270,498.2) .. controls (271.04,498.2) and (271.89,499.15) .. (271.89,500.33) .. controls (271.89,501.51) and (271.04,502.47) .. (270,502.47) .. controls (268.96,502.47) and (268.11,501.51) .. (268.11,500.33) -- cycle ;
    %Straight Lines [id:da9131212823586787] 
    \draw    (438.86,470) -- (378.86,470) ;
    %Shape: Ellipse [id:dp8916771536454371] 
    \draw  [fill={rgb, 255:red, 0; green, 0; blue, 0 }  ,fill opacity=1 ] (435.14,489.81) .. controls (435.14,487.79) and (436.59,486.15) .. (438.38,486.15) .. controls (440.17,486.15) and (441.61,487.79) .. (441.61,489.81) .. controls (441.61,491.84) and (440.17,493.48) .. (438.38,493.48) .. controls (436.59,493.48) and (435.14,491.84) .. (435.14,489.81) -- cycle ;
    %Straight Lines [id:da47464225410900196] 
    \draw    (368.86,480) -- (368.86,520) ;
    %Shape: Ellipse [id:dp15488547423119992] 
    \draw  [fill={rgb, 255:red, 0; green, 0; blue, 0 }  ,fill opacity=1 ] (371.19,464.2) .. controls (371.19,463.01) and (372.04,462.06) .. (373.08,462.06) .. controls (374.12,462.06) and (374.97,463.01) .. (374.97,464.2) .. controls (374.97,465.38) and (374.12,466.33) .. (373.08,466.33) .. controls (372.04,466.33) and (371.19,465.38) .. (371.19,464.2) -- cycle ;
    %Straight Lines [id:da9591729280646873] 
    \draw    (378.86,470) -- (368.86,480) ;
    %Straight Lines [id:da3466324648471524] 
    \draw    (368.86,460) -- (378.86,470) ;
    %Straight Lines [id:da04512642944987444] 
    \draw    (368.86,450) -- (368.86,460) ;
    %Straight Lines [id:da07600989961603966] 
    \draw    (437.11,472) -- (430.86,472) -- (376.86,472) ;
    %Straight Lines [id:da3559510668841739] 
    \draw    (338.86,460) -- (368.86,460) ;
    \draw [shift={(359.86,460)}, rotate = 180] [color={rgb, 255:red, 0; green, 0; blue, 0 }  ][line width=0.75]    (10.93,-3.29) .. controls (6.95,-1.4) and (3.31,-0.3) .. (0,0) .. controls (3.31,0.3) and (6.95,1.4) .. (10.93,3.29)   ;
    %Straight Lines [id:da5234773159451293] 
    \draw    (338.86,480) -- (368.86,480) ;
    \draw [shift={(359.86,480)}, rotate = 180] [color={rgb, 255:red, 0; green, 0; blue, 0 }  ][line width=0.75]    (10.93,-3.29) .. controls (6.95,-1.4) and (3.31,-0.3) .. (0,0) .. controls (3.31,0.3) and (6.95,1.4) .. (10.93,3.29)   ;
    %Straight Lines [id:da18421724794268024] 
    \draw    (338.86,450) -- (368.86,450) ;
    \draw [shift={(359.86,450)}, rotate = 180] [color={rgb, 255:red, 0; green, 0; blue, 0 }  ][line width=0.75]    (10.93,-3.29) .. controls (6.95,-1.4) and (3.31,-0.3) .. (0,0) .. controls (3.31,0.3) and (6.95,1.4) .. (10.93,3.29)   ;
    %Straight Lines [id:da6670454415015759] 
    \draw    (368.86,450) -- (388.86,430) ;
    %Straight Lines [id:da8272172244166873] 
    \draw    (438.86,470) -- (439,519.97) ;
    %Straight Lines [id:da8776736829470668] 
    \draw    (438.86,470) -- (458.86,450) ;
    %Straight Lines [id:da2611889089487277] 
    \draw    (437.11,472) -- (437.11,520.59) ;
    %Straight Lines [id:da8625502542356636] 
    \draw    (439.04,471.93) -- (460,451.25) ;
    %Shape: Ellipse [id:dp7112068823287643] 
    \draw  [fill={rgb, 255:red, 0; green, 0; blue, 0 }  ,fill opacity=1 ] (401.96,470.86) .. controls (401.96,468.83) and (403.41,467.19) .. (405.19,467.19) .. controls (406.98,467.19) and (408.43,468.83) .. (408.43,470.86) .. controls (408.43,472.88) and (406.98,474.52) .. (405.19,474.52) .. controls (403.41,474.52) and (401.96,472.88) .. (401.96,470.86) -- cycle ;

    \end{tikzpicture}

    \caption{On the left: two irreducible components share a double point condition. On the right: two components are in fact the branches of a twin tree.}
    \label{fig:placeholder}
\end{figure}

\textit{Solution:} We always break down the remainder of the curve into irreducible components, potentially by resolving double points into two simple point conditions. Such resolutions must be tracked at the time of splitting off the components. At the same time the reducible curve count must be aware about which components are formally identical and might turn out twin in the end, and must consider this when assembling the reducible count from the individual $N^{\Aone, \trop}(\cC_i)$. \cref{sec:reducible_count} is devoted to this.

\textbf{Distributing double and simple point conditions:}
When breaking off a floor, the classical Caporaso--Harris formula breaks the counting problem into smaller instances by distributing the remaining point conditions onto the newly created components. Since neither combinatorics nor the multiplicities further down in the recursion depend on this choice, the choice itself merely shows up as a combinatorial factor in the form of a multinomial coefficient. 
In the present article, the situation is very different: double points each come with a unique field extension $k \subseteq k(\sqrt{d_i})$ and $d_i$'s assigned to various components will show up in their multiplicities. Moreover, handling reducible counts requires us to be able to distribute a double point to two different components.

\textit{Solution:} 
Double points corresponding to the quadratic field extension $k(\sqrt{d_i})$ come with the extra information $d_i$. In the ordered sequence of points we encode these as formal symbols $d_i$ and we specify rules in \cref{sec:choosing_half_d} for splitting them across different components by using formal symbols $\frac{1}{2}d_i$.

%We adapt and further develop a notion of arithmetically enriched binomial coefficient {\color{green} refer to where this was used before}. Geometrically, it allows to choose $l$ points out of $n$ geometric points, even when they are bound as $< n$ scheme-theoretic points. The mechanism is to always base change to the smallest extension field which resolves enough Galois-orbits to make the choice of $l$ geometric points possible. This is developed in \cref{sec:GW_binomial_coeff}.

\textbf{Handling arithmetic information:}
Quadratically enriched tropical multiplicities of vertices and edges often depend on the field extensions over which the point conditions fixing the neighborhood are defined. 

\textit{Solution:} Our formula stores in the list $\alpha$ of fixed ends arithmetic information, that is the formal symbol $d_i$ from the quadratic field extension $k(\sqrt{d_i})$. Moreover, any non-fixed ends created throughout the recursion by cutting floors also carry arithmetic information about the floor where they originate. This makes them fundamentally different from the non-fixed ends which start the recursion which are not leading to any floor at all. Refining the book-keeping of non-fixed ends we use a list $\ubeta$ for newly created ends and a mere count $\beta$ for those ends from the beginning of the recursion. In particular, the splitting of the non-fixed ends across two data structures $\beta$ and $\ubeta$ makes our recursion appear very different then the original \cite{GM052}. We devote \cref{sec:classicalCHrevisited} to reformulating the classical recursion with this new perspective without yet introducing the additional complication of arithmetic information. 
In the end both refinements combined ensure that at every step of the computation enough arithmetic information to compute the local contribution to the tropical multiplicity is available. Moreover, this is also indispensable information to resolve questions on double vs. twin.

\begin{table}[ht]
    \centering
    \begin{tabular}{c|p{0.8\textwidth}}
        $r$ & number of $k$-rational point conditions in the counting problem \\
        $s$ & number of point conditions defined over quadratic field extensions of $k$ \\
        $d_i$ & elements of $k$ defining the field extensions of the double point conditions. These field extensions are $k(\sqrt{d_i})$ for $i=1,\ldots,s$. \\
        \hline
        $\gw{a}$& the class of $(x,y)\mapsto axy$ in the Grothendieck--Witt ring $\GW(k)$\\
        $h$& $=\gw{1}+\gw{-1}\in \GW(k)$ the hyperbolic form\\ 
        $\langle 2, 2d\rangle$   & $=\gw{2} + \gw{2d} \in \GW(k)$  \\
        \hline
        $(\Gamma, f)$ & parametrized tropical curve $f : \Gamma \to \RR^2$ \\
        \hline
        $\Delta$ & Newton polygon and hence degree, see \cref{fig-degrees} \\
        $k$ & base field. Also used as formal symbol to denote a simple $k$-rational point. \\
         $\cP$ & $= (\cP_1, \ldots, \cP_{r+s})$ totally ordered list of formal symbols representing point conditions where each $\cP_i$ is either a $k$ for a simple point or $d_i$ for double point condition\\
        $\alpha$ & list of fixed ends. In the base version it is a list of numbers, for the arithmetic version it is a list of sets of symbols $k$ and $d_i$, where the indexing of $\alpha$ corresponds to the weight of the ends carrying the symbols. \\
        $\beta$ & list of non-fixed and non-named ends. These are ends coming from the beginning of the recursion. It is always a list of numbers counting for each weight $m$ the number of ends of this weight. \\
        $\ubeta$ & list of non-fixed and named ends. These are ends created during the recursion. Same format like $\alpha$. \\
        $\cC$ & curve data package containing $(\Delta, \alpha, \beta, \ubeta, \cP)$, see \cref{def:curve_data} \\
        \hline
        $m$ & used habitually for the weight of and edge and hence indexing the lists $\alpha$, $\beta$, $\ubeta$ \\
        $\omega$ & used habitually for number of connected components in a reducible curve count \\
        \hline
        %$\rk \alpha$ & $= (\rk \alpha_1, \rk \alpha_2, \ldots)$, i.e. list of ranks of a list of $k$-algebras \\
        $|\alpha|$ & $=\sum_m|\alpha_m|$ where $|\alpha_m|$ counts the elements of $\alpha_m$ where $k$ counts as $1$ (since it corresponds to a simple point) and $d_i$ counts as $2$ (since it corresponds to a double point)\\
        $|\beta|$&$= \sum_m\beta_m$ \\
        $|\ubeta|$&$= \sum_m|\ubeta_m|$ defined in the same way as $|\alpha|$\\
        $I\alpha$ &$=\sum_m m\cdot |\alpha_m|$ total weight of fixed ends\\
        $I\beta$& $=\sum_m m\cdot \beta_m$\\
        $I\ubeta_m$&$=\sum_mm\cdot |\ubeta_m|$
    \end{tabular}
    \caption{Notations used throughout the paper.}
    \label{tab:notation}
\end{table}

%{\color{green} There is still notation in the classical CH formula revisited which is not listed here eg $\alpha\le \beta$ or $I^\alpha$. Should we also add this or will this be too much?}

\subsection*{AI Disclosure} We provide an implementation of the algorithm described in this paper and this implementation was achieved using an AI coding assistant. The structure and design of the algorithm is entirely due to the authors. Moreover, AI was used to produce some of the visualizations in this article and to improve the overall writing and consistency.
    
\subsection*{Acknowledgements}
We thank Johannes Rau and Vincenzo Reda for useful discussions.

 The second author acknowlegdes support by the Deutsche Forschungsgemeinschaft (DFG, German Research Foundation) through the Collaborative Research Centre TRR 195 \emph{Symbolic Tools in Mathematics and their Application}, project number 286237555.
The third author acknowledges support by Deutsche Forschungsgemeinschaft (DFG, German Research Foundation) through the Colla\-borative Research Centre TRR 326 \textit{Geometry and Arithmetic of Uniformized Structures}, project number 444845124.

\section{The tropical counts}

In this section, we briefly recall the definition of quadratically enriched counts of tropical rational stable maps satisfying double and single point conditions as introduced in \cite[Section~4]{JPMPR25}. We slightly generalize this definition so that in one direction, higher end weights, and fixed ends, are allowed. This is purely formal but necessary for the description of the Caporaso--Harris recursion.

We work with \emph{tropical stable maps} (also called parametrized tropical plane curves) consisting of a tuple $(\Gamma,f)$, where $\Gamma$ is an abstract rational tropical curve (i.e.\ a metric tree with ends) and $f:\Gamma \rightarrow \mathbb{R}^2$ maps it into the plane such that the image $f(\Gamma)$ is a plane tropical curve, i.e.\ \emph{dual to a subdivision of its Newton polygon}. 
More precisely, $f$ is a continuous map which is locally integer-affine linear, such that the balancing condition is satisfied at each vertex. Direction vectors of edges factor as \emph{weight} times the primitive direction.
The marked ends are contracted and will be required to meet point conditions.

\begin{figure}[t]
    \centering

    \tikzset{every picture/.style={line width=0.75pt}} %set default line width to 0.75pt  
    
    \begin{tikzpicture}[x=0.75pt,y=0.75pt,yscale=-1,xscale=1]
        %uncomment if require: \path (0,784); %set diagram left start at 0, and has height of 784
        
        %Straight Lines [id:da22488828079766976] 
        \draw    (100,320) -- (160,320) ;
        %Straight Lines [id:da7627171669854459] 
        \draw    (100,260) -- (160,320) ;
        %Straight Lines [id:da5756707947358602] 
        \draw[line width=2pt, line cap=round]    (100,260) -- (100,320) ; % left edge L(Delta)
        %Straight Lines [id:da9997138103611632] 
        \draw[line width=2pt, line cap=round]    (190,260) -- (190,320) ; % left edge L(Delta)
        %Straight Lines [id:da1463268820380037] 
        \draw    (220,260) -- (220,320) ;
        %Straight Lines [id:da3813498526308895] 
        \draw    (190,320) -- (220,320) ;
        %Straight Lines [id:da9794886116961343] 
        \draw    (190,260) -- (220,260) ;
        %Straight Lines [id:da48707772036746955] 
        \draw[line width=2pt, line cap=round]    (250,260) -- (250,320) ; % left edge L(Delta)
        %Straight Lines [id:da1635538309158575] 
        \draw    (250,320) -- (280,320) ;
        %Straight Lines [id:da6181016260831804] 
        \draw    (250,260) -- (280,290) ;
        %Straight Lines [id:da24399764393369416] 
        \draw    (280,290) -- (280,320) ;
        %Straight Lines [id:da8857257609495386] 
        \draw[line width=2pt, line cap=round]    (349,260) -- (349,300) ; % left edge L(Delta)
        %Straight Lines [id:da09988891433204528] 
        \draw    (369,320) -- (379,320) ;
        %Straight Lines [id:da015764203649512254] 
        \draw    (349,260) -- (379,290) ;
        %Straight Lines [id:da8829103306895784] 
        \draw    (379,290) -- (379,320) ;
        %Straight Lines [id:da1160838916628052] 
        \draw    (349,300) -- (369,320) ;
        %Straight Lines [id:da3520111473953771] 
        \draw[line width=2pt, line cap=round]    (470,270) -- (470,300) ; % left edge L(Delta)
        %Straight Lines [id:da5972712465708573] 
        \draw    (490,320) -- (500,320) ;
        %Straight Lines [id:da9017138079474292] 
        \draw    (480,270) -- (500,290) ;
        %Straight Lines [id:da6648772206275926] 
        \draw    (500,290) -- (500,320) ;
        %Straight Lines [id:da43000352617885995] 
        \draw    (470,300) -- (490,320) ;
        %Straight Lines [id:da5713851135656292] 
        \draw    (470,270) -- (480,270) ;

    \end{tikzpicture}

    \caption{The dual polygons of degrees of smooth toric del Pezzo  surfaces. The projective plane $\mathbb{P}^2$, the product $\mathbb{P}^1\times\mathbb{P}^1$, and the blow up of $\mathbb{P}^2$ at one, two or three points, respectively. The left edge $L(\Delta)$ of each polygon is highlighted in bold.}
    \label{fig-degrees}
\end{figure}
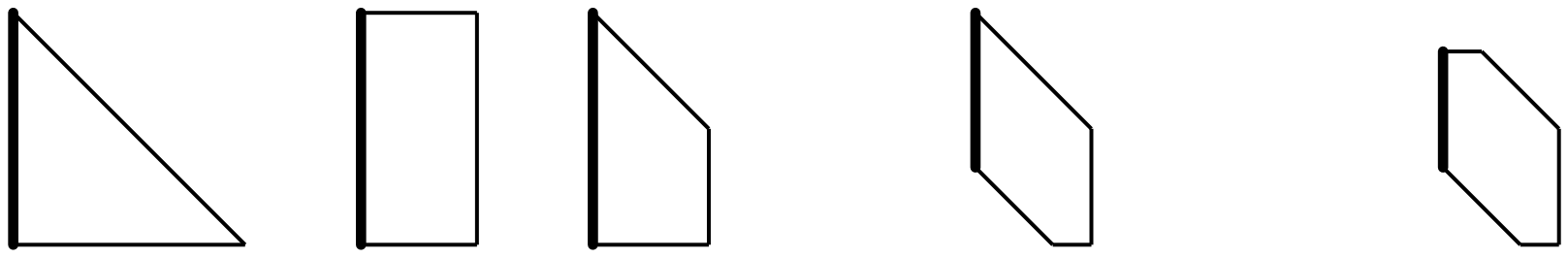

For more details and background on tropical curves and stable maps, we refer to \cite[Section~2]{JPMPR25} and \cite{CMR23, RGST05, BS14, MS15}.
Our notation follows our previous paper \cite{JPMPR25} except for the use of degree: there, we worked with Newton fans consisting of directions for the ends whose normals form a polygon. To adapt the notation to our situation, we use the dual polygon $\Delta$ as our notion of degree. The possible degrees are depicted in Figure \ref{fig-degrees}. 
In each case, we denote by $L(\Delta)$ the lattice length of the left vertical side of $\Delta$. 

For the ends dual to the left side $L(\Delta)$, we allow different weights, which will be encoded in the sequences $\alpha$, $\beta$ and $\underline{\beta}$ introduced below. For ends dual to any other side of the polygon, we insist that their weights are one.

We require double and single point conditions: a double point condition has to be met by two marked contracted ends and has to be decorated by a $d$ corresponding to $k\subset k(\sqrt{d})$. A simple point condition has to be met by one marked end and is not decorated. 

We require throughout this article our point conditions to be \emph{horizontally stretched}, to meet the requirements of the correspondence in \cite{JPMPR25}. 
Our tropical counting problems depend on the following package of data:
\begin{enumerate}
    \item A degree (i.e.\ Newton polygon) $\Delta$ as in  \cref{fig-degrees}.
    %\item A field $k$.
    
    \item For every $m \in \NN$, $\alpha_m$ is a multiset of symbols $k$ and $d_i$. These can be viewed as very far left point conditions that fix the positions of ends.
    The number of fixed ends of weight $m$ is just the number of elements of $\alpha_m$ with $k$'s counted once and $d_i$'s counted twice.
    
    \item For all $m\in \NN$, $\beta_m\in \NN$ stands for the number of non-fixed  non-named ends of weight $m$.
     By \emph{non-named} ends we mean ends that exist since the beginning of the recursion and do not need to be equipped with information concerning the floor on which they originate, see the passage on ''Handling arithmetic information'' in the introduction. 
     These do not carry any arithmetic information.
     
    \item For every $m \in \NN$, $\ubeta_{m}$ is a multiset of symbols $k$ and $d_i$ carrying information about non-fixed ends of weight $m$ originating from floors which have been cut off in a previous round of the recursion (see the passage ''Handling arithmetic information'' in the introduction). We call them \emph{named} ends.
       The number of named non-fixed ends of weight $m$ is simply the number of elements in $\ubeta_m$.
       
    \item A tuple $\cP = (\cP_1, \ldots, \cP_{r+s})$ which is an ordered tuple of symbols $k$ and $d_i$, where a $k$ corresponds to a simple point and a $d_i$ corresponds to a double point. The tuple $\cP$ contains precisely $r$ times $k$ and $s$ unique $d_i$ for $i = 1, \ldots, s$. 
\end{enumerate}

\begin{definition} \label{def:curve_data}
    We call a tuple of all the data described above 
    \[ \cC = (\Delta, \alpha, \beta, \ubeta, \cP) \]
    a \emph{curve data package}. The package $\cC$ is valid if it satisfies the following conditions:
    \begin{enumerate}
        \item It includes the correct number of point conditions:
        $$\sum_{i = 1}^{r+s} | \cP_i| = r + 2s = \#\Delta - 1 -  I\alpha- \sum_m (m-1)\cdot \big(\beta_m+ |\ubeta_m|\big).$$

        \item It has the correct number of ends:
        $$I\alpha + I\beta + I\ubeta = I\alpha+ \sum_m m\cdot \big(\beta_m+ |\ubeta_m|\big) = L(\Delta),$$
    where $L(\Delta)$ is the lattice length of the left side of $\Delta$.
    \end{enumerate}
\end{definition}

\begin{figure}[t]
    \begin{center}
        \tikzset{every picture/.style={line width=0.75pt}} %set default line width to 0.75pt
\setlength\tabcolsep{0.5cm}
\begin{tabular}{c c c c c}
    \begin{tikzpicture}
        \path[draw] (0,0) --+ (90:1);
        \path[draw] (0,0) --+ (210:1);
        \path[draw] (0,0) --+ (-30:1);
        \fatpoint{0, 0}
        \node[anchor=south west, inner sep=1.5pt, font=\footnotesize] at (0.08,0.08) {$d_v$};
        \draw (0, -1) node {\crtcrossreflabel{(A)}[fatPointOnVertex]};
    \end{tikzpicture}
    &
    \begin{tikzpicture}
        \path[draw] (30:-1) -- (30:1);
        \path[draw] (60:-1) -- (60:1);
        \fatpoint{0, 0}
        \draw (0, -1) node {\crtcrossreflabel{(B)}[fatPointOnParallelogram]};
    \end{tikzpicture}
    &
    \begin{tikzpicture}
        \path[draw] (0,0) -- (135:0.5);
        \path[draw] (0,0) -- (-135:0.5);
        \path[draw, double] (0,0) -- (1,0);
        \fatpoint{0.5, 0}
        \node[anchor=south, inner sep=1.5pt, font=\footnotesize] at (0.5,0.08) {$d_{\elev}$};
        \draw (0.5, -1) node {\crtcrossreflabel{(C)}[fourValentVertex]};
    \end{tikzpicture}
    &
    \begin{tikzpicture}
        \path[draw, double] (30:-1) -- (30:0.7);
        \path[draw] (60:-1) -- (60:0.7);
        \fatpoint{30:-0.6}
        \thinpoint{60:-0.6}
        \draw (0, -1) node {\crtcrossreflabel{(D)}[parallelogramWithOneDoubleEdge]};
    \end{tikzpicture} 
    &
    \begin{tikzpicture}
        \path[draw, double] (30:-1) -- (30:0.7);
        \path[draw, double] (60:-1) -- (60:0.7);
        \fatpoint{30:-0.6}
        \fatpoint{60:-0.6}
        \draw (0, -1) node {\crtcrossreflabel{(E)}[parallelogramWithTwoDoubleEdges]};
    \end{tikzpicture}
    \\[1cm]
    \begin{tikzpicture}
        \path[draw] (0,\doubleedgesep) --+ (135:0.5);
        \path[draw] (0,\doubleedgesep) --+ (-90:0.5);
        \path[draw] (0,\doubleedgesep) -- (1,\doubleedgesep);
        \path[draw] (-0.5, -\doubleedgesep) -- (1, -\doubleedgesep);
        \fatpoint{0.5, 0}
        \draw (0.5, -1) node {\crtcrossreflabel{(F)}[triangleWithMergedEdge]};
    \end{tikzpicture}
    &
    \begin{tikzpicture}
        % reflected in the antidiagonal, so that the elevator points to the right as in (C), (I)
        \path[draw] (-\doubleedgesep,0) --+ (135:0.5);
        \path[draw, double] (-\doubleedgesep,0) -- (1,0);
        \path[draw] (-\doubleedgesep,0) -- (-\doubleedgesep,-0.7);
        \path[draw] (\doubleedgesep, 0.5) -- (\doubleedgesep, -0.7);
        \fatpoint{0, -0.4}
        \fatpoint{0.5, 0}
        \node[anchor=south, inner sep=1.5pt, font=\footnotesize] at (0.5,0.08) {$d_{\elev}$};
        \draw (0.5, -1) node {\crtcrossreflabel{(G)}[fourValentVertexWithMergedEdge]};
    \end{tikzpicture}
    &
    \begin{tikzpicture}
        \path[draw] (\doubleedgesep,\doubleedgesep) --+ (135:0.5);
        \path[draw] (\doubleedgesep,\doubleedgesep) -- (\doubleedgesep, -0.7);
        \path[draw] (\doubleedgesep,\doubleedgesep) -- (1,\doubleedgesep);
        \path[draw] (-0.5, -\doubleedgesep) -- (1, -\doubleedgesep);
        \path[draw] (-\doubleedgesep, -0.7) -- (-\doubleedgesep, 0.5);
        \fatpoint{0.5, 0}
        \fatpoint{0, -0.4}
        \draw (0.5, -1) node {\crtcrossreflabel{(H)}[triangleWithTwoMergedEdges]};
    \end{tikzpicture}
    &
    \begin{tikzpicture}
        \path[draw, double] (0,0) -- (1, 0);
        \path[draw, double] (0,-0.7) -- (0, 0) --+ (135:0.5);
        \fatpoint{0.5, 0}
        \fatpoint{0, -0.4}
        \node[anchor=south, inner sep=1.5pt, font=\footnotesize] at (0.5,0.08) {$d_{\elev}$};
        \node[anchor=west, inner sep=1.5pt, font=\footnotesize] at (0.1,-0.4) {$d_{\floor}$};
        \draw (0.5, -1) node {\crtcrossreflabel{(I)}[allDoubleVertex]};
    \end{tikzpicture}
    &
    \begin{tikzpicture}
        \path[draw, double] (0,0) -- (1, 0);
        \path[draw, double] (0,-0.7) -- (0, 0);
        \path[draw] (0,0) --+ (115:0.5);
        \path[draw] (0,0) --+ (165:0.5);
        \fatpoint{0.5, 0}
        \fatpoint{0, -0.4}
        \draw (0.5, -1) node {\crtcrossreflabel{(J)}[mergedTriangles]};
    \end{tikzpicture}
\end{tabular}

 
    \end{center}
    \caption{Possibilities for double point conditions of a tropical rational stable map. We depict the image $f(\Gamma)$ but indicate the parametrization by the abstract tropical curve. We call these local building blocks the \emph{vertex types}.}\label{fig-casesfatpoint}
    \label{fig:vertex_types}
\end{figure}
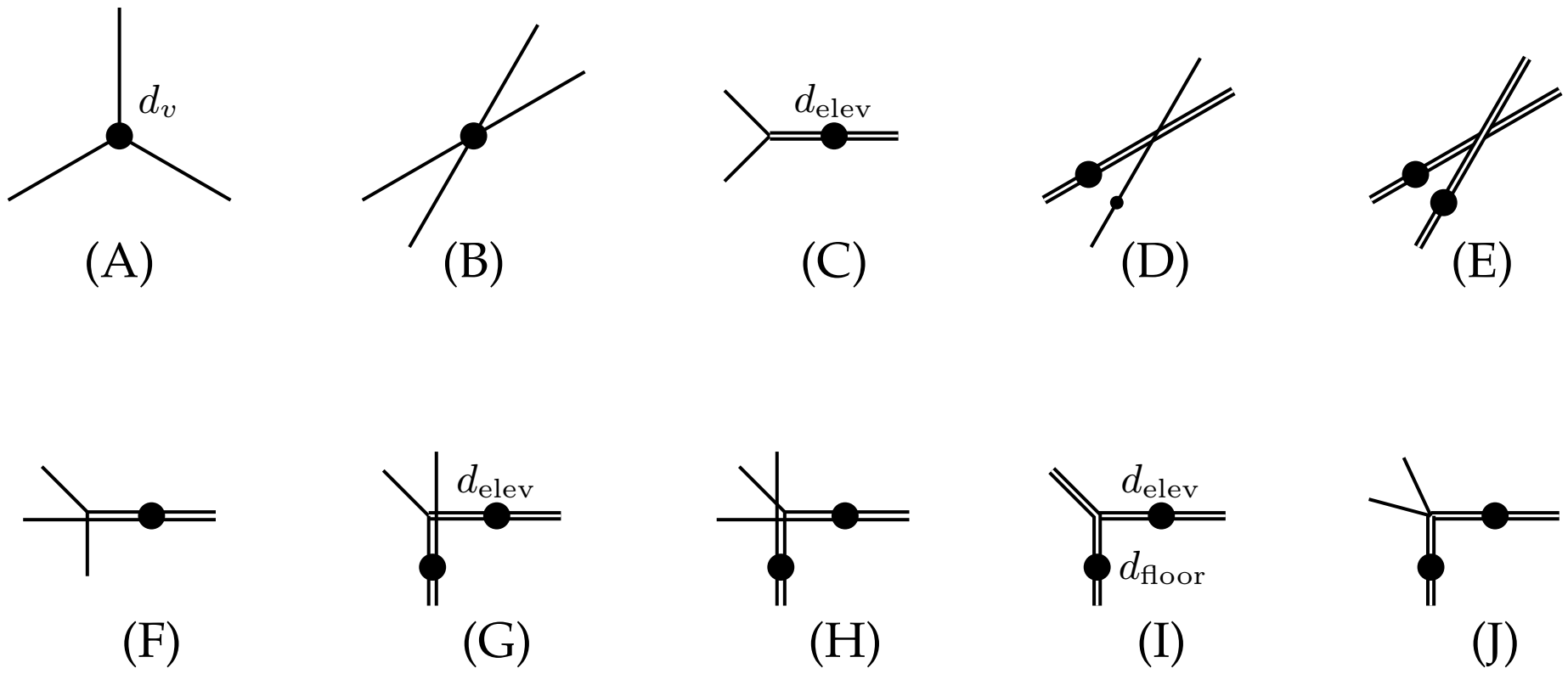

We repeat the relevant notation from \cite[Section~4]{JPMPR25} to define the quadratically enriched multiplicity of a tropical stable map satisfying curve data as above.
Recall that in \cite[Section~3]{JPMPR25} we classified the combinatorics of local pieces of tropical rational stable maps satisfying double and single point conditions, see Figure \ref{fig:vertex_types}. The pictures show vertex types in addition to standard $3$-valent vertices. The picture is meant to indicate both the parametrizing abstract tropical curve and the image in $\RR^2$.

\begin{notation}\label{not-vertexedgeweight}
    Let $(\Gamma, f)$ be a tropical stable map passing through horizontally stretched point conditions.
    Let $v$ be a $3$-valent vertex of the underlying graph $\Gamma$ (which is not adjacent to a marked point).    
        By the horizontally stretched position of the point conditions, $v$ is adjacent to two edges of weight~$1$. Denote the weight of the third edge by~$m_v$.
    
    Let $v$ be a $4$-valent vertex of $\Gamma$ with a double edge, i.e.\ a vertex mapping to type \fourValentVertex{} or a part of \fourValentVertexWithMergedEdge{}. The double edges are horizontal (and the other edges are of weight $1$). We denote the weights of the double edges by $m_{v}$ and $m_{v}'$. 
\end{notation}

\begin{notation}
    Let $m$ be a positive integer. We will write $m^{\AA^1}$ to mean the following quantity in $\GW(k)$:
    \[ m^{\AA^1} = \begin{cases}
        \qinv{m}+
        \frac{m-1}{2}\cdot \h  & \text{if $m$ is odd,} \\
        \frac{m}{2}\cdot \h                      & \text{if $m$ is even.}   
    \end{cases} \]
    Let $m$ be a positive integer and $d \in k^\times$ and define the following quantities: 
    \[
        (m, d)^{\AA^1} = \begin{cases}
        \qinv{1} + \frac{m-1}{2} \big( \qinv{2} + \qinv{-2d} \big) + \frac{m(m-1)}{2} \cdot\h & \text{if $m$ is odd,} \\
        \frac{m}{2} \big(\gw{1} + \gw{-d} \big) + \frac{m(m-1)}{2} \cdot \h    & \text{if $m$ is even}   
    \end{cases}
    \]
    and
    \begin{equation*}
        \gamma(m, d) = \begin{cases}
                \gw{m} + \frac{m-1}{2} \big( \gw{2m} + \gw{-2dm} \big) & \text{if $m$ odd,} \\
                \frac{m}{2} \cdot \h & \text{if $m$ even.}
            \end{cases}
    \end{equation*}
\end{notation}

A connected component of double edges which consists of two identical parts, necessarily ending at a vertex of type \fourValentVertex{} (resp.\ the \fourValentVertex{}-part of type \fourValentVertexWithMergedEdge{}), is called a \emph{twin tree}.

Following the nomenclature developed for vertically stretched point conditions, we call horizontal edges \emph{elevator edges}.

\begin{definition}[vertex multiplicities]\label{def-A1mult-vertices}
    Consider a tropical rational stable map $(\Gamma,f)$ and let $v$ be a vertex of $\Gamma$. Depending on the type of its image under $f$ we define its multiplicity $\mult^{\AA^1}(v)$ as follows.
    \begin{itemize}
        \item Type \fatPointOnVertex{}, then $\mult^{\AA^1}(v) = \gamma(m_v, d_v)$, where $d_v$ defines the quadratic field extension of the double point condition on $v$.
        
        \item Type \fatPointOnParallelogram{}, then $\mult^{\AA^1}(v) = \gw{1}$.
        
        \item Type \fourValentVertex{} or \fourValentVertexWithMergedEdge{} and a twin tree starts at $v$, then $\mult^{\AA^1}(v) = (m_v, d_\elev)^{\AA^1}$, where $m_v$ is the weight of either of the parts of the twin elevator edge $(e, e')$ starting at $v$ and $d_\elev$ defines the field extension of the point condition on that twin elevator.
        
        \item Type \allDoubleVertex{} and part of a twin tree, then let $(e, e')$ be the twin elevator edge incident to $v$, let $m_v$ be the weight of $e$ (and $e'$), let $d_{\elev}$ define the field extension of the double point on $(e, e')$ and write $d_{\floor}$ similarly for the double point on the twin floor incident to $v$. Then 
        \[\mult^{\AA^1}(v) = (m_v, d_{\elev})^{\AA^1} \gw{d_{\elev}^{m_v}} \big(\gw{2} + \gw{2d_{\floor}d_{\elev}} \big) . \]

        \item In all other cases, if the there is a single elevator edge of weight $m_v$ incident to $v$, then $\mult^{\AA^1}(v) = m_v^{\AA^1}$ and if there are two elevator edges (the two parts of a double but not twin edge) of weights $m_v$ and $m'_v$ incident to $v$, then $\mult^{\AA^1}(v) = m_v^{\AA^1} \cdot {m'_v}^{\AA^1}$.
    \end{itemize}
\end{definition}

\begin{definition}[multiplicity of tropical stable map] \label{def:quadratic_mult_curve}
    Let $(\Gamma, f)$ be a tropical stable map. We define the quadratically enriched multiplicity (short: quadratic multiplicity) of $(\Gamma, f)$ as
    \[ \mult^{\AA^1}(\Gamma, f) = \prod_{v} \mult^{\AA^1}(v) \cdot \prod_{i \in R} \gw{2, 2d_i}, \]
    where the first product runs over all vertices and uses the vertex multiplicities from \cref{def-A1mult-vertices} and the second product runs over $R \subseteq \{1, \ldots, s\}$, the subset of indices of double points which are neither of type \fatPointOnVertex{} nor on edges of twin trees. 
\end{definition}

\begin{definition} \label{def:count}
    Fix a curve data package $\cC = (\Delta, \alpha, \beta, \ubeta, \cP)$ and let $(\Gamma, f)$ be a tropical stable map subject to the counting problem specified by $\cC$. Then we define its Caporaso--Harris multiplicity by dropping factors in $\mult^\Aone(\Gamma, f)$ for some of the left ends, namely for each $m \in \NN$ drop 
    \begin{itemize}
        \item a factor of $m^\Aone$ for each $k$ in $\alpha_m$ and
        \item a factor of $(m, d_i)^\Aone$ for each $d_i$ in $\alpha_m$.
    \end{itemize}
    Put differently,
    $$   \mult^{(\alpha,\beta,\ubeta)}(\Gamma, f)= \prod_{v} \mult^{\AA^1}(v) \cdot \prod_{i \in R} \gw{2, 2d_i},$$
    where the product now goes over all vertices which are not adjacent to a fixed end as given by $\alpha$.

    With this, define the count 
    \[ N^{\Aone, \trop}(\cC) = N^{\Aone, \trop}(\Delta, \alpha,\beta,\ubeta, \cP) = \sum_{(\Gamma, f)} \mult^{(\alpha,\beta,\ubeta)}(\Gamma, f) \in \GW(k) \]
    where the sum runs over all $(\Gamma, f)$ through a fixed configuration of $r$ simple and $s$ double horizontally stretched points whose sequence is as listed in $\cP$ such that $\Gamma$ is connected and has $\ubeta$ named ends.     
\end{definition}

\begin{remark}
    We emphasize that the quantities $N^{\Aone, \trop}(\Delta, k, \alpha,\beta,\ubeta, \cP)$ are purely tropical and have no algebro-geometric meaning.
    Furthermore, $N^{\Aone, \trop}(\Delta, \alpha,\beta,\ubeta, \cP)$ does depend on the order of the point conditions in~$\cP$. For $k=\RR$ this was already observed by Arroyo--Brugallé--López de Medrano~\cite{ABM08}. 
    %In the special case considered in the following lemma, the quantity $N^{\Aone, \trop}(\Delta, k, \alpha,\beta,\ubeta, \cP)$ becomes an invariant (the order of the elements of~$\cP$ no longer matters), by virtue of the tropical correspondence theorem~\cite[Theorem~1.2]{JPMPR25}. 
\end{remark}

\begin{lemma}
    The quadratically enriched count $N_\Delta^{\Aone, \trop} \big( r, (d_1, \ldots, d_s) \big)$ in the sense of \cite{JPMPR25} can be expressed in terms of the new invariants as follows: Let $\cP$ be a list with entries $r$-times $k$ and $d_1, \ldots, d_s$ arranged in any order. Then
    \[ N_\Delta^{\Aone, \trop} \big( r, (d_1, \ldots, d_s) \big) 
    = N^{\Aone, \trop} \big( \Delta,  \emptyset, \beta, \emptyset,\cP\big)  \]
    where $\beta$ has at position $1$ the number of left-facing ends of $\Delta$ and 0 everywhere else. 
\end{lemma}

By the correspondence theorem in \cite[Theorem~1.2]{JPMPR25}, 
$N^{\Aone, \trop} \big( \Delta,  \emptyset, \beta, \emptyset,\cP\big)=N^{\Aone}_{\Delta} (\cP)$ equals the quadratically enriched count as in \cref{eq:correspondence_thm}.

%%%%%%%%%%%%%%%%%%%%%%%%%%%%%%%%%%%%%%%%%%%%%%%%%%%%%%%%%%%%%%%%%%%%%%%%%%%%%%%%%%%%%%%
\section{The tropical Caporaso--Harris algorithm with only simple points revisited}
\label{sec:classicalCHrevisited}
%%%%%%%%%%%%%%%%%%%%%%%%%%%%%%%%%%%%%%%%%%%%%%%%%%%%%%%%%%%%%%%%%%%%%%%%%%%%%%%%%%%%%%%

Before we discuss the Caporaso--Harris algorithm for computing $N^{\Aone, \trop}(\cC)$ in the presence of multiquadratic point conditions, we revisit the known tropical Caporaso--Harris algorithm, cf. \cite{GM052}. In view of the generalizations in \cref{sec:recursion}, we make structural changes in how the recursion is arranged, see \cref{eq:modified_classical_CH}. Obviously, this makes for a more complicated and less efficient version of the formula, by splitting the data into more different data structures (what used to be $\beta$ is now decomposed as $\beta + \ubeta$) as well as spelling out certain case distinctions as summation which the original formula would be summarized with a single leading factor. All of these complications (and some more) are in fact necessary for the general algorithm presented in \cref{sec:recursion}. Our rearranged classical recursion is implemented in the acompanying code as well.
 
To ease the burden of notation, we restrict the discussion in this section to curves in $\PP^2$, i.e. the degree of curves is merely an integer $d$. Moreover, in the following $\alpha$, $\beta$ and $\ubeta$ are sequences of numbers satisfying $I\alpha+I\beta+I\ubeta=d$.
Our modified Caporaso--Harris algorithm also uses modified invariants.

\begin{definition}
    Let $N_\trop^{\irr, (\alpha, \beta, \ubeta)}(d)$ be the count of degree $d$ rational tropical stable maps with $\alpha$ fixed ends, $\beta$ non-fixed and non-named ends, and $\ubeta$ non-fixed and uniquely named ends passing through $2d+|\beta|+|\ubeta|-1$ horizontally stretched point conditions, counted with multiplicity. 
    
    As usual, the multiplicity of a (floor decomposed) tropical stable map equals the squares of the weights of the bounded edges times the weights of the non-fixed ends. There is no factor for the weights of the fixed ends. 
\end{definition}

From the definition, it is clear that our counts $N_\trop^{\irr, (\alpha, \beta, \ubeta)}(d)$ relate to the counts $N_\trop^{\irr, (\alpha, \beta)}(d)$ used in \cite{GM052} as follows:
\begin{equation*}
    N_\trop^{\irr, (\alpha, \beta)}(d) = N_\trop^{\irr, (\alpha, \beta, 0)}(d) 
\end{equation*}
Moreover, we point out the following observation: replacing non-named ends with named ends changes the count precisely by the combinatorial factor of how to arrange the named ends. In formulae:
\[\beta ! N_\trop^{\irr, (\alpha, \beta, \ubeta)}(d) = N_\trop^{\irr, (\alpha, 0, \beta + \ubeta)}(d) = (\beta+\ubeta)! N_\trop^{\irr, (\alpha,  \beta + \ubeta)}(d). \]
The special case with $|\beta| = 1$ is particularly useful:
\[ N_\trop^{\irr, (\alpha, e_m, \ubeta)}(d) = N_\trop^{\irr, (\alpha, 0, \ubeta + e_m)}(d). \]

The modified version of the classical Caporaso--Harris formula reads as follows:
\begin{equation} \label{eq:modified_classical_CH}
\begin{aligned}
    N_{\trop}^{\irr,(\alpha,\beta, \ubeta)}(d)
      =& \sum_{m:\beta_m>0} m\cdot N_{\trop}^{\irr,(\alpha+e_m,\beta-e_m, \ubeta)}
        (d) \\
        + &\sum_{m: \ubeta{_m} > 0} m {\ubeta{_m} \choose 1} \cdot N_{\trop}^{\irr, (\alpha+e_m, \beta, \ubeta - e_m)}(d) \\
      + &\sum_{\substack{\omega \\d_j }} \ \sum_{\substack{\alpha^j, \beta^j \\ \ubeta^j, \ubeta^{j'}}} \ \frac{1}{\sigma} \binom{2d+|\beta| + |\ubeta| -2}{2d_1+|\beta^1| + |\ubeta^1| -1, \quad \ldots, \quad 2d_\omega+|\beta^\omega| + |\ubeta^\omega| -1} \\
      & \qquad \cdot \binom{\ubeta}{\ubeta^1-\ubeta^{1'},\ldots,\ubeta^{\omega}-\ubeta^{\omega'}}\cdot\binom{\alpha}{\alpha^1,\ldots,\alpha^\omega}  
      \quad \cdot \quad \prod_{j=1}^\omega \left(
        I^{\ubeta^{j'}} \cdot N_{\trop}^{\irr,(\alpha^j,\beta^j, \ubeta^j)}(d_j)\right).
  \end{aligned}
\end{equation}
The double summation in the third line of the formula needs more explanation: The first sum runs over all collections of integers $\omega$ (number of connected components to be broken off) and $d_1,\ldots, d_\omega$ (degrees for the new components) such that 
\[ d_1+\cdots+d_\omega = d-1. \]
The second sum runs over all collections of sequences $\alpha^1,\ldots, \alpha^\omega$, $\beta^1,\ldots,\beta^\omega$, $\ubeta^1, \ldots, \ubeta^\omega$ and choices of connecting ends encoded in indicator vectors $\ubeta^{1'},\ldots,\ubeta^{\omega'}$ satisfying 
  \begin{align*}
    \alpha^1+\cdots+\alpha^\omega &\leq \alpha; \\
    \beta^1+\cdots+\beta^\omega &= \beta; \\
    \ubeta^1+\cdots+\ubeta^\omega &= \ubeta+\ubeta^{1'}+\cdots+\ubeta^{\omega'}; \\
    \ubeta^{j'} \text{ is an indicator vector, i.e. } |\ubeta^{j'}| &> 0 \text{ and }
    \omega = |\ubeta^{1'}+\cdots+\ubeta^{\omega'}|.
  \end{align*}
%In particular, the $\ubeta^j$ are indicator vectors. 

Finally, the number $\sigma$ is defined as follows: Define an equivalence relation on the set $\{1,2,\ldots,\omega\}$ by $i: \sim j$ if $d_i=d_j$, $\alpha^i= \alpha^j$, $\beta^i=\beta^j, \ubeta^i = \ubeta^j$, and $\ubeta^{i'} = \ubeta^{j'}$. Then $\sigma$ is  the product of the factorials of the cardinalities of the equivalence classes. 

Here as usual $\binom{n}{a_1,\ldots,a_\omega}$ denotes the multinomial coefficient
  \begin{displaymath}
    \binom{n}{a_1,\ldots,a_\omega}=\frac{n!}{a_1!\cdot\cdots \cdot
      a_\omega!(n-a_1-\cdots-a_\omega)!}
  \end{displaymath}
  and correspondingly, for sequences $\alpha,\alpha^1,\ldots,\alpha^\omega$ the
  multinomial coefficient is
  \begin{equation} \label{eq:binom_of_lists}
    \binom{\alpha}{\alpha^1,\ldots,\alpha^\omega}=\prod_i
      \binom{\alpha_i}{\alpha^1_i,\ldots,\alpha^\omega_i}.
  \end{equation} 

As in the classical Caporaso--Harris formula, each new component having the correct number of point conditions is implicitly enforced by the big multinomial coefficient distributing the point conditions.

The equation $\ubeta^1+\cdots+\ubeta^\omega = \ubeta+\ubeta^{1'}+\cdots+\ubeta^{\omega'}$ can be thought of as: the set of names of the old ends, $\ubeta$, together with the set of new names we invented for the connecting edges equals the union of the sets of names of ends of the components. That also explains why there is no binomial coefficient for choosing the connector: it is just the unique end with the new name in each component.

\begin{lemma}
    The recursion formula \eqref{eq:modified_classical_CH} computes the modified invariants $N_\trop^{\irr, (\alpha, \beta, \ubeta)}(d)$.
\end{lemma}

\begin{proof}
    We prove that the count of rational tropical stable maps of degree $d$ passing through the points (resp.\, the count of appropriate floor diagrams) with $\alpha$ fixed ends and $\beta+\ubeta$ non-fixed ends of which $\ubeta$ are named satisfies the recursion.

When counting floor diagrams, the point conditions are linearly ordered. Consider the possibilities for the first point of a floor diagram. It can sit on a non-fixed end of the floor diagram. In this case, we can consider this end as a new fixed end. By definition of the multiplicity, we have to multiply the multiplicity of a floor diagram with this additional fixed end by the weight to obtain the multiplicity of the floor diagram where this end was not yet fixed. The non-fixed end that is fixed by the first point can either be unnamed or named. There is a factor of $\binom{\ubeta{_m}}{1}$ for the choices of which named non-fixed end can carry the first point. This explains the contributions from the first two summands.

The last summand accounts for all possibilities where the first point sits on a floor. In this case, we think of cutting this first floor off, thus producing $\omega$ connected components $F_j$ which each are floor diagrams of degree $d_j$. The $d_j$
 need to sum up to $d-1$, since originally, we had a floor diagram with $d$ floors and we cut one off. Each floor diagram $F_j$ has $\alpha^j$ fixed ends and $\beta^j+\ubeta^j$ non-fixed ends of which $\ubeta^j$ are named. 
When rebuilding our original floor diagram $F$ from these connected components, one of the ends need to connect to the floor we cut off. Since it yields a distinguishable edge in $F$ (by the two floors which it connects, this is unique by rationality), the connector is a named end. More precisely, the union of the names of all ends $\ubeta^j$ equals the set of names of the ends $\ubeta$ together with the new names we use for the connecting edges. This explains the third equality. The multinomial coefficient involving the named ends $\ubeta$ and the named ends of the parts (except the connector) accounts for the possibilities which named ends of the original floor diagram  attaches to which of the components.
The second equality is because every unnamed end of $F_j$ has to pass through the floor we cut off to become an end of $F$. 

The fixed ends $\alpha$ can either connect to the first floor of $F$ or pass through and connect to one of the $F_j$. The $F_j$
 cannot have other fixed ends except for the ones that pass through the first floor and are fixed ends of $F$. This explains the first inequality, and also the multinomial coefficient which chooses which of the fixed ends of $F$ pass through and meet $F_j$.

 The first multinomial coefficient accounts for possibilities which of the $2d+|\beta+\ubeta|-2$ points of $F$ (except the first) belongs to $F_j$ for all $j$. We must have $2d_j+|\beta^j+\ubeta^j|-1$ points on each floor diagram $F_j$. 

 The fact that $\ubeta^{j'}$ is an indicator vector is because we have exactly one edge connecting $F_j$ to the first floor of $F$ by rationality. 

 Finally, the factor $\frac{1}{\sigma}$ adjusts for an overcounting that would happen if several of the components $F_j$ are completely identical and can thus be relabeled without changing the composition of $F$ consisting of the first floor and the $F_j$.
\end{proof}

It is instructive to compute the count of cubics with various combinations of $\beta$ and $\ubeta$ and perhaps even the count of quartics. The reader familiar with the classical Caporaso--Harris formula will notice that certain binomial factors are spelled out as summands resp.\ appear later in this modified version. %Some example computations are provided for the convenience of the reader in \cref{sec:example_revisited_CH}.

%%%%%%%%%%%%%%%%%%%%%%%%%%%%%%%%%%%%%%%%%%%%%%%%%%%%%%%%%%%%%%%%%%%%%%%%%%%%%%%%%%%%%%%
\section{The recursion for multiquadratic point conditions}
\label{sec:recursion}
%%%%%%%%%%%%%%%%%%%%%%%%%%%%%%%%%%%%%%%%%%%%%%%%%%%%%%%%%%%%%%%%%%%%%%%%%%%%%%%%%%%%%%%

Let $\cC = (\Delta, \alpha, \beta, \ubeta, \cP)$ be a curve data package as in \cref{def:curve_data} with $\alpha$, $\ubeta$, and $\cP$ carrying symbols $k$ and $d_i$. At every step, the recursive algorithm moves the next point $\cP_1$ in the sequence of point conditions $\cP$ to the far left. The recursion ends when we reach a state with $\cP = \emptyset$; in this case we have $N^{\Aone, \trop}(\cC) = \gw{1}$. At every recursive step, the formula takes the shape 
\begin{equation} \label{eq:shape_of_recursion}
    N^{\Aone, \trop}(\cC) = \sum_{\text{cases}} [\text{combinatorial factors}] \cdot [\text{local multiplicity}] \cdot [\text{reducible count of new components}].
\end{equation}
The cases to be summed over are the possible combinatorial pictures of a tropical curve locally around the point $\cP_1$ and the possible choices which are involved in each of these types. In the classical recursion \cref{eq:modified_classical_CH} all point conditions were simple points, so only the cases \case{S1}, \case{S2}, and \case{S3} appeared there. The complete list of cases together with their respective local multiplicities are listed in \cref{tab:cases}. In the table we use the following notations:
\begin{itemize}
	\item Write $k^{(m)}$ to denote an end with arithmetic information $k$ and weight $m$. Similar for $d^{(m)}$. 
	\item $n_m$ is the number $k$'s in $\ubeta_{m}$.
	\item $\cP_{\geq 2} = (\cP_2, \ldots, \cP_n)$.
	\item $\mult^\Aone(\cF)$ of a floor $\cF$ will be defined in \cref{eq:mult_F}.
	\item $\tau_d = \gw{2, 2d}$ as a short hand.
\end{itemize}

% Table 1 is a landscape page of its own: the table is rotated by hand (sidewaystable does not work with
% floatrow; \RawFloats keeps the caption inside the rotated box), it extends into the page margins, and
% the hook in the preamble shows this page rotated in PDF viewers.
\begin{table}[p]\RawFloats
    \centering
    \makebox[\linewidth]{\raisebox{-44pt}[\textheight][0pt]{\rotatebox{90}{\begin{minipage}{660pt}
        % Table 1 (tab:cases): the cases of the enriched recursion, one row per case and sub-case.
% Included by main.tex in a table float rotated by 90 degrees (landscape page of its own),
% 660pt wide; it extends into the page margins.
% Notation used here (introduced in the text): n_m = number of k's of weight m in \ubeta,
% \tau_i = <2,2d_i>, mult^{A^1}(F), single and non-fixed ends. 1/sigma and the <2,2d_i> of split d's are
% part of the reducible count (Section 5.1), not of the combinatorial factor or local multiplicity.
\begingroup\footnotesize
\renewcommand{\arraystretch}{1.1}
\setlength{\tabcolsep}{4pt}
\begin{tabularx}{\linewidth}{@{}>{\bfseries\sffamily}l
  >{\raggedright\arraybackslash}p{0.145\linewidth}
  >{\raggedright\arraybackslash}p{0.18\linewidth}
  >{\raggedright\arraybackslash}p{0.14\linewidth}
  >{\raggedright\arraybackslash}p{0.165\linewidth}
  >{\raggedright\arraybackslash}X@{}}
    \toprule
     & $\cP_1$ lies on \dots & choices to sum over & combinatorial factor & local multiplicity & new component(s)\\
    \midrule
    \multicolumn6{@{}l}{$\cP_1=k$}\\
    S1 & a $\beta$-end of weight $m$ & $m$: $\beta_m>0$ & $1$ & $\mA m$ &
      \mbox{$(\Delta,\ \alpha+k^{(m)},\ \beta-e_m,\ \ubeta,\ \cP_{\geq 2})$}\\
    S2 & \multicolumn5{l}{an end $b\in\ubeta$ of weight $m$:}\\
       & \quad (a) $b=k^{(m)}$ & $m$: $n_m>0$ & $\binom{n_m}1$ & $\mA m$ &
      \mbox{$(\Delta,\ \alpha+k^{(m)},\ \beta,\ \ubeta-k^{(m)},\ \cP_{\geq 2})$}\\
       & \quad (b) $b=\half{d_j}$, $d_j^{(m)}\in\ubeta$ & the $d_j\in\ubeta$ & $1$ & $\mA m\,\tau_j\,(\mA m)^2$ &
      \mbox{$(\Delta,\ \alpha+k^{(m)},\ \beta,\ \ubeta-d_j^{(m)}+k^{(m)},\ \cP_{\geq 2})$}\\
    S3 & a floor $\cF$ & degree $\delta$ of $\cF$, number $\omega$ of components to break off,
      distribution of the degree, $\alpha$, $\beta$, $\ubeta$ and the points in $\cP_{\geq 2}$ & the choice of $k$'s from $\alpha$ and $\ubeta$ and of the $k$'s of $\cP_{\geq 2}$ &
      $\mult^\Aone(\cF)$ & reducible count of $\cC_1,\dots,\cC_\omega$\\
    \midrule
    \multicolumn6{@{}l}{$\cP_1=d$}\\
    D1a & two $\beta$-ends of weights $m$ and $m'$ & $m\le m'$; $\beta_m,\beta_{m'}>0$ \newline (or $\beta_m\ge2$ if $m=m'$) & $1$ &
      $m=m'$: $\mdA md$ \newline $m\neq m'$: $\mA m\,\mA{m'}\,\tau_d$ &
      $m=m'$: \mbox{$(\Delta,\ \alpha+d^{(m)},\ \beta-2e_m,\ \ubeta,\ \cP_{\geq 2})$} \newline
      $m\ne m'$: \mbox{$(\Delta,\ \alpha+k^{(m)}+k^{(m')},\ \beta-e_m-e_{m'},\ \ubeta,\ \cP_{\geq 2})$}\\
    D1b & a $\beta$-end (weight $m$) and a single end $e'\in\ubeta$ (weight $m'$) &
      $m$: $\beta_m>0$; $e'=k^{(m')}$ (one per weight) or $e'=\half{d_j}$ &
      $\binom{n_{m'}}1$ if $e'=k$, \newline $1$ if $e'=\half{d_j}$ & $\mA m\,\mA{m'}\,\tau_d$, \newline times $\tau_j\,(\mA{m'})^2$ if $e'=\half{d_j}$ &
      \mbox{$(\Delta,\ \alpha+k^{(m)}+k^{(m')},\ \beta-e_m,\ \ubeta-e',\ \cP_{\geq 2})$}, \newline
      $+k^{(m')}$ in $\ubeta$ if $e'=\half{d_j}$\\
    D1c & \multicolumn5{l}{two ends in $\ubeta$:}\\
       & \quad (a) two single ends $e,e'$ (weights $m,m'$) &
      unordered pairs; never the two halves of the same $d_j$ &
      $\binom{n_m}1$ if $e=k$, $\binom{n_{m'}}1$ if $e'=k$; \newline $\binom{n_m}2$ instead if $e,e'$ are both $k$'s and $m=m'$ &
      $\mA m\,\mA{m'}\,\tau_d$ \newline $\cdot\prod_{\text{halves }\half{d_j}}\tau_j\,(\mA{m_j})^2$, \newline $m_j$ the weight of $d_j$ &
      \mbox{$(\Delta,\ \alpha+k^{(m)}+k^{(m')},\ \beta,\ \ubeta-e-e',\ \cP_{\geq 2})$}, \newline
      $+k$ in $\ubeta$ for every half\\
       & \quad (b) a whole $d_j^{(m)}$ & the $d_j\in\ubeta$ & $1$ & $(\mdA md)^2$ \newline $\cdot\gw{d^m}(\gw2+\gw{2d_jd})$ &
      \mbox{$(\Delta,\ \alpha+d^{(m)},\ \beta,\ \ubeta-d_j^{(m)},\ \cP_{\geq 2})$}\\
    D2 & $\cF$ and a single non-fixed end $e$ (weight $m$) crossing it &
      $e$ (as in S1/S2) $\times$ choices as in S3; $e$ goes to one component; if $e=\half{d_j}$, the
      remaining $k$ goes to one component (the one receiving $e$ or another one) &
      $\binom{n_m}1$ if $e=k\in\ubeta$, else $1$; \newline times as in S3 &
      $\tau_d\,\mA m\,\mult^\Aone(\cF)$, \newline times $\tau_j\,(\mA m)^2$ if $e=\half{d_j}$ &
      reducible count; $e$ is a new $k^{(m)}\in\alpha^j$ of its component\\
    D3L & a vertex of $\cF$ where a single non-fixed end $e$ (weight $m$) ends &
      $e$ (as in S1/S2) $\times$ choices as in S3;
      remaining $k$ of $\half{d_j}$ to one component &
      $\binom{n_m}1$ if $e=k\in\ubeta$, else $1$; \newline times as in S3 &
      $\gamma(m,d)\,\mult^\Aone(\cF)$ \newline (no $\mA m$ for $e$), \newline times $\tau_j\,(\mA m)^2$ if $e=\half{d_j}$ &
      reducible count; $e$ ends in $\cF$\\
    D3R & a vertex of $\cF$ where the connector (weight $m$) of a component $\cC_j$ starts &
      choices as in S3 $\times$ the component $\cC_j$ (one per class of equal components) &
      as in S3 &
      $\gamma(m,d)\,\mult^\Aone(\cF)$ \newline ($\mA m$ of $\cC_j$'s connector in $\mult^\Aone(\cF)$) &
      reducible count; $\cC_j$ has $k^{(m)}\in\alpha^j$ instead of $k^{(m)}\in\ubeta^j$;
      $\cC_j$ is never potentially twin\\
    D4 & two floors $\cF_1,\cF_2$ & as in S3 for two floors (unordered) and a component $\cC_0$
      attached to both (\S\ref{sec-case_D4}) & as in S3, times $\tfrac12$ if
      $\cF_1,\cF_2$ are equal but not potentially twin &
      see \S\ref{sec-case_D4} &
      reducible count; $\cC_0$ gets two $k$'s in $\ubeta^0$, for potentially twin floors one $d^{(m_0)}$;
      mirror pairs are potentially twin pairs\\
    \bottomrule
\end{tabularx}
\endgroup

        \caption{Summands of $N^{\Aone, \trop}(\cC)$.}
        \label{tab:cases}
    \end{minipage}}}}
\end{table}

We will now go over the various procedures involved in the algorithm:
\begin{itemize}
    \item The combinatorics of the summation in \cref{eq:shape_of_recursion} are explored in \ref{sec:choosing_half_d} to \ref{sec:distribute_points}.

    \item The combinatorial factors are multinomial coefficients. They occur when choosing a number of $k$'s from $\alpha$ or $\ubeta$ (\ref{sec:choose_ends}) and distributing point conditions to new components (\ref{sec:distribute_points}). 

    \item The local multiplicities are explained in \ref{sec:local_mult}

    \item The reducible count is explained in \cref{sec:reducible_count}.    
\end{itemize}
Exceptions and case \case{D4} which is more involved, are explained separately in \ref{sec:exceptions} and \ref{sec-case_D4}.

\subsection{Choosing half a $d_i$} \label{sec:choosing_half_d}
Throughout the description of the recursion we repeatedly choose ends from the lists $\alpha$ and $\ubeta$ storing symbols, as well as points from the tuple $\cP$. When making a simple choice, this can be realized either by choosing a $k$, thus removing it from the list and adding it somewhere else, or by choosing half of a $d_i$. In the latter case, we obtain a formal symbol $\half{d_i}$ for further processing and instead of the original $d_i$ another symbol $\half{d_i}$ stays behind. These symbols are temporary: after all distributions are done, any $\half{d_i}$ can be replaced by a $k$, see \cref{def:remove_half_ds}.

\subsection{New additions to $\alpha$ when fixing ends} The list of fixed ends obtains a symbol $d$ exactly when we move the double point corresponding to $d$ and we consider the case that the point fixes a pair of potentially twin ends. This happens precisely in the case \case{D1a} where the two $\beta$'s have the same weight and \case{D1c} where we choose a $d_j$ from $\ubeta$. In all other cases, newly fixed ends are represented by a $k$ in the list $\alpha$ -- when moving a double point in cases \case{D1a} -- \case{D1c} on ends which are not potentially twin, then two $k$'s are produced at the same time. 

\subsection{Choosing from lists of ends} 
\label{sec:choose_ends}
The non-fixed unnamed ends in $\beta$ have no identity and choosing any number from them does not involve any combinatorial factors. This is the same as in the classical recursion.

Both the fixed ends $\alpha$ and the non-fixed named ends $\ubeta$ have identity, but choosing any $k$ from $\ubeta_m$ (exact same rules apply to $\alpha$) always gives the same combinatorics for the new components. Instead of an explicit summation over all instances of $k$, we summarize the choice of any $k$'s with a combinatorial factor of $\binom{\# \text{of $k$'s in } \ubeta_m}{\# \text{of choices}}$. However, choosing (half of) a $d_i$ leads to different local multiplicities and such a choice will be treated as a summand of \cref{eq:shape_of_recursion} of its own. 
The same principle also applies when the ends of $\ubeta$ are distributed among the new components of a cut: the $k$’s of weight $m$ give a multinomial coefficient, whereas every $d_i$ is placed individually.
The same principles apply for choosing from $\alpha$.

\subsection{Cutting off floors} 
\label{sec-cutting_floors} 
If $\cP_1$ lies (partly) on a floor, then the floor moves to the far left together with $\cP_1$ and the recursion proceeds by cutting off that floor. In case \case{D4} two floors are removed simultaneously, see \cref{sec-case_D4} below. When cutting off a floor, the curve data $\cC$ must be distributed among the floor(s) and a number $\omega$ of new components, each with its own curve data package $\cC_j = (\Delta^j, \alpha^j, \beta^j, \ubeta^j, \cP^j)$ is assembled. A floor $\cF$ consists of:
\begin{enumerate}
    \item A degree $\delta$, i.e. a lattice polygon of width 1 and some divergence, and
    \item a list of fixed ends $\alpha_\cF$ ending in the floor. This list $\alpha_\cF$ is chosen from $\alpha$.
    \item Finally, each new component attaches to the floor via a connecting elevator of some weight $m_j$ for $j = 1, \dots, \omega$.
\end{enumerate} 
The compatibility conditions for the data of the new components adding up to the original $\cC$ are as follows:
\begin{enumerate}
    \item The degrees are a Minkowsky sum $\Delta = \delta + \Delta_1 + \cdots + \Delta_\omega$
    \item The original list $\alpha$ of fixed ends is fully distributed between the floor and the new components.
    \item The original list $\beta$ is fully distributed between the new components, i.e. $\beta = \beta^1 + \cdots + \beta^\omega$.
    \item The original list $\ubeta$ is fully distributed between the new components. In addition, every new component carries an additional $k$ in $\ubeta_{m_j}$ for the connector, with exceptions in cases \case{D3R} and \case{D4}.
    \item The remaining point conditions $(\cP_2, \ldots, \cP_{r+s})$ are distributed among the new components, where each $\cP^j$ is ordered as induced from $\cP$.
\end{enumerate}
Every $\cC_j$ needs to be a valid curve data package in the sense of \cref{def:curve_data}.
Moreover, the floor needs to be balanced
\[ I\alpha_\cF = \text{divergence of } \cF + \sum_j m_j \]
with an exception in case \case{D3L}.

When summing over the possible distributions of the curve data, it is important not to overcount. For this purpose, we define the following two notions of equivalence.

\begin{definition} \label{def:potentially_twin}
    Let $\cC_1$ and $\cC_2$ be two curve data packages. 
    We say that $\cC_1$ and $\cC_2$ are \emph{equal}, write $\cC_1 = \cC_2$ if they agree in every entry, respecting all $\half{d_i}$'s.    
    We say that $\cC_1$ and $\cC_2$ are \emph{potentially twin} if they are equal and neither $\alpha^i$ nor $\cP^i$ contains a $k$ and the only $k$ in $\ubeta^i$ comes from the freshly cut connector. In particular, in two potentially twin components the connectors must have the same weight.
\end{definition}

\begin{figure}[ht]
    \centering
    % Generated by `python3 -m caporaso_harris paperfigs` (equal_vs_twin). Do not edit by hand.
\begin{tabular}{c@{\hspace{0.8cm}}c@{\hspace{0.8cm}}c}
\begin{tikzpicture}[paperfigsmall]
\draw[floorline] (1.150,-2.100) -- (1.150,0.220);
\draw[draw=cut, line width=0.80pt] (1.150,-2.100) -- (1.150,-2.260);
\draw[draw=cut, line width=0.80pt] (1.150,0.220) -- (1.310,0.380);
\draw[draw=black!75, line width=0.60pt] (0.000,0.000) -- (1.150,0.000);
\draw[black!75, line width=0.50pt] (0.030,0.065) -- (0.110,0.000) -- (0.030,-0.065);
\draw[draw=black!75, line width=0.60pt] (0.000,-0.360) -- (1.150,-0.360);
\draw[black!75, line width=0.50pt] (0.030,-0.295) -- (0.110,-0.360) -- (0.030,-0.425);
\draw[draw=black!75, line width=0.60pt] (0.000,-0.720) -- (1.150,-0.720);
\draw[black!75, line width=0.50pt] (0.030,-0.655) -- (0.110,-0.720) -- (0.030,-0.785);
\draw[draw=fixu, line width=0.60pt, densely dashed] (1.150,-1.300) -- (2.450,-1.300);
\node[bubble, minimum width=0.78cm, minimum height=0.36cm] at (2.570,-1.300) {$\mathcal C_{1}$};
\fill[black] (3.130,-1.300) circle (0.040);
\fill[black] (3.430,-1.300) circle (0.040);
\draw[draw=fixu, line width=0.60pt, densely dashed] (1.150,-1.880) -- (2.450,-1.880);
\node[bubble, minimum width=0.78cm, minimum height=0.36cm] at (2.570,-1.880) {$\mathcal C_{2}$};
\fill[black] (3.130,-1.880) circle (0.075);
\node[inner sep=1pt, anchor=north, text=black, font=\fontsize{4}{4}\selectfont] at (3.130,-1.950) {$d_{2}$};
\node[mpoint] at (1.150,-1.010) {};
\end{tikzpicture} &
\begin{tikzpicture}[paperfigsmall]
\draw[floorline] (1.150,-2.100) -- (1.150,0.220);
\draw[draw=cut, line width=0.80pt] (1.150,-2.100) -- (1.150,-2.260);
\draw[draw=cut, line width=0.80pt] (1.150,0.220) -- (1.310,0.380);
\draw[draw=black!75, line width=0.60pt] (0.000,0.000) -- (1.150,0.000);
\draw[black!75, line width=0.50pt] (0.030,0.065) -- (0.110,0.000) -- (0.030,-0.065);
\draw[draw=black!75, line width=0.60pt] (0.000,-0.360) -- (1.150,-0.360);
\draw[black!75, line width=0.50pt] (0.030,-0.295) -- (0.110,-0.360) -- (0.030,-0.425);
\draw[draw=black!75, line width=0.60pt] (0.000,-0.720) -- (1.150,-0.720);
\draw[black!75, line width=0.50pt] (0.030,-0.655) -- (0.110,-0.720) -- (0.030,-0.785);
\draw[draw=fixu, line width=0.60pt, densely dashed] (1.150,-1.300) -- (2.450,-1.300);
\node[bubble, minimum width=0.78cm, minimum height=0.36cm] at (2.570,-1.300) {$\mathcal C_{1}$};
\fill[black] (3.130,-1.225) arc (90:270:0.075) -- cycle;
\draw[black, line width=0.4pt] (3.130,-1.300) circle (0.075);
\node[inner sep=1pt, anchor=north, text=black, font=\fontsize{4}{4}\selectfont] at (3.130,-1.370) {$d_{2}$};
\fill[black] (3.430,-1.300) circle (0.040);
\draw[draw=fixu, line width=0.60pt, densely dashed] (1.150,-1.880) -- (2.450,-1.880);
\node[bubble, minimum width=0.78cm, minimum height=0.36cm] at (2.570,-1.880) {$\mathcal C_{2}$};
\fill[black] (3.130,-1.805) arc (90:270:0.075) -- cycle;
\draw[black, line width=0.4pt] (3.130,-1.880) circle (0.075);
\node[inner sep=1pt, anchor=north, text=black, font=\fontsize{4}{4}\selectfont] at (3.130,-1.950) {$d_{2}$};
\fill[black] (3.430,-1.880) circle (0.040);
\node[mpoint] at (1.150,-1.010) {};
\end{tikzpicture} &
\begin{tikzpicture}[paperfigsmall]
\draw[floorline] (1.150,-2.100) -- (1.150,0.220);
\draw[draw=cut, line width=0.80pt] (1.150,-2.100) -- (1.150,-2.260);
\draw[draw=cut, line width=0.80pt] (1.150,0.220) -- (1.310,0.380);
\draw[draw=black!75, line width=0.60pt] (0.000,0.000) -- (1.150,0.000);
\draw[black!75, line width=0.50pt] (0.030,0.065) -- (0.110,0.000) -- (0.030,-0.065);
\draw[draw=black!75, line width=0.60pt] (0.000,-0.360) -- (1.150,-0.360);
\draw[black!75, line width=0.50pt] (0.030,-0.295) -- (0.110,-0.360) -- (0.030,-0.425);
\draw[draw=black!75, line width=0.60pt] (0.000,-0.720) -- (1.150,-0.720);
\draw[black!75, line width=0.50pt] (0.030,-0.655) -- (0.110,-0.720) -- (0.030,-0.785);
\draw[draw=fixu, line width=0.60pt, densely dashed] (1.150,-1.300) -- (2.450,-1.300);
\node[bubble, minimum width=0.78cm, minimum height=0.36cm] at (2.570,-1.300) {$\mathcal C_{1}$};
\fill[black] (3.130,-1.225) arc (90:270:0.075) -- cycle;
\draw[black, line width=0.4pt] (3.130,-1.300) circle (0.075);
\node[inner sep=1pt, anchor=north, text=black, font=\fontsize{4}{4}\selectfont] at (3.130,-1.370) {$d_{2}$};
\fill[black] (3.430,-1.225) arc (90:270:0.075) -- cycle;
\draw[black, line width=0.4pt] (3.430,-1.300) circle (0.075);
\node[inner sep=1pt, anchor=north, text=black, font=\fontsize{4}{4}\selectfont] at (3.430,-1.370) {$d_{3}$};
\draw[draw=fixu, line width=0.60pt, densely dashed] (1.150,-1.880) -- (2.450,-1.880);
\node[bubble, minimum width=0.78cm, minimum height=0.36cm] at (2.570,-1.880) {$\mathcal C_{2}$};
\fill[black] (3.130,-1.805) arc (90:270:0.075) -- cycle;
\draw[black, line width=0.4pt] (3.130,-1.880) circle (0.075);
\node[inner sep=1pt, anchor=north, text=black, font=\fontsize{4}{4}\selectfont] at (3.130,-1.950) {$d_{2}$};
\fill[black] (3.430,-1.805) arc (90:270:0.075) -- cycle;
\draw[black, line width=0.4pt] (3.430,-1.880) circle (0.075);
\node[inner sep=1pt, anchor=north, text=black, font=\fontsize{4}{4}\selectfont] at (3.430,-1.950) {$d_{3}$};
\draw[dbl, line width=0.60pt, rounded corners=1.5pt] (2.110,-2.210) rectangle (3.600,-1.090);
\node[inner sep=1pt, anchor=south, text=dbl, font=\fontsize{4.5}{4.5}\selectfont] at (2.110,-1.080) {$T_{1}$};
\node[mpoint] at (1.150,-1.010) {};
\end{tikzpicture} \\[4pt]
(a) not equal & (b) equal but not potentially twin & (c) potentially twin
\end{tabular}
    \caption{Two curve data packages $\cC_1$, $\cC_2$ broken off by the same floor. Both components have the same degree in all of the pictures, but depending on the point distribution they may or may not be equal or potentially twin. Small point in the picture represent $k$'s.}
    \label{fig:equal_vs_twin}
\end{figure}
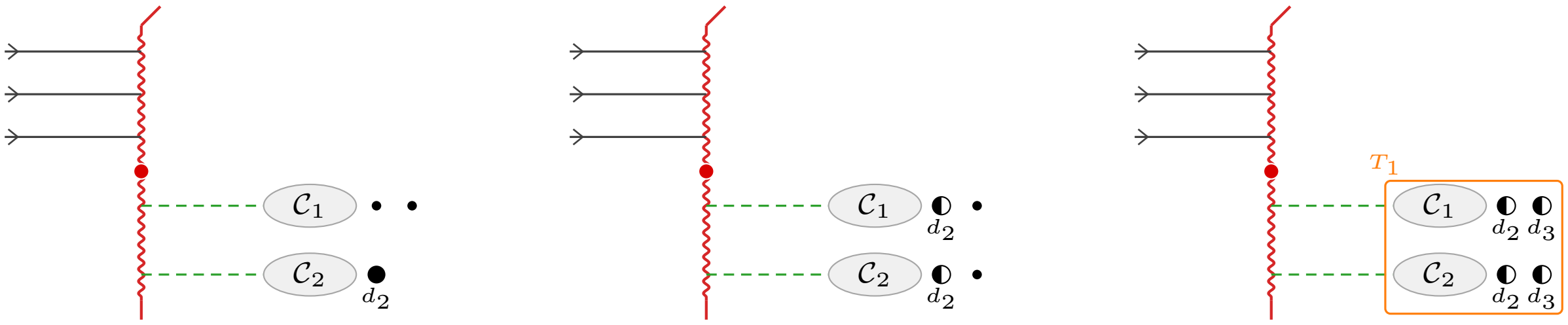

\subsection{Distributing points} 
\label{sec:distribute_points}
The tuple of point conditions $\cP$ is ordered and we choose for every new component the correct number of points from $\cP$ while inheriting an induced ordering. If there are multiple $k$'s in a row in $\cP$ then choosing any one of them leads to a combinatorially identical situation. Hence we include only one such choice and add a combinatorial factor which encodes which one was chosen. For example consider 
\[\cP = (\underbrace{k,k,k}_{\text{first run}},d,\underbrace{k,k}_{\text{second run}}).\]
There are the following options for choosing 3 points from $\cP$.
\begin{center}
    \renewcommand{\arraystretch}{1.3}
    \begin{tabularx}{0.9\textwidth}{@{}>{\raggedright\arraybackslash}X l l@{}}
        \toprule
        $\cP^1$ & remainder of $\cP$ & combinatorial factor \\
        \midrule
        $(k,k,k)$ all taken from the first run of $k$'s & $(d,k,k)$ & $\binom{3}{3} = 1$ \\
        $(k,k,k)$ first two from the first run of $k$'s, last one from second run & $(k,d,k)$ & $\binom{3}{2}\binom{2}{1} = 6$ \\
        $(k,k,k)$ first one from the first run of $k$'s, last two from second run & $(k,k,d)$ & $\binom{3}{1}\binom{2}{2} = 3$ \\
        $(k,k,\half{d})$ & $(k,\half{d},k,k)$ & $\binom{3}{2} = 3$ \\
        $(k, \half{d}, k)$ & $(k,k,\half{d},k)$ & $\binom{3}{1}\binom{2}{1} = 6$ \\
        $(\half{d}, k, k)$ & $(k,k,k,\half{d})$ & $\binom{2}{2} = 1$ \\
        $(d, k)$ & $(k,k,k,k)$ & $\binom{2}{1} = 2$ \\
        $(k, d)$ & $(k,k,k,k)$ & $\binom{3}{1} = 3$ \\
        \bottomrule
    \end{tabularx}
\end{center}

\subsection{Local multiplicity} 
\label{sec:local_mult}
There are the following:
\begin{itemize}
    \item Every time a simple end of weight $m$ gets fixed, get an $m^\Aone$. This does not happen in case \case{D3L}. Note that some cases like \case{D1b} may fix two simple ends simultaneously. If on the other hand a double end of weight $m$ with point condition $d$ on it gets fixed in case \case{D1a}, one obtains $\mdA{m}{d}$. If the same happens in \case{D1c} by using a full $d'$ from $\ubeta_m$ we include the full twin edge multiplicity $(\mdA{m}{d})^2$ as well as the multiplicity of the type \allDoubleVertex{} vertex on the far left where the edge terminates in.
    
    \item A $d$ stored in $\ubeta_m$ indicates that this pair of non-fixed ends leads to a potentially twin floor carrying the double point corresponding to $d$. If such a $d$ gets broken into two $\half{d}$'s which do not go to potentially twin components, then it is resolved, that this part of the tropical curve is not twin and we add in the multiplicity of $(m^\Aone)^2$. 
    
    \item If a floor $\cF$ gets broken off, the multiplicity of the floor is the product over all connectors which do not belong to a potentially twin pair of components, i.e. 
    \begin{equation} \label{eq:mult_F}
        \mult^\Aone(\cF) = \prod_{\text{not twin connectors}} m_j^\Aone.
    \end{equation}
    Note that connectors of say weight $m$ of potentially twin components are explicitly excluded from the product: if these edges turn out to be double, they would have to be accounted for with multiplicity $(m^\Aone)^2$, but if they turned out to be twin, then it would have to be $(\mdA{m}{d})^2$ with a $d$ which will only clarify itself later on in the recursion. Handling this aspect gets deferred until \cref{sec:reducible_count}.
    
    \item Every time a $d$ from $\alpha$ or $\ubeta$ gets split in half, we need to introduce a factor of $\gw{2,2d}$. If both halves of $d$ are sent to two different components, then this is done in \cref{sec:reducible_count}, else we do it now and here. In particular, in cases \case{D1a} with $m \neq m'$, \case{D1b}, \case{D1c}~(a), \case{D2}, and sometimes in \case{D4} (see \cref{sec-case_D4}) the current moving double point is split between non-twin parts and contributes its $\gw{2,2d}$.
\end{itemize}

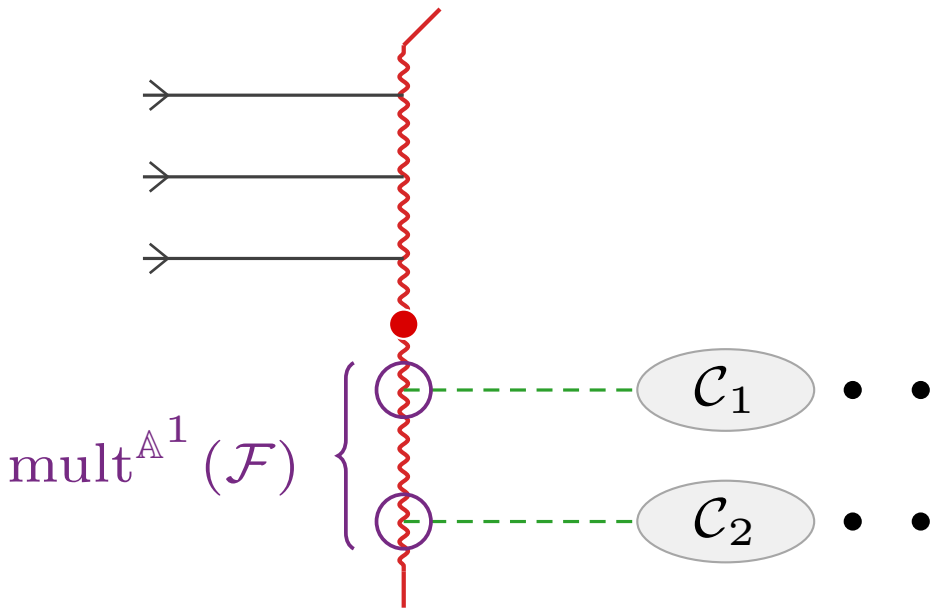
\begin{figure}[ht]
    \centering
    % Generated by `python3 -m caporaso_harris paperfigs` (floor_multiplicity). Do not edit by hand.
\begin{tikzpicture}[paperfig]
\draw[floorline] (1.150,-2.100) -- (1.150,0.220);
\draw[draw=cut, line width=0.80pt] (1.150,-2.100) -- (1.150,-2.260);
\draw[draw=cut, line width=0.80pt] (1.150,0.220) -- (1.310,0.380);
\draw[draw=black!75, line width=0.60pt] (0.000,0.000) -- (1.150,0.000);
\draw[black!75, line width=0.50pt] (0.030,0.065) -- (0.110,0.000) -- (0.030,-0.065);
\draw[draw=black!75, line width=0.60pt] (0.000,-0.360) -- (1.150,-0.360);
\draw[black!75, line width=0.50pt] (0.030,-0.295) -- (0.110,-0.360) -- (0.030,-0.425);
\draw[draw=black!75, line width=0.60pt] (0.000,-0.720) -- (1.150,-0.720);
\draw[black!75, line width=0.50pt] (0.030,-0.655) -- (0.110,-0.720) -- (0.030,-0.785);
\draw[draw=fixu, line width=0.60pt, densely dashed] (1.150,-1.300) -- (2.450,-1.300);
\node[bubble, minimum width=0.78cm, minimum height=0.36cm] at (2.570,-1.300) {$\mathcal C_{1}$};
\fill[black] (3.130,-1.300) circle (0.040);
\fill[black] (3.430,-1.300) circle (0.040);
\draw[draw=fixu, line width=0.60pt, densely dashed] (1.150,-1.880) -- (2.450,-1.880);
\node[bubble, minimum width=0.78cm, minimum height=0.36cm] at (2.570,-1.880) {$\mathcal C_{2}$};
\fill[black] (3.130,-1.880) circle (0.040);
\fill[black] (3.430,-1.880) circle (0.040);
\node[mpoint] at (1.150,-1.010) {};
\draw[vertexmark] (1.150,-1.300) circle (0.12);
\draw[vertexmark] (1.150,-1.880) circle (0.12);
\draw[vertexmark, decorate, decoration={brace, amplitude=3pt}] (0.930,-2.000) -- (0.930,-1.180);
\node[anchor=east, text=vertexmark] at (0.830,-1.590) {$\mathrm{mult}^{\mathbb A^1}(\mathcal F)$};
\end{tikzpicture}
    \caption{Cutting off a floor $\cF$. The contributions of the encircled vertices are summarized in $\mult^\Aone(\cF)$ in \cref{eq:mult_F}.}
    \label{fig:floor_multiplicity}
\end{figure}

\subsection{Exceptions by case}
\label{sec:exceptions}
\begin{itemize}
    \item Case \case{D3L}: In this case we choose a non-fixed end from $\beta$ or $\ubeta$ to end in the type \fatPointOnVertex{} vertex supporting the point $\cP_1 = d$. In this case, the floor $\cF$ additionally receives the multiplicity of this vertex, which is $\gamma(m, d)$ and there is no factor of $m^\Aone$ for the end which is being fixed and terminates in $\cF$.

    \item Case \case{D3R}: Similar to case \case{D3L} the floor multiplicity sees an additional $\gamma(m, d)$ for the type \fatPointOnVertex{} vertex. The $m^\Aone$ from $\mult^\Aone(\cF)$ where $m$ is the weight of the connector coming out of the type \fatPointOnVertex{} vertex is still present like in the general case.

    \item Case \case{D4}: See \cref{sec-case_D4} below.
\end{itemize}

\subsection{Case \case{D4}} \label{sec-case_D4}

In principle, this case doubles the choices of case \case{S3} since there are two floors $\cF_1$ and $\cF_2$ being cut off simultaneously. Each of the floors has its own degree $\delta_i$ for $i = 1,2$ and the Minkowski sum condition now reads
\[ \Delta = \delta_1+ \delta_2 + \Delta_1 + \cdots + \Delta_\omega. \]
In order for the whole tropical curve to be connected and rational, there must be precisely one component $\cC_0$ which connects to both floors. In particular, this means $\omega \geq 1$ and $|\ubeta^0| \geq 2$. Every other component connects to just one floor. We now distinguish further if the floors are equal or even potentially twin in analogy to the notions defined in \cref{def:potentially_twin} for components. 

\begin{definition}
    Two floors $\cF_1$ and $\cF_2$ which are connected through a shared component $\cC_0$ are \emph{equal} if they agree in every parameter. More precisely, they are equal if they
    \begin{itemize}
    	\item have the same degree $\delta_1 = \delta_2$,
    	\item receive the same fixed ends $\alpha_{\cF_1} = \alpha_{\cF_2}$, where the equality respects all $\half{d_i}$'s,
    	\item the weights of the connecting elevators between $\cF_1$ and $\cC_0$ as well as between $\cF_2$ and $\cC_0$ are the same, and
    	\item there is a bijection between components $\cC \neq \cC_0$ attaching to $\cF_1$ and components $\cC' \neq \cC_0$ attaching to $\cF_2$ such that the bijection pairs up equal components $\cC = \cC'$ (equal in the sense of \cref{def:potentially_twin}) with connecting elevators of the same weight.
    \end{itemize}
    If two floors are equal we write $\cF_1 = \cF_2$. Moreover, we say that two equal floors are \emph{potentially twin} if additionally $\alpha_{\cF_1}$ does not contain any $k$ and the bijection of components $\cC \leftrightarrow \cC'$ only pairs up potentially twin components. If two floors are potentially twin we denote this by a box around them: $\boxed{\cF_1 \vert \cF_2}$.
\end{definition}

We now distinguish cases: If $\cF_1$ and $\cF_2$ are not potentially twin, then the local multiplicity is 
\[ \gw{2, 2d} \mult^\Aone(\cF_1) \mult^\Aone(\cF_2) \prod \gw{2, 2d_i}, \]
where $\cP_1 = d$ is the moving point, $\mult^\Aone(\cF_i)$ is like in \cref{eq:mult_F}, and the final product runs over the $d_i$ which appear as $\half{d_i}$ in both $\alpha_{\cF_1}$ and $\alpha_{\cF_2}$.
In this case, the two connectors of $\cC_0$ correspond to two $k$'s stored in $\ubeta^0$. 
The pair of floors is unordered. If the floors are equal but not potentially twin, the multinomials count every configuration twice; this is corrected by adding a combinatorial factor of $\frac{1}{2}$ to avoid overcounting.  

If $\cF_1$ and $\cF_2$ are potentially twin, then the local multiplicity uses the vertex type \allDoubleVertex{} multiplicity for the vertices on the floor with left-facing ends $\alpha_{\cF_1} = \alpha_{\cF_2}$: 
%and square roots of the twin edge multiplicities of the double connectors exiting the floor to the right:
\[ \mult^\Aone(\boxed{\cF_1 | \cF_2}) = \prod_{m \geq 0 \text{ and } \half{d_i} \in (\alpha_{\cF_1})_m} \langle d^{m}_i\rangle \big( \gw{2}+\gw{2dd_i}\big). \] % \cdot \prod_{\text{pairs of twin components}} (m,d)^\Aone, \]
%where the second product does not include the twin connector to the shared component $\cC_0$.
It is in this case of $\cF_1$ and $\cF_2$ that we add the current moving points' $d$ into $\ubeta$. This holds for the component $\cC_0$, where we put a whole $d$ into $\ubeta^0$, but also for all potentially twin components $\cC$ and $\cC'$ attaching to $\cF_1$ and $\cF_2$: these will receive $\half{d}$ in $\ubeta$ each.

Since all connectors of potentially twin floors are potentially twin edges, their multiplicities will be accounted for in \cref{sec:reducible_count} when we compute $N^{\Aone, \trop}(\boxed{\cC_i \vert \cC_j})$ for every pair of twin components $\cC_i$ and $\cC_j$. The only exception is the connector of component $\cC_0$ which may or may not be a twin elevator. For this one the multiplicity of the connector will be accounted for further down in the recursion when these ends are being processed.

\begin{figure}[ht]
    \centering
    % Generated by `python3 -m caporaso_harris paperfigs` (d4_floor_multiplicity). Do not edit by hand.
\begin{tabular}{c@{\hspace{0.9cm}}c@{\hspace{0.9cm}}c}
\begin{tikzpicture}[paperfigsmall]
\draw[floorline] (1.000,0.220) -- (1.000,-0.450);
\draw[floorline] (1.000,-0.450) -- (1.210,-0.650);
\draw[floorline] (1.210,-0.650) -- (1.000,-0.850);
\draw[floorline] (1.000,-0.850) -- (1.000,-1.520);
\draw[floorline] (1.420,0.220) -- (1.420,-0.450);
\draw[floorline] (1.420,-0.450) -- (1.210,-0.650);
\draw[floorline] (1.210,-0.650) -- (1.420,-0.850);
\draw[floorline] (1.420,-0.850) -- (1.420,-1.520);
\draw[draw=cut, line width=0.80pt] (1.000,-1.520) -- (1.000,-1.680);
\draw[draw=cut, line width=0.80pt] (1.000,0.220) -- (1.160,0.380);
\draw[draw=cut, line width=0.80pt] (1.420,-1.520) -- (1.420,-1.680);
\draw[draw=cut, line width=0.80pt] (1.420,0.220) -- (1.580,0.380);
\draw[draw=black!75, line width=0.60pt] (0.000,0.045) -- (1.000,0.045);
\draw[draw=black!75, line width=0.60pt] (0.000,-0.045) -- (1.000,-0.045);
\draw[black!75, line width=0.50pt] (0.030,0.130) -- (0.110,0.000) -- (0.030,-0.130);
\node[inner sep=1pt, anchor=east, text=black!75, font=\tiny] at (0.000,0.000) {$d_{2}$};
\draw[draw=white, line width=2.60pt] (0.900,-0.360) -- (1.100,-0.360);
\draw[draw=black!75, line width=0.60pt] (0.000,-0.315) -- (1.420,-0.315);
\draw[draw=black!75, line width=0.60pt] (0.000,-0.405) -- (1.420,-0.405);
\draw[black!75, line width=0.50pt] (0.030,-0.230) -- (0.110,-0.360) -- (0.030,-0.490);
\node[inner sep=1pt, anchor=east, text=black!75, font=\tiny] at (0.000,-0.360) {$d_{3}$};
\draw[draw=white, line width=2.60pt] (1.320,-0.940) -- (1.520,-0.940);
\draw[draw=fixu, line width=0.60pt, densely dashed] (1.000,-0.940) -- (2.700,-0.940);
\draw[draw=fixu, line width=0.60pt, densely dashed] (1.420,-1.300) -- (2.700,-1.300);
\node[bubble, minimum width=0.78cm, minimum height=0.72cm] at (2.820,-1.120) {$\mathcal C_0$};
\node[mpoint, inner sep=2.3pt] at (1.210,-0.650) {};
\node[inner sep=1pt, anchor=west, text=red!80!black, font=\fontsize{4.5}{4.5}\selectfont] at (1.480,-0.650) {$d_{1}$};
\draw[vertexmark] (1.000,-0.940) circle (0.12);
\draw[vertexmark] (1.420,-1.300) circle (0.12);
\end{tikzpicture} &
\begin{tikzpicture}[paperfigsmall]
\draw[floorline] (1.000,0.220) -- (1.000,-1.170);
\draw[floorline] (1.000,-1.170) -- (1.210,-1.370);
\draw[floorline] (1.210,-1.370) -- (1.000,-1.570);
\draw[floorline] (1.000,-1.570) -- (1.000,-2.240);
\draw[floorline] (1.420,0.220) -- (1.420,-1.170);
\draw[floorline] (1.420,-1.170) -- (1.210,-1.370);
\draw[floorline] (1.210,-1.370) -- (1.420,-1.570);
\draw[floorline] (1.420,-1.570) -- (1.420,-2.240);
\draw[draw=cut, line width=0.80pt] (1.000,-2.240) -- (1.000,-2.400);
\draw[draw=cut, line width=0.80pt] (1.000,0.220) -- (1.160,0.380);
\draw[draw=cut, line width=0.80pt] (1.420,-2.240) -- (1.420,-2.400);
\draw[draw=cut, line width=0.80pt] (1.420,0.220) -- (1.580,0.380);
\draw[draw=black!75, line width=0.60pt] (0.000,0.000) -- (1.000,0.000);
\draw[black!75, line width=0.50pt] (0.030,0.065) -- (0.110,0.000) -- (0.030,-0.065);
\draw[draw=black!75, line width=0.60pt] (0.000,-0.315) -- (0.280,-0.315);
\draw[draw=black!75, line width=0.60pt] (0.000,-0.405) -- (0.280,-0.405);
\draw[draw=black!75, line width=0.60pt] (0.280,-0.315) -- (1.000,-0.315);
\draw[black!75, line width=0.50pt] (0.030,-0.230) -- (0.110,-0.360) -- (0.030,-0.490);
\node[inner sep=1pt, anchor=east, text=black!75, font=\tiny] at (0.000,-0.360) {$d_{2}$};
\draw[draw=white, line width=2.60pt] (0.900,-0.720) -- (1.100,-0.720);
\draw[draw=black!75, line width=0.60pt] (0.280,-0.405) -- (0.580,-0.720);
\draw[draw=black!75, line width=0.60pt] (0.580,-0.720) -- (1.420,-0.720);
\draw[draw=white, line width=2.60pt] (0.900,-1.080) -- (1.100,-1.080);
\draw[draw=black!75, line width=0.60pt] (0.000,-1.080) -- (1.420,-1.080);
\draw[black!75, line width=0.50pt] (0.030,-1.015) -- (0.110,-1.080) -- (0.030,-1.145);
\draw[draw=white, line width=2.60pt] (1.320,-1.660) -- (1.520,-1.660);
\draw[draw=fixu, line width=0.60pt, densely dashed] (1.000,-1.660) -- (2.700,-1.660);
\draw[draw=fixu, line width=0.60pt, densely dashed] (1.420,-2.020) -- (2.700,-2.020);
\node[bubble, minimum width=0.78cm, minimum height=0.72cm] at (2.820,-1.840) {$\mathcal C_0$};
\node[mpoint, inner sep=2.3pt] at (1.210,-1.370) {};
\node[inner sep=1pt, anchor=west, text=red!80!black, font=\fontsize{4.5}{4.5}\selectfont] at (1.480,-1.370) {$d_{1}$};
\draw[vertexmark] (1.000,-1.660) circle (0.12);
\draw[vertexmark] (1.420,-2.020) circle (0.12);
\end{tikzpicture} &
\begin{tikzpicture}[paperfigsmall]
\draw[floorline] (1.150,-1.250) -- (1.150,0.220);
\draw[floorline] (1.270,-1.250) -- (1.270,0.220);
\draw[draw=cut, line width=0.80pt] (1.150,-1.250) -- (1.150,-1.410);
\draw[draw=cut, line width=0.80pt] (1.150,0.220) -- (1.310,0.380);
\draw[draw=cut, line width=0.80pt] (1.270,-1.250) -- (1.270,-1.410);
\draw[draw=cut, line width=0.80pt] (1.270,0.220) -- (1.430,0.380);
\draw[draw=black!75, line width=0.60pt] (0.000,0.045) -- (1.150,0.045);
\draw[draw=black!75, line width=0.60pt] (0.000,-0.045) -- (1.150,-0.045);
\draw[black!75, line width=0.50pt] (0.030,0.130) -- (0.110,0.000) -- (0.030,-0.130);
\node[inner sep=1pt, anchor=east, text=black!75, font=\tiny] at (0.000,0.000) {$d_{2}$};
\draw[draw=black!75, line width=0.60pt] (0.000,-0.315) -- (1.150,-0.315);
\draw[draw=black!75, line width=0.60pt] (0.000,-0.405) -- (1.150,-0.405);
\draw[black!75, line width=0.50pt] (0.030,-0.230) -- (0.110,-0.360) -- (0.030,-0.490);
\node[inner sep=1pt, anchor=east, text=black!75, font=\tiny] at (0.000,-0.360) {$d_{3}$};
\draw[draw=fixu, line width=0.60pt, densely dashed] (1.270,-0.940) -- (2.700,-0.940);
\draw[draw=fixu, line width=0.60pt, densely dashed] (1.270,-1.030) -- (2.700,-1.030);
\node[inner sep=1pt, anchor=south, text=fixu!70!black, font=\fontsize{4.5}{4.5}\selectfont] at (2.210,-0.920) {$d_{1}$};
\node[bubble, minimum width=0.78cm, minimum height=0.45cm] at (2.820,-0.985) {$\mathcal C_0$};
\draw[dbl, line width=0.60pt, rounded corners=1.5pt] (1.070,-1.280) rectangle (1.350,0.250);
\node[inner sep=1pt, anchor=south, text=dbl, font=\fontsize{4.5}{4.5}\selectfont] at (1.070,0.260) {$T_{1}$};
\node[mpoint, inner sep=2.3pt] at (1.210,-0.650) {};
\node[inner sep=1pt, anchor=west, text=red!80!black, font=\fontsize{4.5}{4.5}\selectfont] at (1.330,-0.650) {$d_{1}$};
\draw[vertexmark] (1.210,0.000) circle (0.15);
\draw[vertexmark] (1.210,-0.360) circle (0.15);
\end{tikzpicture} \\[4pt]
(a) not equal & (b) equal but not potentially twin & (c) potentially twin
\end{tabular}
    \caption{Case \case{D4}: the double point $\cP_1 = d_1$ lies on two floors, $\cC_0$ is the shared component. The encircled vertices are those accounted for in the multiplicity of the floors. In this example the distinction between not equal, equal, and twin is governed by the distribution of fixed ends.}
    \label{fig:d4_floor_multiplicity}
\end{figure}
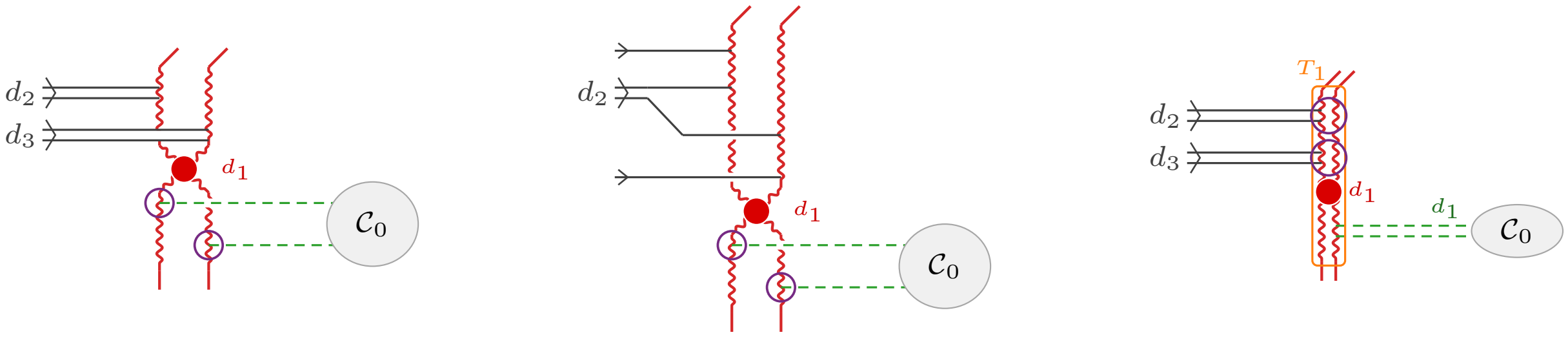

%%%%%%%%%%%%%%%%%%%%%%%%%%%%%%%%%%%%%%%%%%%%%%%%%%%%%%%%%%%%%%%%%%%%%%%%%%%%%%%%%%%%%%%
\section{Counting reducible curves}
\label{sec:reducible_count}
%%%%%%%%%%%%%%%%%%%%%%%%%%%%%%%%%%%%%%%%%%%%%%%%%%%%%%%%%%%%%%%%%%%%%%%%%%%%%%%%%%%%%%%

In this section we want to give a formula for the count of reducible curves. For $j = 1, \dots, \omega$ let $\cC_j = (\Delta^j, \alpha^j, \beta^j, \ubeta^j, \cP^j)$ be valid curve date packages in the sense of \cref{def:curve_data}. 
If the $\cC_j$ come out of the distribution of curve data to the new components in the context of cutting a floor, then they will contain formal symbols of the form $\half{d_i}$ as well.

Now, if for every $j$ we have a parametrized tropical curve $f_j : \Gamma_j \to \RR^2$ adapted to curve data package $\cC_j$, then the union
\[ f_1 \sqcup \cdots \sqcup f_\omega : \Gamma_1 \sqcup \cdots \sqcup \Gamma_\omega \longrightarrow \RR^2 \]
is a reducible tropical curve with fixed ends $\bigcup \alpha^j$, non-fixed non-named ends $\sum \beta^j$, and non-fixed named ends $\bigcup \ubeta^j$. In these unions we allow to recombine two symbols $\half{d_i}$ into a single $d_i$. 
We define 
\[ N^{\Aone, \trop}(\cC_1 | \cdots | \cC_\omega) = \sum_{f_1 \sqcup \cdots \sqcup f_\omega : \Gamma_1 \sqcup \cdots \sqcup \Gamma_\omega \to \RR^2} \mult^{\big(\bigcup \alpha^j, \sum \beta^j, \bigcup \ubeta^j \big)} (\Gamma_1 \sqcup \cdots \sqcup \Gamma_\omega, f_1 \sqcup \cdots \sqcup f_\omega) \]
where the sum runs over all reducible rational curves such that each $f_j : \Gamma_j \to \RR^2$ is adapted to the curve data package $\cC_j$. The multiplicity of a reducible curve is defined as in \cref{def:count} --- the original definition never used the connectedness of the tropical curve.
The key difficulty which we address in this section is that if two irreducible pieces $f_1 : \Gamma \to \RR^2$ and $f_2 : \Gamma_2 \to \RR^2$ are identical, then they form the two branches of a twin tree and hence $\mult^{(\alpha, \beta, \ubeta)}(f_1 \sqcup f_2)$ is a product of twin tree multiplicities, as opposed to $\mult^{(\alpha, \beta, \ubeta)}(f_1) \cdot \mult^{(\alpha, \beta, \ubeta)}(f_2)$.

\subsection{Resolving reducible counts apart from twin components}

In the classical recursion \cref{eq:modified_classical_CH} the count of reducible curves splits as a product over the counts $N^{\Aone, \trop}(\cC_j)$ and this structure persists as long as there are no twin components. 

\begin{definition}
    \label{def:remove_half_ds}
    Let $\cC$ be a curve data package. We denote with $\overline{\cC}$ the curve data package which arises from $\cC$ by replacing every $\half{d_i}$ with a $k$.
\end{definition}

Recall from \cref{def:potentially_twin} that two curve packages $\cC_{1}$ and $\cC_{2}$ are \emph{equal} if they are equal in every entry, respecting the $\half{d_i}$-symbols. More specially, they are \emph{potentially twin} if $\alpha^i$, $\ubeta^i$ and $\cP^i$ consist only of $\frac{1}{2}d_i$-symbols, except for possibly the connector edge which may be a $k$ in $\ubeta$ if the components attach to the same floor or another $\half{d}$ if they attach to a twin pair of floors.
If $\cC_1$ and $\cC_2$ are potentially twin, we will put the curve data packages $\cC_1$ and $\cC_2$ next to each other and put a box around them: $\boxed{\cC_1 | \cC_2}$.

Now let $\cC_1, \ldots, \cC_\omega$ be the curve data packages coming out of the distribution of curve data to the new components. Assume that $\boxed{\cC_1|\cC_{t+1}}, \ldots, \boxed{\cC_{t}|\cC_{2t}}$ are all the potentially twin pairs among the $\cC_i$. On the indices $\{2t+1, \ldots, \omega\}$, equality of curve data packages defines an equivalence relation. Let $\sigma$ be the product of the factorials of the cardinalities of the equivalence classes. Then 
\begin{multline*}
    N^{\Aone, \trop} \left( \boxed{\cC_1 | \cC_{t+1}} | \cdots | \boxed{\cC_t |\cC_{2t}} | \cC_{2t+1} | \cdots \cC_\omega \right) \\
    = \prod_{i = 1}^t N^{\Aone, \trop} \left( \boxed{\cC_i | \cC_{t+i}} \right) \cdot \frac{1}{\sigma}  \prod_{\half{d_i} \in \cC_{2t+1} \cup \cdots \cup \cC_\omega} \gw{2,2d_i} \prod_{\half{d_i} \in \ubeta^{2t+1} \cup \cdots \cup \ubeta^\omega} (m^\Aone)^2 \cdot \prod_{i = 2t+1}^\omega N^{\Aone, \trop} (\overline{\cC}_i),
\end{multline*}
where the product over $\gw{2,2d_i}$ runs over all $d_i$ which appear anywhere in the curve data packages $\cC_{2t+1}, \ldots, \cC_\omega$ as $\half{d_i}$ and the product over the $(m^\Aone)^2$ runs over the $d_i$ which appear in any of the $\ubeta^{2t+1}, \ldots, \ubeta^\omega$. The latter again accounts for the philosophy that a $d$ stored in $\ubeta$ is a situation where no part of the edge multiplicity is processed yet. For parts of the tropical curve where these ends are certainly not twin, the first half of this multiplicity is precisely $(m^\Aone)^2$.

\begin{remark}
	Some clarifications about special cases are in order:
	\begin{enumerate}
		\item In cases \case{D2} and \case{D3R} the component receiving the end which connects to the moving double point is never considered equal to any other component.
		\item In case \case{D4} we distinguish: if the two floors are not potentially twin, then components can only be equal/ potentially twin to other components attaching to the same floor. If the two floors are potentially twin, then each component $\cC$ attaching to only one floor has a potentially twin partner $\cC'$ attaching only to the other floor. These are treated as a potentially twin pair of components here.
	\end{enumerate}
\end{remark}

\subsection{Reducible counts of twin components}

Let $\cC_1$ and $\cC_2$ be potentially twin curve data packages. 
In general, the computation of $N^{\Aone,\trop}(\overline{\cC_i})$ involves more than one tropical curve.
Naively, one could try to compute $N^{\Aone, \trop}(\boxed{\cC_1 | \cC_2})$ as a product $N^{\Aone, \trop}(\overline{\cC_1}) \cdot N^{\Aone, \trop}(\overline{\cC_2})$, but this in fact over counts by a factor of 2, see \cref{fig:twin_pair_grid}.
The idea is that on the ``diagonal", where we count reducible tropical curves $f \sqcup f : \Gamma \sqcup \Gamma \to \RR^2$ where the two branches agree, the over count manifests itself by wrongly using multiplicity $\mult^{(\alpha, \beta, \ubeta)}(\Gamma,f)^2$ for such a $f \sqcup f$, which has twice the rank of the correct twin tree multiplicity. Away from the diagonal, the multiplicity is correct and the over count is merely combinatorial. We resolve the over count by correcting manually on the diagonal and combinatorially off the diagonal. For this define 
\[D:=\sum_{(\Gamma,f)}\big(\mult^{(\alpha,\beta,\ubeta)}(\Gamma,f)\big)^2\]
where the sum goes over all $(\Gamma,f)$ adapted to $\overline{\cC_1}$. This quantity is computed in \cref{thm:all_double_recursion}.
Collect all the $d_1, \dots, d_\ell$ which occur as $\half{d_i}$ in $\cP^1=\cP^2$, $\alpha^1=\alpha^2$, and $\ubeta^1=\ubeta^2$ and suppose the $d_i$ appearing in $\ubeta^1 = \ubeta^2$ are the first $\ell'$ of them (this does not include the connector which is the only $k$ in $\ubeta^i$). Let $m_i$ be the weight of the ends carrying $d_i$ for $i = 1, \ldots, \ell'$ and let $m_c$ be the weight of the connector edges.
Let $\Nt^{\Aone,\trop}(\cC_1)$ be the count of all twin trees adapted to $\cC_1$, using the arithmetic multiplicities (see \cref{eq-twintreecount}).  
We set
\begin{equation} \label{eq:twin_count}
    N^{\Aone,\trop}(\boxed{\cC_1|\cC_2}):= \frac{1}{2}\Big(\prod_{i=1}^\ell\gw{2,2d_i} \Big) \cdot (m_c^\Aone )^2 \prod_{i = 1}^{\ell'} (m_i^\Aone)^2 \cdot \big(N^{\Aone,\trop}(\overline{\cC}_1)^2-D \big)+ \Nt^{\Aone,\trop}(\cC_1).
\end{equation}

\begin{example}
    To explain the idea behind \cref{eq:twin_count}, suppose we have potentially twin components $\cC_1 = \cC_2 = \big(\Delta_3, (\half{d_7}, \half{d_8}), 1, \emptyset, (\half{d_1}, \ldots, \half{d_6})\big)$. In a sufficiently large count (like here cubics) we will have multiple combinatorial types of tropical curves contribute to the count $N^{\Aone, \trop}(\overline{\cC}_i)$. Consider two such combinatorial types and call them A and B. When computing 
    \[ \Big(\prod_{i=1}^\ell\gw{2,2d_i} \Big)\cdot(N^{\Aone,\trop}(\overline{\cC}_1)^2) \]
    we range over all combinations of types A and B for components $C_1$ and $C_2$.
    \cref{fig:twin_pair_grid} illustrates how this over counts: off the diagonal, this is simply over count by a factor of 2, but on the diagonal the curves we see are actually twin trees and hence should be counted with twin tree multiplicity. \cref{eq:twin_count} manually corrects for this over counting and counts twin trees with the twin tree multiplicity.
    
    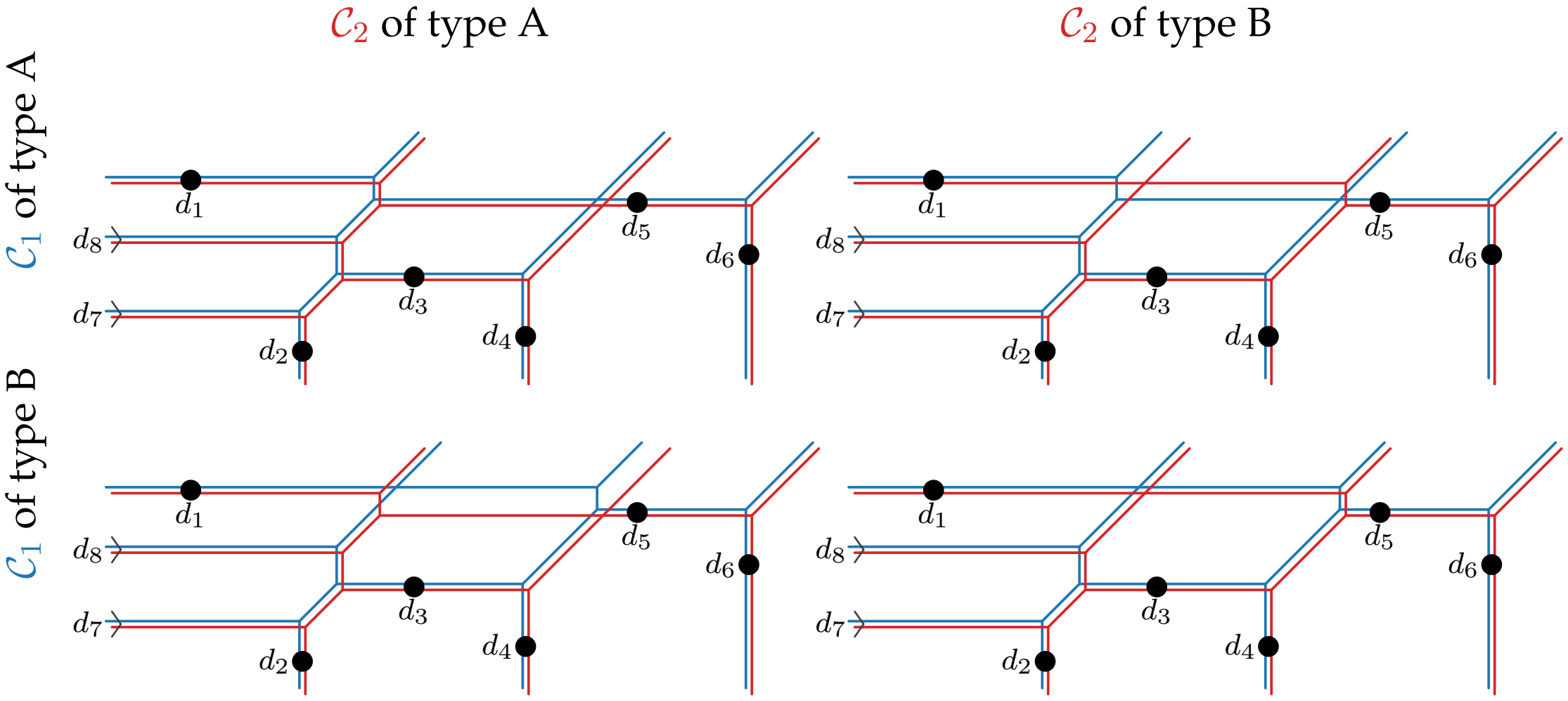
\begin{figure}[ht]
        \centering
        % Generated by `python3 -m caporaso_harris paperfigs` (twin_pair_grid). Do not edit by hand.
\begin{tabular}{c@{\hspace{6pt}}c@{\hspace{14pt}}c}
\multicolumn{1}{c}{}&\multicolumn{1}{c}{\textcolor{cut}{$\cC_2$} of type A}&\multicolumn{1}{c}{\textcolor{cut}{$\cC_2$} of type B}\\
\rotatebox{90}{\textcolor{fixb}{$\cC_1$} of type A} &
\begin{tikzpicture}[twingrid]
\begin{scope}[transform canvas={shift={(-0.028,0.028)}}]
\draw[tw1] (3.000,-0.900) -- (3.000,-0.500) -- (3.000,0.000) -- (3.500,0.500) -- (3.500,1.000) -- (4.000,1.500) -- (4.000,1.800) -- (4.600,2.400);
\draw[tw1] (6.000,-0.900) -- (6.000,-0.300) -- (6.000,0.500) -- (7.900,2.400);
\draw[tw1] (9.000,-0.900) -- (9.000,0.800) -- (9.000,1.500) -- (9.900,2.400);
\draw[tw1] (3.500,0.500) -- (6.000,0.500);
\draw[tw1] (4.000,1.500) -- (9.000,1.500);
\draw[tw1] (0.400,1.800) -- (4.000,1.800);
\draw[tw1] (0.400,0.000) -- (3.000,0.000);
\draw[tw1] (0.400,1.000) -- (3.500,1.000);
\end{scope}
\begin{scope}[transform canvas={shift={(0.028,-0.028)}}]
\draw[tw2] (3.000,-0.900) -- (3.000,-0.500) -- (3.000,0.000) -- (3.500,0.500) -- (3.500,1.000) -- (4.000,1.500) -- (4.000,1.800) -- (4.600,2.400);
\draw[tw2] (6.000,-0.900) -- (6.000,-0.300) -- (6.000,0.500) -- (7.900,2.400);
\draw[tw2] (9.000,-0.900) -- (9.000,0.800) -- (9.000,1.500) -- (9.900,2.400);
\draw[tw2] (3.500,0.500) -- (6.000,0.500);
\draw[tw2] (4.000,1.500) -- (9.000,1.500);
\draw[tw2] (0.400,1.800) -- (4.000,1.800);
\draw[tw2] (0.400,0.000) -- (3.000,0.000);
\draw[tw2] (0.400,1.000) -- (3.500,1.000);
\end{scope}
\draw[black!75, line width=0.5pt] (0.440,0.170) -- (0.560,0.000) -- (0.440,-0.170);
\node[twlbl, anchor=east] at (0.400,0.000) {$d_7$};
\draw[black!75, line width=0.5pt] (0.440,1.170) -- (0.560,1.000) -- (0.440,0.830);
\node[twlbl, anchor=east] at (0.400,1.000) {$d_8$};
\fill (1.500,1.800) circle (0.14);
\node[twlbl, anchor=north, yshift=-2pt] at (1.500,1.800) {$d_1$};
\fill (3.000,-0.500) circle (0.14);
\node[twlbl, anchor=east, xshift=-2pt] at (3.000,-0.500) {$d_2$};
\fill (4.500,0.500) circle (0.14);
\node[twlbl, anchor=north, yshift=-2pt] at (4.500,0.500) {$d_3$};
\fill (6.000,-0.300) circle (0.14);
\node[twlbl, anchor=east, xshift=-2pt] at (6.000,-0.300) {$d_4$};
\fill (7.500,1.500) circle (0.14);
\node[twlbl, anchor=north, yshift=-2pt] at (7.500,1.500) {$d_5$};
\fill (9.000,0.800) circle (0.14);
\node[twlbl, anchor=east, xshift=-2pt] at (9.000,0.800) {$d_6$};
\end{tikzpicture} &
\begin{tikzpicture}[twingrid]
\begin{scope}[transform canvas={shift={(-0.028,0.028)}}]
\draw[tw1] (3.000,-0.900) -- (3.000,-0.500) -- (3.000,0.000) -- (3.500,0.500) -- (3.500,1.000) -- (4.000,1.500) -- (4.000,1.800) -- (4.600,2.400);
\draw[tw1] (6.000,-0.900) -- (6.000,-0.300) -- (6.000,0.500) -- (7.900,2.400);
\draw[tw1] (9.000,-0.900) -- (9.000,0.800) -- (9.000,1.500) -- (9.900,2.400);
\draw[tw1] (3.500,0.500) -- (6.000,0.500);
\draw[tw1] (4.000,1.500) -- (9.000,1.500);
\draw[tw1] (0.400,1.800) -- (4.000,1.800);
\draw[tw1] (0.400,0.000) -- (3.000,0.000);
\draw[tw1] (0.400,1.000) -- (3.500,1.000);
\end{scope}
\begin{scope}[transform canvas={shift={(0.028,-0.028)}}]
\draw[tw2] (3.000,-0.900) -- (3.000,-0.500) -- (3.000,0.000) -- (3.500,0.500) -- (3.500,1.000) -- (4.900,2.400);
\draw[tw2] (6.000,-0.900) -- (6.000,-0.300) -- (6.000,0.500) -- (7.000,1.500) -- (7.000,1.800) -- (7.600,2.400);
\draw[tw2] (9.000,-0.900) -- (9.000,0.800) -- (9.000,1.500) -- (9.900,2.400);
\draw[tw2] (3.500,0.500) -- (6.000,0.500);
\draw[tw2] (7.000,1.500) -- (9.000,1.500);
\draw[tw2] (0.400,1.800) -- (7.000,1.800);
\draw[tw2] (0.400,0.000) -- (3.000,0.000);
\draw[tw2] (0.400,1.000) -- (3.500,1.000);
\end{scope}
\draw[black!75, line width=0.5pt] (0.440,0.170) -- (0.560,0.000) -- (0.440,-0.170);
\node[twlbl, anchor=east] at (0.400,0.000) {$d_7$};
\draw[black!75, line width=0.5pt] (0.440,1.170) -- (0.560,1.000) -- (0.440,0.830);
\node[twlbl, anchor=east] at (0.400,1.000) {$d_8$};
\fill (1.500,1.800) circle (0.14);
\node[twlbl, anchor=north, yshift=-2pt] at (1.500,1.800) {$d_1$};
\fill (3.000,-0.500) circle (0.14);
\node[twlbl, anchor=east, xshift=-2pt] at (3.000,-0.500) {$d_2$};
\fill (4.500,0.500) circle (0.14);
\node[twlbl, anchor=north, yshift=-2pt] at (4.500,0.500) {$d_3$};
\fill (6.000,-0.300) circle (0.14);
\node[twlbl, anchor=east, xshift=-2pt] at (6.000,-0.300) {$d_4$};
\fill (7.500,1.500) circle (0.14);
\node[twlbl, anchor=north, yshift=-2pt] at (7.500,1.500) {$d_5$};
\fill (9.000,0.800) circle (0.14);
\node[twlbl, anchor=east, xshift=-2pt] at (9.000,0.800) {$d_6$};
\end{tikzpicture} \\[6pt]
\rotatebox{90}{\textcolor{fixb}{$\cC_1$} of type B} &
\begin{tikzpicture}[twingrid]
\begin{scope}[transform canvas={shift={(-0.028,0.028)}}]
\draw[tw1] (3.000,-0.900) -- (3.000,-0.500) -- (3.000,0.000) -- (3.500,0.500) -- (3.500,1.000) -- (4.900,2.400);
\draw[tw1] (6.000,-0.900) -- (6.000,-0.300) -- (6.000,0.500) -- (7.000,1.500) -- (7.000,1.800) -- (7.600,2.400);
\draw[tw1] (9.000,-0.900) -- (9.000,0.800) -- (9.000,1.500) -- (9.900,2.400);
\draw[tw1] (3.500,0.500) -- (6.000,0.500);
\draw[tw1] (7.000,1.500) -- (9.000,1.500);
\draw[tw1] (0.400,1.800) -- (7.000,1.800);
\draw[tw1] (0.400,0.000) -- (3.000,0.000);
\draw[tw1] (0.400,1.000) -- (3.500,1.000);
\end{scope}
\begin{scope}[transform canvas={shift={(0.028,-0.028)}}]
\draw[tw2] (3.000,-0.900) -- (3.000,-0.500) -- (3.000,0.000) -- (3.500,0.500) -- (3.500,1.000) -- (4.000,1.500) -- (4.000,1.800) -- (4.600,2.400);
\draw[tw2] (6.000,-0.900) -- (6.000,-0.300) -- (6.000,0.500) -- (7.900,2.400);
\draw[tw2] (9.000,-0.900) -- (9.000,0.800) -- (9.000,1.500) -- (9.900,2.400);
\draw[tw2] (3.500,0.500) -- (6.000,0.500);
\draw[tw2] (4.000,1.500) -- (9.000,1.500);
\draw[tw2] (0.400,1.800) -- (4.000,1.800);
\draw[tw2] (0.400,0.000) -- (3.000,0.000);
\draw[tw2] (0.400,1.000) -- (3.500,1.000);
\end{scope}
\draw[black!75, line width=0.5pt] (0.440,0.170) -- (0.560,0.000) -- (0.440,-0.170);
\node[twlbl, anchor=east] at (0.400,0.000) {$d_7$};
\draw[black!75, line width=0.5pt] (0.440,1.170) -- (0.560,1.000) -- (0.440,0.830);
\node[twlbl, anchor=east] at (0.400,1.000) {$d_8$};
\fill (1.500,1.800) circle (0.14);
\node[twlbl, anchor=north, yshift=-2pt] at (1.500,1.800) {$d_1$};
\fill (3.000,-0.500) circle (0.14);
\node[twlbl, anchor=east, xshift=-2pt] at (3.000,-0.500) {$d_2$};
\fill (4.500,0.500) circle (0.14);
\node[twlbl, anchor=north, yshift=-2pt] at (4.500,0.500) {$d_3$};
\fill (6.000,-0.300) circle (0.14);
\node[twlbl, anchor=east, xshift=-2pt] at (6.000,-0.300) {$d_4$};
\fill (7.500,1.500) circle (0.14);
\node[twlbl, anchor=north, yshift=-2pt] at (7.500,1.500) {$d_5$};
\fill (9.000,0.800) circle (0.14);
\node[twlbl, anchor=east, xshift=-2pt] at (9.000,0.800) {$d_6$};
\end{tikzpicture} &
\begin{tikzpicture}[twingrid]
\begin{scope}[transform canvas={shift={(-0.028,0.028)}}]
\draw[tw1] (3.000,-0.900) -- (3.000,-0.500) -- (3.000,0.000) -- (3.500,0.500) -- (3.500,1.000) -- (4.900,2.400);
\draw[tw1] (6.000,-0.900) -- (6.000,-0.300) -- (6.000,0.500) -- (7.000,1.500) -- (7.000,1.800) -- (7.600,2.400);
\draw[tw1] (9.000,-0.900) -- (9.000,0.800) -- (9.000,1.500) -- (9.900,2.400);
\draw[tw1] (3.500,0.500) -- (6.000,0.500);
\draw[tw1] (7.000,1.500) -- (9.000,1.500);
\draw[tw1] (0.400,1.800) -- (7.000,1.800);
\draw[tw1] (0.400,0.000) -- (3.000,0.000);
\draw[tw1] (0.400,1.000) -- (3.500,1.000);
\end{scope}
\begin{scope}[transform canvas={shift={(0.028,-0.028)}}]
\draw[tw2] (3.000,-0.900) -- (3.000,-0.500) -- (3.000,0.000) -- (3.500,0.500) -- (3.500,1.000) -- (4.900,2.400);
\draw[tw2] (6.000,-0.900) -- (6.000,-0.300) -- (6.000,0.500) -- (7.000,1.500) -- (7.000,1.800) -- (7.600,2.400);
\draw[tw2] (9.000,-0.900) -- (9.000,0.800) -- (9.000,1.500) -- (9.900,2.400);
\draw[tw2] (3.500,0.500) -- (6.000,0.500);
\draw[tw2] (7.000,1.500) -- (9.000,1.500);
\draw[tw2] (0.400,1.800) -- (7.000,1.800);
\draw[tw2] (0.400,0.000) -- (3.000,0.000);
\draw[tw2] (0.400,1.000) -- (3.500,1.000);
\end{scope}
\draw[black!75, line width=0.5pt] (0.440,0.170) -- (0.560,0.000) -- (0.440,-0.170);
\node[twlbl, anchor=east] at (0.400,0.000) {$d_7$};
\draw[black!75, line width=0.5pt] (0.440,1.170) -- (0.560,1.000) -- (0.440,0.830);
\node[twlbl, anchor=east] at (0.400,1.000) {$d_8$};
\fill (1.500,1.800) circle (0.14);
\node[twlbl, anchor=north, yshift=-2pt] at (1.500,1.800) {$d_1$};
\fill (3.000,-0.500) circle (0.14);
\node[twlbl, anchor=east, xshift=-2pt] at (3.000,-0.500) {$d_2$};
\fill (4.500,0.500) circle (0.14);
\node[twlbl, anchor=north, yshift=-2pt] at (4.500,0.500) {$d_3$};
\fill (6.000,-0.300) circle (0.14);
\node[twlbl, anchor=east, xshift=-2pt] at (6.000,-0.300) {$d_4$};
\fill (7.500,1.500) circle (0.14);
\node[twlbl, anchor=north, yshift=-2pt] at (7.500,1.500) {$d_5$};
\fill (9.000,0.800) circle (0.14);
\node[twlbl, anchor=east, xshift=-2pt] at (9.000,0.800) {$d_6$};
\end{tikzpicture} \\[6pt]
\end{tabular}
        \caption{Illustration how $N^{\Aone,\trop}(\overline{\cC}_1)^2$ over counts.
        Two of the tropical cubics through the point conditions are drawn: Row and column give the types of the two components $\cC_1$ (blue) and $\cC_2$ (red). Note that on the diagonal of the diagram we actually see twin trees, whereas off the diagonal the picture is symmetric hinting at an over count by a factor of 2.}
        \label{fig:twin_pair_grid}
    \end{figure}
\end{example}

%The twin tree count $\Nt^{\Aone,\trop}(\cC_1)$ will be defined in the next subsection.
%{\color{green} like this we have do not have to divide by $\sigma$ in the CH recursion!} \Felix{In the implementation the algorithm is set up to regress to the classical CH revisited when you plug in only $k$-points. In this sense my final word is: yes, there is a $\sigma$, see above.}

\begin{example}
    One of the easiest examples that occurs in practice is that with $\Delta^1=\Delta^2=\Delta_1$, $\alpha^1=\alpha^2=\emptyset$, $\beta^1=\beta^2=\emptyset$ and $\ubeta^1=\ubeta^2=(k)$.
    Assume you distribute two double points among the two curves that is you start with $\cP=(d_1,d_2)$. Then it could happen that one double point lands one of the curves and the other on the other curve, say $\cP^1=(d_1)$ and $\cP^2=(d_2)$ (or the other way round). Then $\cC_1$ and $\cC_2$ can not be potentially twin and we are in the first case. So
    \[N^{\Aone,\trop}(\cC_1\vert\cC_2)=N^{\Aone,\trop}(\overline{\cC}_1)\cdot N^{\Aone,\trop}(\overline{\cC}_2)=N^{\Aone,\trop}(\cC_1)\cdot N^{\Aone,\trop}(\cC_2)=\gw{1}\cdot \gw{1}=\gw{1}.\]
    The two double points could also be shared by both curves. Then $\cP^1=(\frac{1}{2}d_1,\frac{1}{2}d_2)=\cP^2$ and the two curves are potentially twin. Then 
    \begin{align*}N^{\Aone,\trop}(\boxed{\cC_1|\cC_2})=&\frac{1}{2}\gw{2,2d_1}\cdot\gw{2,2d_2}\cdot \big(N^{\Aone,\trop}(\overline{\cC}_1)^2-D\big)+\Nt^{\Aone,\trop}(\cC_1)\\
    =&\frac{1}{2}\gw{2,2d_1}\cdot\gw{2,2d_2}\cdot \big(\gw{1}^2-\gw{1}\big)+\gw{2d_1,2d_2}\\
    =&\gw{2d_1,2d_2}
    \end{align*}
\end{example}
%\begin{example}
%    {\color{green} maybe do the degree $3$ example because nothing really happens in degree $1$. Let's use the computer.}
%\end{example}

%Now let's get to more than two components.
%We define $N^{\Aone,\trop}(\cC_1|\ldots|\cC_\omega)$ recursively. Namely, we split up the curve packages in two disjoint subsets, such that curve packages which are potentially twin are in the same subset. This can always be achieved since a curve can be potentially twin with at most one other curve.

%Say we split them up into $\cC_1,\ldots,\cC_s$ and $\cC_{s+1},\ldots,\cC_\omega$. Then define
%\begin{align*}
%    N^{\Aone,\trop}(\cC_1|\ldots|\cC_{\omega})=\Big(\prod_{\substack{
%\frac{1}{2}d_i\in \cP^l \text{ for some } l\in\{1,\ldots,s\}\\
%\text{and } \frac{1}{2}d_i\in \cP^m \text{ for some } m\in\{s+1,\ldots,\omega\}
%}}
%\gw{2,2d_i}\Big)\cdot N^{\Aone,\trop}(\cC_1|\ldots|\cC_s)\cdot N^{\Aone,\trop}(\cC_{s+1}|\ldots|\cC_\omega)
%\end{align*}
%{\color{green} I think we need to be a bit more careful with the point conditions: say both $\cC_1$ and $\cC_2$ contain $d_i$ in there point conditions. Then $N^{\Aone,\trop}(\cC_1)$ and $N^{\Aone,\trop}(\cC_2)$ should replace $d_i$ by $1$ in their point conditions.}

\begin{example}
    Assume $\Delta^1=\Delta^2=\Delta^3=\Delta_1$, $\alpha^1=\alpha^2=\alpha^3=\emptyset$, $\beta^1=\beta^2=\beta^3=\emptyset$ and $\ubeta^1=\ubeta^2=\ubeta^3=(k)$. For the point conditions assume $\cP^1=\cP^2=(\frac{1}{2}d_1,\frac{1}{2}d_2)$ and $\cP^3=(d_3)$, that is we have three double points where the first two are shared by the first two lines. In particular, the first two lines can potentially be twin.
     We get
    \begin{align*}N^{\Aone,\trop}(\boxed{\cC_1|\cC_2}|\cC_3)=&N^{\Aone,\trop}(\cC_1|\cC_2)\cdot N^{\Aone,\trop}(\cC_3)\\
    =&\gw{2d_1,2d_2}\cdot \gw{1}=\gw{2d_1,2d_2}.
    \end{align*}
\end{example}

%\begin{remark}
%Assume you want to count reducible tropical curves $f\colon \Gamma=\Gamma_1\sqcup\ldots\sqcup\Gamma_\omega\rightarrow \mathbb{R}^2$ without any $\alpha$'s, $\beta$'s and $\ubeta$'s and with the multiplicity as in Definition \ref{def-A1mult-vertices} and with simple and double point conditions. Then this count agrees with what you get in the recursive definition above {\color{green} be more precise here}.
%\end{remark}

\subsection{Recursion formula for the count of pure twin trees}
\label{sec:CH_twin}
%%%%%%%%%%%%%%%%%%%%%%%%%%%%%%%%%%%%%%%%%%%%%%%%%%%%%%%%%%%%%%%%%%%%%%%%%%%%%%%%%%%%%%%
In this section we give a recursion formula for the count of curves which are all twin (i.e. unrooted). This is in fact a minor adaptation of the classical tropical Caporaso--Harris formula: an entirely twin tropical curve has the combinatorics of an ordinary tropical curve and multiplicities given by the twin edge multiplicity
\[ \mult(e, e') = ((m, d_1)^\Aone)^2\]
for edges and the multiplicity of a type~\allDoubleVertex{} vertex for every vertex. We substitute these multiplicities into the classical Caporaso--Harris formula.

\begin{lemma} \label{lem:all_d_equal}
    Let $\cT$ be a twin tree whose branches fit the curve data package $\cC = (\Delta, \alpha, \beta, \ubeta, \cP)$. Let $d_1, \ldots, d_t$ be all the $d_i$ showing up as a $\half{d_i}$ anywhere in $\alpha$, $\ubeta$, or $\cP$. Set 
    \[m_\circ = \begin{cases}
        L(\Delta) + R(\Delta) + I \ubeta - m_c & \text{if there is a $k$ in } \ubeta \\
        L(\Delta) + R(\Delta) + I \ubeta & \text{else.}
    \end{cases}\]
    Here, $L(\Delta)$ and $R(\Delta)$ are the lattice length of the left and right side of $\Delta$ and $m_c$ is the weight of the connector (which is detectable as the only $k$ in $\ubeta$, compare \cref{def:potentially_twin} if such an element is present at all).    
    The multiplicity of a twin tree $\mathcal{T}$, including the type \allDoubleVertex{} vertex multiplicities on the far left where the $\ubeta$-ends terminate can be expressed as 
    \begin{equation} \label{eq:twin_tree_mult}
        \mult^{\AA^1}(\mathcal{T})=\qinv{2^{t-1}}\cdot
        (m_{\C},d_1)^{\AA^1}\cdot \sum_{\substack{I\subset \{1,\dots,t\}\\ \vert I\vert\equiv m_{\circ}\mod 2}} \qinv{\prod_{i\in I} d_i} ,
    \end{equation}
    where $m_{\C}$ is the complex multiplicity of the underlying tropical curve. 
\end{lemma}

\begin{proof}
    This lemma is a direct consequence from the following relation in $\GW(k)$: let $j\in  \{1,\dots,t\}$, then 
    \[
    \qinv{d_j}\cdot 
    \sum_{\substack{I\subset \{1,\dots,t\}\\ \vert I\vert\equiv m_{\circ}\mod 2}} \qinv{\prod_{i\in I} d_i} =\sum_{\substack{I\subset \{1,\dots,t\}\\ \vert I\vert\equiv m_{\circ}+1\mod 2}} \qinv{\prod_{i\in I} d_i}.
    \]
    In particular, the left hand side is independent of $j$. 
    Thus, we can compute the multiplicity of $\mathcal{T}$ as if all elevators on the twin tree are marked by a double point defined over $d_1$. The product of the multiplicities of twin elevators satisfy the following relations in the Witt group:
    \begin{align*}
        \left(\gw{1}+\frac{m_{1}^2-1}{2}\big(\gw{1}+\gw{-d_{1}}\big)\right)\cdot \left(\gw{1}+\frac{m_{2}^2-1}{2}\big(\gw{1}+\gw{-d_{1}}\big)\right)&=\gw{1}+\frac{(m_{1}m_2)^2-1}{2}\big(\gw{1}+\gw{-d_{1}}\big),\\
        \left(\gw{1}+\frac{m_{1}^2-1}{2}\big(\gw{1}+\gw{-d_{1}}\big)\right)\cdot \frac{m_{2}^2}{2}\big(\gw{1}+\gw{-d_{1}}\big)&=\frac{(m_{1}m_2)^2}{2}\big(\gw{1}+\gw{-d_{1}}\big),\\
        \frac{m_{1}^2}{2}\big(\gw{1}+\gw{-d_{1}}\big)\cdot \frac{m_{2}^2}{2}\big(\gw{1}+\gw{-d_{1}}\big)&=\frac{(m_{1}m_2)^2}{2}\big(\gw{1}+\gw{-d_{1}}\big).
    \end{align*}
    Therefore, the product over all twin elevators of their multiplicity marked with $d_1$ yields
    \begin{align*}
        \prod_{(e, e') \text{ elevator of $\cT$}} \mult^{\AA^1}(e,e')&=
        \prod_{(e, e') \text{ elevator of $\cT$}} \left((m_e,d_1)^{\AA^1}\right)^2\\
        &=\prod_{(e, e') \text{ elevator of $\cT$}} (m_e^2,d_1)^{\AA^1}\\
        &= \Big(\prod_{(e, e') \text{ elevator of $\cT$}}m_e^2,d_1\Big)^{\AA^1}\\
        &= (m_{\C},d_1)^{\AA^1}.
    \end{align*}
\end{proof}

In light of this property, whenever we want to count pure twin trees (with the quadratic multiplicity) that pass through a configuration comprised entirely of double points, the first two factors of the twin tree multiplicity in \cref{eq:twin_tree_mult} can be seen as a global factor which depends on our data package but not on the combinatorics of the graphs under enumeration. With this idea in mind, we define 
\[
M(\cC)\coloneqq M^{(\alpha,\beta,\ubeta)}(\Delta)=\sum_{\cT}(m_{\C},d_1)^{\AA^1}
\]
as the sum, over all twin trees that satisfy the data package, of the product of the elevator multiplicities marked with $d_1$. It is important to note that in $M(\cC)$ we count ends in $\beta$ and $\ubeta$ only with their weight as multiplicity, while in $\Nt^{\Aone, \trop}(\cC)$ we want to count ends in $\ubeta$ with the square of their weight following the philosophy that a $d_i$ in $\ubeta$ marks a situation where no part of the twin elevator multiplicity was processed yet. Accounting for this, we have that the counts of purely twin curves satisfy the relation
\begin{equation}\label{eq-twintreecount}
    \Nt^{\Aone,\trop}(\cC)=\qinv{2^{t-1}}\cdot
        \prod_{e \in \ubeta} (m_e, d_1)^\Aone \cdot
        \sum_{\substack{I\subset \{1,\dots,t\}\\ \vert I\vert\equiv m_{\circ}\mod 2}} \qinv{\prod_{i\in I} d_i} \cdot  M(\cC),
\end{equation}
where $e$ runs over all the ends in $\ubeta$ (the connector and the $\half{d_i}$ in $\ubeta$) and $m_e$ is the weight of $e$.
Since the count $M(\cC)$ does no longer need to know about the $d_i$ living on the twin trees, it can be computed using a modified version of the $k$-rational recursion discussed in \cref{sec:classicalCHrevisited} where $\alpha, \beta, \ubeta$ are lists of numbers and the point conditions do not carry any additional information anymore.
Recall that the correct number of point conditions for a component of shape $(\Delta, \alpha, \beta, \ubeta)$ is the number $n = \#\Delta - 1 - I\alpha - \sum_m (m-1)(\beta_m + |\ubeta_m|)$.

\begin{theorem} \label{thm:twin_tree_recursion}
    The auxiliary count $M$ of elevator multiplicities of purely twin curves satisfy the following recursion formula
    \begin{align}\label{eq:CH_twin}
    \begin{split}
        M^{\alpha,\beta,\ubeta}(\Delta)&=\sum_{m : \beta_m > 0} (m, d_1)^\Aone\cdot M^{(\alpha+e_m,\beta-e_m, \ubeta)}(\Delta)
        \\
        & \quad + \sum_{m : \ubeta_m \neq \emptyset} (m, d_1)^\Aone \binom{\ubeta_m}{1} \cdot M^{(\alpha + e_m, \beta, \ubeta - e_m)}(\Delta) \\
        & \quad + \sum_{\substack{\omega, \delta \\ \Delta_1, \ldots, \Delta_\omega}} \sum_{\substack{\alpha^j, \beta^j \\ \ubeta^j, \ubeta^{j'}}} \frac{1}{\sigma} \binom{n-1}{n_1, \ldots, n_\omega} \cdot \binom{\ubeta}{\ubeta^1 - \ubeta^{1'}, \ldots, \ubeta^\omega - \ubeta^{\omega'}}   \\
          &\qquad \cdot \binom{\alpha}{\alpha^1,\ldots,\alpha^\omega} \cdot \prod_{j=1}^\omega \left( (I^{\ubeta^{j'}}, d_1)^\Aone \cdot M^{(\alpha^j,\beta^j, \ubeta^j)}(\Delta_j) \right).
    \end{split}
    \end{align}
    Here, we denote the correct number of point conditions for a component of shape $(\Delta_j, \alpha^j, \beta^j, \ubeta^j)$ by $n_j$ and $n$ is the corresponding number of the original curve data package $(\Delta, \alpha, \beta, \ubeta)$.
\end{theorem}

\begin{proof} 
    We run the conventional Caporaso-Harris recursion as in \cref{sec:classicalCHrevisited}, replacing the elevator multiplicities with the twin elevator multiplicities, which is enough to yield the needed multiplicity since the subjacent tropical curves are horizontally stretched. Throughout $d_1$ is placeholder variable -- by \cref{lem:all_d_equal} it does not matter which $d_i$ we use.
\end{proof}

Finally, we invoke the same recursive approach one more time to compute the quantity $D$ by which we originally over counted.
\begin{theorem} \label{thm:all_double_recursion}
    The auxiliary count $D$ which erroneously counts twin trees as if they were all double instead of twin satisfy the following recursion formula
    \begin{align}
    \begin{split}
        D^{\alpha,\beta,\ubeta}(\Delta)&=\sum_{m : \beta_m > 0} (m^\Aone)^2 \cdot D^{(\alpha+e_m,\beta-e_m, \ubeta)}(\Delta)
        \\
        & \quad + \sum_{m : \ubeta_m \neq \emptyset} (m^\Aone)^2 \binom{\ubeta_m}{1} \cdot D^{(\alpha + e_m, \beta, \ubeta - e_m)}(\Delta) \\
        & \quad + \sum_{\substack{\omega, \delta \\ \Delta_1, \ldots, \Delta_\omega}} \sum_{\substack{\alpha^j, \beta^j \\ \ubeta^j, \ubeta^{j'}}} \frac{1}{\sigma} \binom{n-1}{n_1, \ldots, n_\omega} \cdot \binom{\ubeta}{\ubeta^1 - \ubeta^{1'}, \ldots, \ubeta^\omega - \ubeta^{\omega'}}   \\
          &\qquad \cdot \binom{\alpha}{\alpha^1,\ldots,\alpha^\omega} \cdot \prod_{j=1}^\omega \left( \big((I^{\ubeta^{j'}})^\Aone\big)^2 \cdot D^{(\alpha^j,\beta^j, \ubeta^j)}(\Delta_j) \right)
    \end{split}
    \end{align}
    with $n$ and $n_j$ as in \cref{thm:twin_tree_recursion}.
\end{theorem}

%%%%%%%%%%%%%%%%%%%%%%%%%%%%%%%%%%%%%%%%%
\appendix
%%%%%%%%%%%%%%%%%%%%%%%%%%%%%%%%%
%\section{Counting plane quartic curves with the revisited classical Caporaso--Harris formula}
%\label{sec:example_revisited_CH}

%\input{Classical_CH_revisited}

\section{Counting plane quartic curves with the quadratically enriched recursion}
\label{sec:example_enriched_CH}

We compute $N^{\Aone,\trop}(\Delta_4,\emptyset,4,\emptyset,\cP)$ for $\cP=(k,d_1,d_2,d_3,d_4,d_5)$.
By convention, a curve data package with a single $\beta$-end, of weight $m$, is replaced by the same package with this end as $k\in\ubeta_m$; this does not change $N^{\Aone,\trop}$.
The recursion then reaches the curve data packages $\cC_1,\dots,\cC_{30}$. In a curve data package we write $k^{(m)}$ to mean a symbol $k$ placed in weight $m$ and similarly $d^{(m)}$.
Where it has a unique summand at every step until it terminates, it describes a single tropical curve: we draw it in one picture, and its count is its multiplicity.
Each summand is labelled by its case (\cref{tab:cases}) and given as the product of its factors different from $\gw{1}$ and the counts of the new components.
Cuts that differ only in the distribution of the points share one sketch, and the table lists the points $\cP^A,\cP^B,\dots$ of its components $A,B,\dots$.
Twin components are orange; their count $N^{\Aone,\trop}(\boxed{\cC_j|\cC_j})$ is given by \cref{eq:twin_count}.
Values are written in the trace forms $\tau_i=\Tr_{k(\sqrt{d_i})/k}\gw{1}=\gw{2,2d_i}$: $\tau^{(l)}_B$ is the $l$-th elementary symmetric polynomial in the $\tau_i$, $i\in B$, and $\tau^{(l)}_s=\tau^{(l)}_{\{1,\dots,s\}}$.
The result $N^{\Aone,\trop}(\cC_1)$ agrees with \cite{JPMPR25}, where $\tau_i$ is denoted $\beta_i$.

% Generated by `python3 -m caporaso_harris paperfigs` (appendix_walk). Do not edit by hand.
\raggedbottom
\newlength{\walkeq}\newlength{\walkop}
\binoppenalty=10000 \relpenalty=10000 \exhyphenpenalty=1000
\providecommand{\walktimes}{\discretionary{}{\hbox{$\cdot$}}{}}
\providecommand{\walkcell}{0.235\linewidth}
\providecommand{\walkgroup}{0.2\linewidth}
\providecommand{\walkN}[1]{N^{\Aone,\trop}(\cC_{#1})}
\providecommand{\walksep}{\par\medskip\noindent{\color{black!35}\rule{\linewidth}{0.4pt}}\par\smallskip}
\providecommand{\walkstate}[4]{\par\smallskip\noindent$\cC_{#1}=#2$\par\noindent #4\par\noindent
  \settowidth{\walkeq}{$\walkN{#1}={}$}\settowidth{\walkop}{$\mathord{+}\mskip\medmuskip$}%
  \hangindent=\dimexpr\walkeq-\walkop\relax\hangafter=1 $\walkN{#1}=#3$\par\medskip}
\providecommand{\walkdegree}[1]{\par\vskip 0pt plus 6cm\penalty-200\vskip 0pt plus -6cm
  \subsection{Curve data packages of degree $#1$}\mbox{}\par\nobreak}

\walkdegree{4}

\walkstate{1}{\big(\Delta_{4},\emptyset,4,\emptyset,(k,d_{1},d_{2},d_{3},d_{4},d_{5})\big)}{190h \penalty300 + \tau_{5}^{(3)} \penalty300 + 2\tau_{5}^{(2)} \penalty300 + 8\tau_{5}^{(1)}}{1 summand (1~time case~\case{S1})}
\noindent
\begin{minipage}[t]{\walkcell}\centering \textsf{(1) S1}\par\smallskip
\makebox[\linewidth][c]{\begin{tikzpicture}[walkfig]
\draw[draw=red!80!black, line width=0.60pt] (0.000,0.000) -- (1.500,0.000);
\node[inner sep=1pt, anchor=east, text=fixb, font=\tiny] at (0.000,0.000) {$\beta$};
\draw[draw=fixb, line width=0.60pt] (0.000,-0.360) -- (1.500,-0.360);
\node[inner sep=1pt, anchor=east, text=fixb, font=\tiny] at (0.000,-0.360) {$\beta$};
\draw[draw=fixb, line width=0.60pt] (0.000,-0.720) -- (1.500,-0.720);
\node[inner sep=1pt, anchor=east, text=fixb, font=\tiny] at (0.000,-0.720) {$\beta$};
\draw[draw=fixb, line width=0.60pt] (0.000,-1.080) -- (1.500,-1.080);
\node[inner sep=1pt, anchor=east, text=fixb, font=\tiny] at (0.000,-1.080) {$\beta$};
\node[body, minimum width=0.62cm, minimum height=1.44cm] at (1.760,-0.540) {$\cC_{2}$};
\node[mpoint] at (1.000,0.000) {};
\end{tikzpicture}}
\par\smallskip{\centering\footnotesize $\walkN{2}$\par}\end{minipage}\hfill\hfill\hfill

\walksep
\walkstate{2}{\big(\Delta_{4},(k),3,\emptyset,(d_{1},d_{2},d_{3},d_{4},d_{5})\big)}{\walkN{1}}{2 summands (1~time case~\case{D1a}, 1~time case~\case{D3L})}
\noindent
\begin{minipage}[t]{\walkcell}\centering \textsf{(1) D1a}\par\smallskip
\makebox[\linewidth][c]{\begin{tikzpicture}[walkfig]
\draw[draw=black!75, line width=0.60pt] (0.000,0.000) -- (1.500,0.000);
\draw[black!75, line width=0.50pt] (0.030,0.065) -- (0.110,0.000) -- (0.030,-0.065);
\draw[draw=fixb, line width=0.60pt] (0.000,-1.080) -- (1.500,-1.080);
\node[inner sep=1pt, anchor=east, text=fixb, font=\tiny] at (0.000,-1.080) {$\beta$};
\draw[draw=red!80!black, line width=0.60pt] (0.000,-0.315) -- (1.000,-0.315);
\draw[draw=red!80!black, line width=0.60pt] (0.000,-0.405) -- (1.000,-0.405);
\draw[draw=red!80!black, line width=0.60pt] (1.000,-0.315) -- (1.500,-0.315);
\draw[draw=red!80!black, line width=0.60pt] (1.000,-0.405) -- (1.180,-0.720);
\draw[draw=red!80!black, line width=0.60pt] (1.180,-0.720) -- (1.500,-0.720);
\node[inner sep=1pt, anchor=east, text=red!80!black, font=\tiny] at (0.000,-0.360) {$\beta,\beta$};
\node[body, minimum width=0.62cm, minimum height=1.44cm] at (1.760,-0.540) {$\cC_{3}$};
\node[mpoint, inner sep=2.3pt] at (1.000,-0.360) {};
\node[inner sep=1pt, anchor=east, text=red!80!black, font=\fontsize{4.5}{4.5}\selectfont] at (0.920,-0.230) {$d_{1}$};
\end{tikzpicture}}
\par\smallskip{\centering\footnotesize $\walkN{3}$\par}\end{minipage}\hfill\begin{minipage}[t]{\walkcell}\centering \textsf{(2) D3L}\par\smallskip
\makebox[\linewidth][c]{\begin{tikzpicture}[walkfig]
\draw[floorline] (1.150,-1.880) -- (1.150,0.220);
\draw[draw=cut, line width=0.80pt] (1.150,-1.880) -- (1.150,-2.040);
\draw[draw=cut, line width=0.80pt] (1.150,0.220) -- (1.310,0.380);
\draw[draw=black!75, line width=0.60pt] (0.000,0.000) -- (1.150,0.000);
\draw[black!75, line width=0.50pt] (0.030,0.065) -- (0.110,0.000) -- (0.030,-0.065);
\draw[draw=red!80!black, line width=0.60pt] (0.000,-0.360) -- (1.150,-0.360);
\node[inner sep=1pt, anchor=east, text=red!80!black, font=\tiny] at (0.000,-0.360) {$\beta$};
\draw[draw=white, line width=2.60pt] (1.050,-0.940) -- (1.250,-0.940);
\draw[draw=fixb, line width=0.60pt] (0.000,-0.940) -- (2.450,-0.940);
\node[inner sep=1pt, anchor=east, text=fixb, font=\tiny] at (0.000,-0.940) {$\beta$};
\draw[draw=white, line width=2.60pt] (1.050,-1.300) -- (1.250,-1.300);
\draw[draw=fixb, line width=0.60pt] (0.000,-1.300) -- (2.450,-1.300);
\node[inner sep=1pt, anchor=east, text=fixb, font=\tiny] at (0.000,-1.300) {$\beta$};
\draw[draw=fixu, line width=0.60pt, densely dashed] (1.150,-1.660) -- (2.450,-1.660);
\node[bubble, minimum width=0.78cm, minimum height=1.08cm] at (2.570,-1.300) {$\cC_{9}$};
\fill[black] (3.130,-1.300) circle (0.075);
\node[inner sep=1pt, anchor=north, text=black, font=\fontsize{4}{4}\selectfont] at (3.130,-1.370) {$d_{2}$};
\fill[black] (3.430,-1.300) circle (0.075);
\node[inner sep=1pt, anchor=north, text=black, font=\fontsize{4}{4}\selectfont] at (3.430,-1.370) {$d_{3}$};
\fill[black] (3.730,-1.300) circle (0.075);
\node[inner sep=1pt, anchor=north, text=black, font=\fontsize{4}{4}\selectfont] at (3.730,-1.370) {$d_{4}$};
\fill[black] (4.030,-1.300) circle (0.075);
\node[inner sep=1pt, anchor=north, text=black, font=\fontsize{4}{4}\selectfont] at (4.030,-1.370) {$d_{5}$};
\node[mpoint, inner sep=2.3pt] at (1.150,-0.360) {};
\node[inner sep=1pt, anchor=east, text=red!80!black, font=\fontsize{4.5}{4.5}\selectfont] at (1.070,-0.230) {$d_{1}$};
\end{tikzpicture}}
\par\smallskip{\centering\footnotesize $\walkN{9}$\par}\end{minipage}\hfill\hfill

\walksep
\walkstate{3}{\big(\Delta_{4},(k,d_{1}),0,(k),(d_{2},d_{3},d_{4},d_{5})\big)}{184h \penalty300 + \tau_{3}\tau_{4}\tau_{5} \penalty300 + \tau_{1}\tau_{\{3,4,5\}}^{(2)} \penalty300 + \tau_{1}\tau_{2}\tau_{\{3,4,5\}}^{(1)} \penalty300 + \tau_{2}\tau_{\{3,4,5\}}^{(2)} \penalty300 + 2\tau_{\{3,4,5\}}^{(2)} \penalty300 + 2\tau_{1}\tau_{2} \penalty300 + 2\tau_{1}\tau_{\{3,4,5\}}^{(1)} \penalty300 + \tau_{2}\tau_{\{3,4,5\}}^{(1)} \penalty300 + 8\tau_{1} \penalty300 + 5\tau_{2} \penalty300 + 7\tau_{\{3,4,5\}}^{(1)}}{49 summands (9~times case~\case{D2}, 28~times case~\case{D3L}, 12~times case~\case{D3R})}
\noindent
\noindent\begin{minipage}[t]{\walkgroup}\centering \textsf{(1–6) D2}\par\smallskip
\makebox[\linewidth][c]{
}\end{minipage}\hfill
\begin{minipage}[t]{\dimexpr\linewidth-\walkgroup-0.5em}\vspace{0pt}{\footnotesize\setlength{\tabcolsep}{6pt}%
\begin{tabularx}{\linewidth}[t]{@{}rll>{\raggedright\arraybackslash}X@{}}
\toprule
&$\cP^{A}$&$\cP^{B}$& \\
\midrule
1 & $(d_{3})\to \cC_{26}$ & $(d_{4},d_{5})\to \cC_{11}$ & $\tau_{2}\,\walktimes \walkN{11}\,\walktimes \walkN{26} \allowbreak = \tau_{2}$\\
2 & $(d_{4})\to \cC_{28}$ & $(d_{3},d_{5})\to \cC_{12}$ & $\tau_{2}\,\walktimes \walkN{12}\,\walktimes \walkN{28} \allowbreak = \tau_{2}$\\
3 & $(d_{5})\to \cC_{27}$ & $(d_{3},d_{4})\to \cC_{13}$ & $\tau_{2}\,\walktimes \walkN{13}\,\walktimes \walkN{27} \allowbreak = \tau_{2}$\\
4 & $(\half{d_{4}},\half{d_{5}})\to \cC_{29}$ & $(d_{3},\half{d_{4}},\half{d_{5}})\to \cC_{14}$ & $\tau_{2}\,\walktimes \tau_{4}\,\walktimes \tau_{5}\,\walktimes \walkN{14}\,\walktimes \walkN{29} \allowbreak = \tau_{2}\tau_{4}\tau_{5}$\\
5 & $(\half{d_{3}},\half{d_{5}})\to \cC_{29}$ & $(\half{d_{3}},d_{4},\half{d_{5}})\to \cC_{15}$ & $\tau_{2}\,\walktimes \tau_{3}\,\walktimes \tau_{5}\,\walktimes \walkN{15}\,\walktimes \walkN{29} \allowbreak = \tau_{2}\tau_{3}\tau_{5}$\\
6 & $(\half{d_{3}},\half{d_{4}})\to \cC_{29}$ & $(\half{d_{3}},\half{d_{4}},d_{5})\to \cC_{16}$ & $\tau_{2}\,\walktimes \tau_{3}\,\walktimes \tau_{4}\,\walktimes \walkN{16}\,\walktimes \walkN{29} \allowbreak = \tau_{2}\tau_{3}\tau_{4}$\\
\midrule
& \multicolumn{2}{r}{sum of the 6 summands} & $\tau_{2}\tau_{\{3,4,5\}}^{(2)} \penalty300 + 3\tau_{2}$\\
\bottomrule
\end{tabularx}%
}
\par\smallskip{\centering\footnotesize $\langle 1\rangle$\par}\end{minipage}\hfill

\walksep
\walkstate{7}{\big(\Delta_{3},\emptyset,0,(k^{(3)}),(d_{3},d_{4},d_{5})\big)}{-3h \penalty300 + \langle -3\rangle\tau_{3}\tau_{\{4,5\}}^{(1)} \penalty300 + \langle 3\rangle\tau_{3} \penalty300 + (4\langle 1\rangle + \langle -3\rangle)\tau_{\{4,5\}}^{(1)} \penalty300 - 4\langle 1\rangle \penalty300 + \langle 3\rangle}{3 summands (3~times case~\case{D3L})}
\noindent
\noindent\begin{minipage}[t]{\walkgroup}\centering \textsf{(1–2) D3L}\par\smallskip
\makebox[\linewidth][c]{
}\end{minipage}\hfill
\begin{minipage}[t]{\dimexpr\linewidth-\walkgroup-0.5em}\vspace{0pt}{\footnotesize\setlength{\tabcolsep}{6pt}%
\begin{tabularx}{\linewidth}[t]{@{}rll>{\raggedright\arraybackslash}X@{}}
\toprule
&$\cP^{A}$&$\cP^{B}$& \\
\midrule
1 & $(d_{4})\to \cC_{28}$ & $(d_{5})\to \cC_{27}$ & $\gamma(3, d_{3})\,\walktimes \walkN{27}\,\walktimes \walkN{28} \allowbreak = -2h \penalty300 + \langle -3\rangle\tau_{3} \penalty300 + 4\langle 1\rangle \penalty300 + \langle -3\rangle$\\
2 & \textcolor{dbl}{$(\half{d_{4}},\half{d_{5}})\to \cC_{29}$} & \textcolor{dbl}{$(\half{d_{4}},\half{d_{5}})\to \cC_{29}$} & $\gamma(3, d_{3})\,\walktimes N^{\Aone,\trop}(\boxed{\cC_{29}|\cC_{29}}) \allowbreak = -10h \penalty300 + \langle -3\rangle\tau_{3}\tau_{\{4,5\}}^{(1)} \penalty300 + (\langle 3\rangle + \langle 3\rangle)\tau_{3} \penalty300 + (4\langle 1\rangle + \langle -3\rangle)\tau_{\{4,5\}}^{(1)} \penalty300 - 8\langle 1\rangle \penalty300 + \langle 3\rangle \penalty300 + \langle 3\rangle$\\
\midrule
& \multicolumn{2}{r}{sum of the 2 summands} & $-9h \penalty300 + \langle -3\rangle\tau_{3}\tau_{\{4,5\}}^{(1)} \penalty300 + \langle 3\rangle\tau_{3} \penalty300 + (4\langle 1\rangle + \langle -3\rangle)\tau_{\{4,5\}}^{(1)} \penalty300 - 4\langle 1\rangle \penalty300 + \langle 3\rangle$\\
\bottomrule
\end{tabularx}}\end{minipage}\hfill
\begin{minipage}[t]{\dimexpr\linewidth-\walkgroup-0.5em}\vspace{0pt}{\footnotesize\setlength{\tabcolsep}{6pt}%
\begin{tabularx}{\linewidth}[t]{@{}rll>{\raggedright\arraybackslash}X@{}}
\toprule
&$\cP^{A}$&$\cP^{B}$& \\
\midrule
2 & $(d_{4})\to \cC_{28}$ & $(d_{5})\to \cC_{27}$ & $\walkN{27}\,\walktimes \walkN{28} \allowbreak = \langle 1\rangle$\\
3 & \textcolor{dbl}{$(\half{d_{4}},\half{d_{5}})\to \cC_{29}$} & \textcolor{dbl}{$(\half{d_{4}},\half{d_{5}})\to \cC_{29}$} & $N^{\Aone,\trop}(\boxed{\cC_{29}|\cC_{29}}) \allowbreak = \tau_{\{4,5\}}^{(1)} \penalty300 - 2\langle 1\rangle$\\
\midrule
& \multicolumn{2}{r}{sum of the 2 summands} & $\tau_{\{4,5\}}^{(1)} \penalty300 - \langle 1\rangle$\\
\bottomrule
\end{tabularx}}\end{minipage}\hfill
\begin{minipage}[t]{\dimexpr\linewidth-\walkgroup-0.5em}\vspace{0pt}{\footnotesize\setlength{\tabcolsep}{6pt}%
\begin{tabularx}{\linewidth}[t]{@{}rll>{\raggedright\arraybackslash}X@{}}
\toprule
&$\cP^{A}$&$\cP^{B}$& \\
\midrule
2 & $(d_{4})\to \cC_{28}$ & $(d_{5})\to \cC_{27}$ & $\walkN{27}\,\walktimes \walkN{28} \allowbreak = \langle 1\rangle$\\
3 & \textcolor{dbl}{$(\half{d_{4}},\half{d_{5}})\to \cC_{29}$} & \textcolor{dbl}{$(\half{d_{4}},\half{d_{5}})\to \cC_{29}$} & $N^{\Aone,\trop}(\boxed{\cC_{29}|\cC_{29}}) \allowbreak = \tau_{\{4,5\}}^{(1)} \penalty300 - 2\langle 1\rangle$\\
\midrule
& \multicolumn{2}{r}{sum of the 2 summands} & $\tau_{\{4,5\}}^{(1)} \penalty300 - \langle 1\rangle$\\
\bottomrule
\end{tabularx}%
}\par\end{minipage}\hfill\hfill\hfill

\section{Computational results}
\label{sec:computations}

Here we list the results of running our implementation of the quadratically enriched Caporaso--Harris recursion, thereby extending the results in \cite[Section~11]{JPMPR25}.
Our results are listed in \cref{tab:computations1,tab:computations2} following the notation of \cref{sec:example_enriched_CH}. Degrees are written as in \cite[Tables~4--8]{JPMPR25}. For each degree we only list the invariant involving the largest number of double points which we were able to compute on a laptop in under 10 hours. All computations are checked against the following compatibility conditions:
\begin{itemize}
	\item Each computed value is symmetric in $d_1,\dots,d_s$
	\item its rank is the classical count of \cref{eq:modified_classical_CH}; 
	\item setting $d_s=1$ gives the value for $(r+2,s-1)$ which was computed but is not listed in the tables below; 
	\item different orders of $\cP$ and isomorphic polygons give the same value.
\end{itemize}
In small degree, the values agree with the results in \cite[Tables~4--8]{JPMPR25}, which were obtained manually (except that $\mathrm{Bl}_2\PP^2$, $(4,1,1)$, has $190h$ instead of the misprinted $160h$). The signatures $c_0$ for $k=\RR$, $d_i<0$ agree with the Welschinger invariants of \cite{IKS04,ABM08}. We found all coefficients to be consistent with the Welschinger--Witt formula of \cite{BrugalleRauWickelgren}, thereby independently verifying their results.

% Tables generated by output/appendix_results_draft/make_table.py (code repository)
\begin{table}[!htbp]
\footnotesize\setlength{\tabcolsep}{3.5pt}
\begin{tabular}{@{}l r c r l@{}}
\toprule
$\Delta$ & $n(\Delta)$ & $(r,s)$ & $c_h$ & $(c_s,\dots,c_1,c_0)$ \\
\midrule
\multicolumn{5}{@{}l}{$\PP^2$, $\Delta = d$} \\[1pt]
$3$ & 8 & $(0,4)$ & $2$ & $(0, 0, 0, 1, 0)$ \\
$4$ & 11 & $(1,5)$ & $190$ & $(0, 0, 1, 2, 8, 0)$ \\
$5$ & 14 & $(0,7)$ & $34\,520$ & $(0, 1, 4, 12, 16, 46, 0, 64)$ \\
$6$ & 17 & $(1,8)$ & $11\,733\,768$ & $(46, 132, 288, 480, 728, 848, 1\,088, 256, 1\,024)$ \\
$7$ & 20 & $(0,10)$ & $6\,912\,038\,336$ & $(3\,336, 6\,238, 9\,832, 13\,491, 16\,240, 18\,088, 16\,512, 16\,978, 4\,096, 13\,056, -14\,336)$ \\
$8$ & 23 & $(7,8)$ & $6\,582\,907\,769\,696$ & $(45\,182\,080, 53\,604\,280, 58\,216\,480, 58\,190\,560, 53\,675\,008,$ \\
&&&& $\phantom{(}45\,586\,048, 35\,198\,464, 23\,890\,432, 13\,643\,776)$ \\
\midrule
\multicolumn{5}{@{}l}{$\PP^1\times\PP^1$, $\Delta=(a_1,a_2)$} \\[1pt]
$(2,2)$ & 7 & $(1,3)$ & $2$ & $(0, 0, 1, 2)$ \\
$(2,3)$ & 9 & $(1,4)$ & $24$ & $(0, 0, 1, 2, 8)$ \\
$(2,4)$ & 11 & $(1,5)$ & $192$ & $(0, 0, 1, 2, 8, 16)$ \\
$(3,3)$ & 11 & $(1,5)$ & $1\,212$ & $(0, 1, 4, 12, 16, 46)$ \\
$(2,5)$ & 13 & $(1,6)$ & $1\,280$ & $(0, 0, 1, 2, 8, 16, 48)$ \\
$(3,4)$ & 13 & $(1,6)$ & $34\,560$ & $(1, 6, 20, 40, 78, 92, 224)$ \\
$(2,6)$ & 15 & $(1,7)$ & $7\,680$ & $(0, 0, 1, 2, 8, 16, 48, 96)$ \\
$(3,5)$ & 15 & $(1,7)$ & $747\,420$ & $(8, 32, 80, 158, 248, 408, 448, 991)$ \\
$(4,4)$ & 15 & $(1,7)$ & $2\,844\,720$ & $(46, 132, 288, 480, 728, 848, 1\,088, 1\,536)$ \\
$(2,7)$ & 17 & $(1,8)$ & $43\,008$ & $(0, 0, 1, 2, 8, 16, 48, 96, 256)$ \\
$(4,5)$ & 17 & $(1,8)$ & $159\,846\,528$ & $(912, 1\,920, 3\,328, 4\,864, 6\,376, 7\,248, 8\,128, 7\,552, 13\,056)$ \\
$(3,7)$ & 19 & $(1,9)$ & $224\,110\,152$ & $(240, 606, 1\,200, 2\,032, 3\,072, 4\,415, 5\,756, 8\,076, 8\,224, 16\,300)$ \\
$(4,6)$ & 19 & $(3,8)$ & $7\,125\,692\,928$ & $(48\,640, 79\,024, 112\,320, 142\,848, 165\,504, 177\,920, 180\,224, 174\,080, 190\,464)$ \\
\midrule
\multicolumn{5}{@{}l}{$\mathrm{Bl}_1\PP^2$, $\Delta=(d,a_1)$} \\[1pt]
$(3,1)$ & 7 & $(1,3)$ & $2$ & $(0, 0, 1, 2)$ \\
$(4,2)$ & 9 & $(1,4)$ & $24$ & $(0, 0, 1, 2, 8)$ \\
$(4,1)$ & 10 & $(0,5)$ & $190$ & $(0, 0, 1, 2, 8, 0)$ \\
$(5,3)$ & 11 & $(1,5)$ & $192$ & $(0, 0, 1, 2, 8, 16)$ \\
$(5,2)$ & 12 & $(0,6)$ & $6\,774$ & $(0, 1, 4, 12, 16, 46, 0)$ \\
$(5,1)$ & 13 & $(1,6)$ & $34\,520$ & $(1, 6, 20, 40, 78, 92, 64)$ \\
$(6,4)$ & 13 & $(1,6)$ & $1\,280$ & $(0, 0, 1, 2, 8, 16, 48)$ \\
$(7,3)$ & 17 & $(1,8)$ & $159\,842\,048$ & $(912, 1\,920, 3\,328, 4\,864, 6\,376, 7\,248, 8\,128, 7\,552, 4\,096)$ \\
$(7,2)$ & 18 & $(0,9)$ & $1\,904\,939\,688$ & $(3\,336, 6\,238, 9\,832, 13\,491, 16\,240, 18\,088, 16\,512, 16\,978, 4\,096, 13\,056)$ \\
\bottomrule
\end{tabular}
\caption{$N^{\Aone}_\Delta(\cP) = c_h\,\h + \sum_{l=1}^{s} c_l\,\tau_s^{(l)} + c_0\gw{1}$ for $\cP = k^r\times k(\sqrt{d_1})\times\dots\times k(\sqrt{d_s})$, $r + 2s = n(\Delta)$, with the largest number $s$ of double points computed: $\PP^2$, $\PP^1\times\PP^1$ and $\mathrm{Bl}_1\PP^2$.}\label{tab:computations1}
\end{table}
\begin{table}[!htbp]
\footnotesize\setlength{\tabcolsep}{3.5pt}
\begin{tabular}{@{}l r c r l@{}}
\toprule
$\Delta$ & $n(\Delta)$ & $(r,s)$ & $c_h$ & $(c_s,\dots,c_1,c_0)$ \\
\midrule
\multicolumn{5}{@{}l}{$\mathrm{Bl}_2\PP^2$, $\Delta=(d,a_1,a_2)$} \\[1pt]
$(4,2,2)$ & 7 & $(1,3)$ & $2$ & $(0, 0, 1, 2)$ \\
$(4,2,1)$ & 8 & $(0,4)$ & $24$ & $(0, 0, 1, 2, 8)$ \\
$(4,1,1)$ & 9 & $(1,4)$ & $190$ & $(0, 1, 4, 12, 16)$ \\
$(5,2,2)$ & 10 & $(0,5)$ & $1\,212$ & $(0, 1, 4, 12, 16, 46)$ \\
$(5,3,1)$ & 10 & $(0,5)$ & $192$ & $(0, 0, 1, 2, 8, 16)$ \\
$(5,2,1)$ & 11 & $(1,5)$ & $6\,774$ & $(1, 6, 20, 40, 78, 92)$ \\
$(6,3,3)$ & 11 & $(1,5)$ & $1\,212$ & $(0, 1, 4, 12, 16, 46)$ \\
$(5,1,1)$ & 12 & $(0,6)$ & $34\,520$ & $(1, 6, 20, 40, 78, 92, 64)$ \\
$(6,3,2)$ & 12 & $(0,6)$ & $34\,560$ & $(1, 6, 20, 40, 78, 92, 224)$ \\
$(6,2,2)$ & 13 & $(1,6)$ & $664\,560$ & $(46, 132, 288, 480, 728, 848, 1\,088)$ \\
$(6,3,1)$ & 13 & $(1,6)$ & $164\,906$ & $(8, 32, 80, 158, 248, 408, 448)$ \\
$(7,3,2)$ & 15 & $(1,7)$ & $41\,162\,496$ & $(912, 1\,920, 3\,328, 4\,864, 6\,376, 7\,248, 8\,128, 7\,552)$ \\
$(7,2,2)$ & 16 & $(0,8)$ & $515\,349\,192$ & $(3\,336, 6\,238, 9\,832, 13\,491, 16\,240, 18\,088, 16\,512, 16\,978, 4\,096)$ \\
\midrule
\multicolumn{5}{@{}l}{$\mathrm{Bl}_3\PP^2$, $\Delta=(d,a_1,a_2,a_3)$} \\[1pt]
$(3,1,1,1)$ & 5 & $(1,2)$ & $2$ & $(0, 1, 4)$ \\
$(4,2,1,1)$ & 7 & $(1,3)$ & $24$ & $(0, 1, 4, 12)$ \\
$(4,1,1,1)$ & 8 & $(0,4)$ & $190$ & $(0, 1, 4, 12, 16)$ \\
$(5,2,2,2)$ & 8 & $(0,4)$ & $190$ & $(0, 1, 4, 12, 16)$ \\
$(6,3,3,3)$ & 8 & $(0,4)$ & $2$ & $(0, 0, 0, 1, 0)$ \\
$(5,2,2,1)$ & 9 & $(1,4)$ & $1\,212$ & $(1, 6, 20, 40, 78)$ \\
$(6,3,3,2)$ & 9 & $(1,4)$ & $190$ & $(0, 1, 4, 12, 16)$ \\
$(5,2,1,1)$ & 10 & $(0,5)$ & $6\,774$ & $(1, 6, 20, 40, 78, 92)$ \\
$(6,3,2,2)$ & 10 & $(0,5)$ & $6\,774$ & $(1, 6, 20, 40, 78, 92)$ \\
$(6,3,3,1)$ & 10 & $(0,5)$ & $1\,212$ & $(0, 1, 4, 12, 16, 46)$ \\
$(5,1,1,1)$ & 11 & $(1,5)$ & $34\,520$ & $(8, 32, 80, 158, 248, 248)$ \\
$(6,2,2,2)$ & 11 & $(1,5)$ & $148\,620$ & $(46, 132, 288, 480, 728, 848)$ \\
$(6,3,2,1)$ & 11 & $(1,5)$ & $34\,560$ & $(8, 32, 80, 158, 248, 408)$ \\
$(6,2,2,1)$ & 12 & $(0,6)$ & $664\,560$ & $(46, 132, 288, 480, 728, 848, 1\,088)$ \\
$(6,2,1,1)$ & 13 & $(1,6)$ & $2\,844\,240$ & $(224, 552, 1\,056, 1\,688, 2\,304, 2\,784, 2\,432)$ \\
$(6,1,1,1)$ & 14 & $(0,7)$ & $11\,733\,768$ & $(224, 552, 1\,056, 1\,688, 2\,304, 2\,784, 2\,432, 1\,536)$ \\
$(7,2,2,2)$ & 14 & $(0,7)$ & $136\,575\,556$ & $(3\,336, 6\,238, 9\,832, 13\,491, 16\,240, 18\,088, 16\,512, 16\,978)$ \\
$(8,4,3,2)$ & 14 & $(0,7)$ & $41\,162\,496$ & $(912, 1\,920, 3\,328, 4\,864, 6\,376, 7\,248, 8\,128, 7\,552)$ \\
$(8,3,3,2)$ & 15 & $(1,7)$ & $1\,611\,832\,464$ & $(41\,792, 66\,349, 92\,100, 113\,852, 126\,832, 129\,842, 120\,456, 113\,192)$ \\
$(8,4,2,2)$ & 15 & $(1,7)$ & $526\,458\,624$ & $(13\,024, 22\,592, 33\,840, 44\,640, 53\,568, 58\,368, 61\,184, 57\,856)$ \\
$(9,4,4,3)$ & 15 & $(1,7)$ & $515\,349\,192$ & $(12\,910, 22\,308, 33\,155, 43\,222, 50\,568, 52\,688, 50\,002, 38\,052)$ \\
$(8,4,2,1)$ & 16 & $(0,8)$ & $1\,953\,993\,216$ & $(13\,024, 22\,592, 33\,840, 44\,640, 53\,568, 58\,368, 61\,184, 57\,856, 58\,368)$ \\
$(7,1,1,1)$ & 17 & $(1,8)$ & $6\,912\,038\,336$ & $(48\,128, 77\,771, 109\,532, 137\,012, 153\,824, 155\,378, 138\,056, 97\,352, 54\,272)$ \\
\bottomrule
\end{tabular}
\caption{$N^{\Aone}_\Delta(\cP) = c_h\,\h + \sum_{l=1}^{s} c_l\,\tau_s^{(l)} + c_0\gw{1}$ for $\cP = k^r\times k(\sqrt{d_1})\times\dots\times k(\sqrt{d_s})$, $r + 2s = n(\Delta)$, with the largest number $s$ of double points computed: $\mathrm{Bl}_2\PP^2$ and $\mathrm{Bl}_3\PP^2$.}\label{tab:computations2}
\end{table}

\clearpage

\bibliographystyle{alpha} 
\bibliography{bibliographie} 
\end{document}